\ifdefined\pdftrailerid\pdftrailerid{}\fi
\documentclass[11pt,reqno]{amsart}
\usepackage[margin=1in]{geometry}
\usepackage{amsmath,amssymb,amsthm}\usepackage[expansion=false]{microtype}
\usepackage{xcolor}
\definecolor{navigationred}{RGB}{255,0,0}
\definecolor{citationblue}{RGB}{0,0,255}
\usepackage[colorlinks=true,linkcolor=navigationred,citecolor=citationblue,
  urlcolor=citationblue,linktoc=page]{hyperref}
\hypersetup{pdfauthor={Qihang Wang, Zhiyi Li},
 pdftitle={The strong Cercignani inequality for the Boltzmann equation with and without exponential moments},
 pdfsubject={Nonlinear entropy production for Boltzmann and Landau collisions},
 pdfkeywords={Cercignani conjecture, grazing collisions, weighted entropy}}
\newtheorem{theorem}{Theorem}[section]
\newtheorem{lemma}[theorem]{Lemma}
\newtheorem{proposition}[theorem]{Proposition}
\newtheorem{corollary}[theorem]{Corollary}
\theoremstyle{remark}

\newcommand{\R}{\mathbb R}
\newcommand{\dd}{\,\mathrm d}
\newcommand{\eps}{\varepsilon}
\newcommand{\spn}{\operatorname{span}}
\newcommand{\W}{\mathcal W}
\newcommand{\M}{\mathcal M}
\newcommand{\D}{\mathcal D}
\newcommand{\pair}[2]{\langle #1,#2\rangle_\chi}

\numberwithin{equation}{section}
\allowdisplaybreaks[2]
\title[The strong Cercignani inequality]{The strong Cercignani inequality for the Boltzmann equation with and without exponential moments}
\author{Qihang Wang}
\address[Qihang Wang]{School of Mathematical Sciences, Peking University, Beijing 100871, China}
\email{2501110049@stu.pku.edu.cn}
\author{Zhiyi Li}
\address[Zhiyi Li]{Department of Modern Physics, University of Science and Technology of China, Hefei, Anhui 230026, China}
\address[Zhiyi Li]{CAS Key Laboratory of Theoretical Physics, Institute of Theoretical Physics, Chinese Academy of Sciences, Beijing 100190, China}
\email{peter0627@mail.ustc.edu.cn}
\date{}
\begin{document}
\begin{abstract}
A small fraction of fast particles can carry a fixed share of the energy of a gas. When can the entropy production be arbitrarily small compared with the relative entropy? For the homogeneous Boltzmann equation with power-law product kernels in dimension $d\ge2$, we prove Villani's criterion. At fixed mass, momentum and energy, with only an upper bound on entropy, the strong Cercignani inequality holds exactly when $\gamma+\nu\ge2$. Here $\gamma>-d$ is the kinetic exponent and $0\le\nu<2$ is the order of the angular singularity, with $\nu=0$ also covering angular cutoff.

The key is the change in velocity of a slow collision partner. At relative speed $R$, a deflection of order $1/R$ already changes that velocity by order one. Integrating the effect of these changes over all angles gives a sharp criterion for product kernels with a finite, strictly positive second angular moment.

A uniform bound on $\int e^{a|v|^\eta}f(v)\dd v$ prevents a fixed amount of energy from escaping to infinity. For the power laws above, the criterion becomes $\gamma+\nu+(1-\nu/2)\eta\ge2$. We use zero mean velocity and unit temperature, with $0<\eta\le2$, $a>0$, $a<1/2$ at $\eta=2$, and a moment bound strictly above the Maxwellian value. For hard spheres the critical order is one.
\end{abstract}
\maketitle
\clearpage
\setcounter{tocdepth}{1}
\tableofcontents
\clearpage

\section{The strong inequality and its critical line}
A gas can look Maxwellian at every bounded speed and still have the wrong temperature there. A fraction of order $R^{-2}$ of its particles at speed $R$ can carry away a fixed share of the energy. The rest of the gas is then colder than the Maxwellian with the same total energy. Can the entropy production of the whole gas tend to zero while this temperature difference persists?

The strong form of Cercignani's conjecture~\cite{Cer82,DMV} asks for a constant $c>0$ such that
$D_B(f)\ge c H(f\mid M)$ uniformly on an entropy sublevel. Here $M$ has the same mass, momentum and energy as $f$. The cooler gas leaves a positive entropy defect on a fixed ball. The strong inequality would therefore keep the production bounded away from zero. Along a conservative homogeneous solution with absolutely continuous entropy satisfying $H'(t)\le-D_B(f_t)$ almost everywhere, it gives exponential decay.

For hard spheres the temperature difference can indeed persist along a sequence of states with vanishing production~\cite{Wen,BC}. A bound on an exponential moment of order one restores the inequality. We can also keep the class of states fixed and change the angular law. At relative speed $R$, even a deflection of order $1/R$ changes a slow partner's velocity by order one. Villani~\cite{V} predicted how frequent such deflections must be to compensate for slow kinetic growth~\cite[Conjecture~1]{DMV}.

\subsection{The class of distributions}
Fix $d\ge2$ and $0<H_0<\infty$. Let $M(v)=(2\pi)^{-d/2}\exp(-|v|^2/2)$.
Write $\mathcal F_{H_0}$ for the nonnegative densities on $\R^d$ satisfying
\[
 \int (1,v,|v|^2)f(v)\dd v=(1,0,d),\qquad
 H(f\mid M)=\int f\log(f/M)\dd v\le H_0 .
\]
No higher moments, smoothness, or pointwise bounds are imposed. We use nonnegative measurable representatives. Changing a density on a null set also leaves the collision integrals below unchanged. Indeed the exceptional pairs have zero measure before collision, and the exchange of incoming and outgoing relative directions gives the same conclusion after collision. The weak derivatives used for Landau diffusion are also independent of the representative.
For $q\in\R$ define the compensated velocity-weighted entropy
\[
 E_q(f)=\int\langle v\rangle^q M\Phi(f/M)\dd v,\qquad
 \langle v\rangle=(1+|v|^2)^{1/2},\qquad \Phi(x)=x\log x-x+1 .
\]
We set $0\log0=0$. The integrand is nonnegative and $E_0=H(f\mid M)$ by equality of mass. Replacing $\langle v\rangle$ by $1+|v|$ gives equivalent bounds. For the uncompensated logarithm these weights need not be interchangeable. Section~\ref{obstruction} explains why.

\subsection{Collision kernels and main threshold}
Write $v,w=V\pm rk/2$ and $v',w'=V\pm r\sigma/2$, with $r=|v-w|$ and $k,\sigma\in\mathbb S^{d-1}$. Fold the angular density onto $0\le\theta=\arccos(k\cdot\sigma)\le\pi/2$ by exchanging the outputs. Take $B=r^\gamma b(\theta)$, $\gamma>-d$, with $b$ nonnegative, measurable and integrable in surface measure away from zero. We allow
\begin{itemize}
\item a nonzero integrable angular density, assigned $\nu=0$, or
\item $b(\theta)\sin^{d-2}\theta\asymp\theta^{-1-\nu}$ near zero, $0\le\nu<2$.
\end{itemize}
Thus $\nu=0$ includes a logarithmically divergent angular integral as well. Put $\kappa=\gamma+\nu$. With $X=f(v)f(w)$ and $Y=f(v')f(w')$, write
\[
 D_B(f)=\tfrac14\int B(X-Y)\log(X/Y)\dd v\dd w\dd\sigma .
\]
Set the integrand to zero wherever $B=0$. For $B>0$ it is zero when $X=Y=0$ and infinite when exactly one of $X,Y$ vanishes. All comparisons of nonnegative integrals are understood in the extended sense.

\begin{theorem}[Strong inequality and sharp weights]\label{sublevel-power}
For every real $q$, there exists a constant $c=c(d,B,H_0,q)>0$ such that
\[
 D_B(f)\ge c E_q(f)\qquad(f\in\mathcal F_{H_0})
\]
if and only if
\[
 \boxed{\quad\gamma+\nu\ge2\qquad\text{and}\qquad q\le\gamma+\nu-2.\quad}
\]
The same criterion holds for kernels bounded above and below by positive multiples of $B$.
\end{theorem}

Taking $q=0$ proves the product-kernel case of~\cite[Conjecture~1]{DMV} in the conventions above. At kinetic exponent $\gamma=1$ the polar density $\theta^{-2}$ gives the borderline $\nu=1$. Below the line $\gamma+\nu=2$, even an arbitrarily fast polynomial decay of the weight leaves the cold core visible at bounded velocities.

\subsection{What changes when the tail is measured?}
Mouhot and Strain~\cite[Section~1.8 of the preprint]{MS} asked whether stretched exponential decay could restore the strong inequality below $\gamma+\nu=2$. We answer this question for a uniform integral bound. Suppose that $\int e^{a|v|^\eta}f$ has a common upper bound strictly larger than the Maxwellian value, where $0<\eta\le2$, $a>0$ and $a<1/2$ for $\eta=2$. Theorem~\ref{expo} gives a second critical line. For every real $q$,
\[
 \boxed{\quad D_B\ge c E_q\ \text{uniformly on this class}
 \quad\Longleftrightarrow\quad q\le\gamma+\nu-2+(1-\nu/2)\eta .\quad}
\]
In particular, below $\gamma+\nu=2$ the strong inequality holds precisely for
$\eta\ge(2-\gamma-\nu)/(1-\nu/2)$ within the allowed range. For $\gamma<0$ this would require $\eta>2$. A negative weight exponent can now be admissible. Even a Gaussian moment does not in general recover the full linearized power $\gamma+\nu$. It allows a density exponentially larger than $M$ on a distant shell. A pointwise bound $f\le LM$ rules this out.

\begin{table}[ht]
\centering
\small
\renewcommand{\arraystretch}{1.25}
\begin{tabular}{lccc}
\hline
Angular law & Entropy cap only & With exponential moment of order $\eta$ & $f\le LM$ \\
\hline
Finite mass & $R^{\gamma-2}\log R$ & $R^{\gamma+\eta-2}$ & $R^\gamma$\\
$\beta\asymp\theta^{-1}$ & $R^{\gamma-2}\log^2 R$ & $R^{\gamma+\eta-2} L_\eta(R)$ & $R^\gamma\log R$\\
$\beta\asymp\theta^{-1-\nu}$ & $R^{\gamma+\nu-2}$ & $R^{\gamma+\nu-2+(1-\nu/2)\eta}$ & $R^{\gamma+\nu}$\\
\hline
\end{tabular}
\caption{Largest compensated entropy weights at speed $R\gg1$, up to constants, for positive profiles as in Theorem~\ref{exact}. Here $\beta=b\sin^{d-2}\theta$, $0<\nu<2$ in the last row and $L_\eta(R)=\log R$ for $\eta<2$, $L_2(R)=1$. With the entropy cap alone, the entries apply at or above the strong threshold. Below it no positive profile works on that class. The next column adds the exponential moment to the entropy cap. The last column uses $L>1$ in dimension three. See Theorems~\ref{exact}, \ref{expo} and Corollary~\ref{angular-tail}.}\label{summary-table}
\end{table}

\subsection{The collision geometry behind the two thresholds}
The hard-sphere example appears in the first row of Table~\ref{summary-table}. For $\gamma=1$ the exponential moment gives the weight $R^{\eta-1}$, which is constant at $\eta=1$.

To understand the three columns, follow a particle at speed $R\gg1$ through a collision with a partner of bounded speed. The relative speed is $r\asymp R$. The partner's velocity changes by $r\sin(\theta/2)\asymp z$, where $z=r\theta$. In the order in which they enter the proof, the three angular integrands are
\[
 \underbrace{\min(1,z^2)}_{\text{square-root difference}},\qquad
 \underbrace{\log(1+z^2)}_{\text{entropy cap}},\qquad
 \underbrace{\min(z^2,r^\eta)}_{\text{exponential moment}} .
\]
For small displacements all three are comparable to $z^2$. For large displacements the square-root estimate counts a deflection only once. The logarithm in the entropy production yields an extra gain after integration. A single collision can produce zero entropy at any speed.

For instance, take $z\gg1$. If the outgoing product $Y$ is at most $X/z$, then $(X-Y)\log(X/Y)$ controls $X\log z$. Otherwise $X\log z\le z\log z\,Y$, and we exchange the incoming and outgoing pairs. The initially slow partner now has speed at least $cz$, so its second moment absorbs $z\log z$. The other output still has speed comparable to $r$ and carries the velocity weight.

An exponential moment allows the same exchange with a much larger factor. The two terms after centering at equilibrium have different bounds. One uses the Gaussian decay at the displaced partner. The other uses the exponential moment at the fast output. This explains the minimum $\min(z^2,r^\eta)$ in the angular integral. The transition occurs at $\theta\asymp r^{\eta/2-1}$. For a polar density comparable to $\theta^{-1-\nu}$ near zero, $0<\nu<2$, the substitution $y=r^{1-\eta/2}\theta$ gives an angular integral of order $r^{\eta+\nu(1-\eta/2)}$.

Why do two powers of $R$ disappear in passing to the entropy weight? On a distant shell the logarithm of $f/M$ can still be of order $R^2$, even if the mass there is exponentially small. We must divide the integrated cost per fast particle by this factor. An integral moment bound still permits this loss. Under the pointwise bound $f\le LM$ in the last column, $M\Phi(f/M)$ is comparable to $(\sqrt f-\sqrt M)^2$ everywhere, so the square-root estimate suffices.

\subsection{Relation to prior work}
The cutoff theory developed through the work of Desvillettes~\cite{Des89}, Carlen and Carvalho~\cite{CC,CC94}, Toscani and Villani~\cite{TV,TV00} and others. See~\cite{Vil02,Vil08,DMV} for surveys. Wennberg~\cite{Wen} and Bobylev and Cercignani~\cite{BC} established obstructions below quadratic kinetic growth. Villani~\cite{V} proved the strong inequality for superquadratic kernels and almost-linear bounds under further assumptions. For the extension to Fermi--Dirac statistics see~\cite{Bor24}. The cutoff threshold itself is classical. The logarithmic gain in Table~\ref{summary-table} distinguishes the endpoint from a pure angular power on the same critical line.

For non-cutoff kernels the connection between entropy production and fractional regularity is well established~\cite{Vil99,ADVW,AMUXY10,GS2,IS22}. Chaker and Silvestre~\cite[Theorem~0.1]{CS} control a weighted $L^p$ norm up to a lower-order term. Such an additive error need not vanish at equilibrium. Linearized estimates, from Grad~\cite{Gra63} and Caflisch~\cite{Caf80} through~\cite{BM05,Mou06,MS,GS}, lead for power singularities to the spectral-gap line $\gamma+\nu=0$. Our nonlinear argument must also exclude a change of temperature in a limit that loses energy at infinity. Section~\ref{endpoint} gives the criterion without a power law or a doubling condition on the angular density.

The distinction between a bound for every state and relaxation along a solution matters here. Moment production and tail estimates~\cite{Bob97,MW99,GPV09,LM12,ACGM,Fou} can put the solution in a smaller class at positive times. Exponential convergence is known in particular for hard spheres~\cite{Mou06CMP} and for a range of non-cutoff hard potentials~\cite{Tri14}. See also~\cite{DM09} for stability and uniqueness and~\cite{DV05,GMM17} for spatially inhomogeneous problems. Theorem~\ref{expo} determines exactly what follows from a given exponential moment at a single time. It does not presuppose that the state lies on a solution.

\subsection{Guide to the proofs}
There are two tests for the inequality. The cooler gas at bounded speeds tests whether energy can escape at little cost. A distant shell tests how large a weight the entropy can carry. Sections~\ref{direct} and~\ref{mixtures} prove Theorem~\ref{sublevel-power} by treating these two obstructions. For the exact weights in Sections~\ref{endpoint} and~\ref{moments-section}, the choice of the cold background is as important as the hot population. Section~\ref{grazing} follows the estimates up to Landau diffusion. Section~\ref{window} shows how to use the angular integrals when the range of deflections itself changes with speed.

A different obstruction occurs near equilibrium. The weighted logarithms proposed in~\cite[Conjectures~3 and~4]{DMV} can have a nonzero first variation even for perturbations supported at moderate speeds. Sections~\ref{obstruction} and~\ref{sharp} explain the role of compensation. Section~\ref{energy} then returns to the opening example and asks how much energy a detector with a finite speed range can miss.

The appendices follow the first variation into a measurement problem for hard spheres. Two bounded speed measurements detect a change of preparation to first order. What information does an observer lose by replacing the whole cloud with independent samples?

\section{Coercivity on an entropy sublevel}\label{direct}
We prove the sufficiency in Theorem~\ref{sublevel-power}. Throughout this section $D=D_B(f)$, and $C,c$ denote positive constants which may change from line to line.

The proof uses small dissipation twice. First we must show that a sequence with vanishing dissipation approaches the \emph{right} Maxwellian. A loss of energy at infinity would leave us with a colder one. We then divide the deviation from equilibrium by its size and show that a nonzero limiting perturbation would violate the moment constraints. Both arguments use a tail estimate in which the two outgoing velocities play different roles. One carries the weight, while the other supplies a small probability.

\subsection{Two angular estimates}\label{local:6.2.1}

Assume $\kappa\ge2$, so $\gamma>0$. Use $F=\sqrt f$, $m=\sqrt M$, $G=F-m$, and
\[
U=F\otimes F,\qquad T=U-m\otimes m=G\otimes F+m\otimes G .
\]
Conservation of energy fixes the Maxwellian product. The inequality $(x-y)\log(x/y)\ge4(\sqrt x-\sqrt y)^2$ gives
\begin{equation}\label{display:6.1}
\int B|T-T'|^2=\int B|U-U'|^2\le D.
\end{equation}
Only finite $D$ needs consideration. All estimates are uniform over the stated class.

\emph{Fixed angles.} Choose a measurable angular set $A\subset(0,\pi/2]$ bounded away from zero, of positive surface measure, with $b\ge b_0>0$ on $A$. Let $P$ denote averaging in $k$ at fixed $V,r$. For any square-integrable pair function $Z$ and $\delta>0$,
\begin{equation}\label{display:6.2}
\int_{r\ge\delta}|(I-P)Z|^2\,dv\,dw
 \le C\delta^{-\gamma}\int B|Z-Z'|^2\,dv\,dw\,d\sigma.
\end{equation}
Here is a direct proof. Write $A_k=\{\sigma:\arccos(k\cdot\sigma)\in A\}$. We may take $A$ compact by inner regularity. Put
\[
 e(k)=\int_{A_k}|Z(k)-Z(\rho)|^2\dd\rho,\qquad E=\int e(k)\dd k
\]
at fixed $V,r$. We claim that
\[
 |Z(k)-Z(\sigma)|^2\le C\big(e(k)+e(\sigma)+E\big)
\]
with a constant independent of the two directions and of $Z$.

First consider nearby directions. Enlarge $A$ to an open set whose angular measure is less than twice that of $A$. For $k,\sigma$ sufficiently close, both $A_k$ and $A_\sigma$ lie in the enlarged set of directions about $k$, by uniform continuity of the angle. Thus their intersection has measure bounded below. Averaging the squared triangle inequality over an intermediate direction in that intersection proves the claim locally.

This estimate propagates. If it holds on $U\times V$ and $V\times W$ with $V$ open and nonempty, averaging over $V$ gives it on $U\times W$, since the integral of $e$ over $V$ is at most $E$. The sphere is connected for $d\ge2$, so a chain of overlapping neighborhoods joins any two directions. Compactness of the product of spheres now gives a uniform constant. Integrating in both directions controls the variance by $CE$. Finally, $1_A\le b/b_0$ and $r^\gamma\ge\delta^\gamma$ on $r\ge\delta$. Integration in $V,r$ with the factor $r^{d-1}$ gives~\eqref{display:6.2}.

\emph{Moving angles.} Fix $B_0=2\sqrt d$, so that $\int_{|w|\le B_0}f\ge3/4$ by Chebyshev's inequality and the second moment. Take $L\ge2\pi B_0$, and $R\ge C_*L$ with $C_*$ so large that $r\ge|v|/2$ and $2L/r\le\theta_0$ on the pairs below, where $\theta_0$ is the range in which $b\sin^{d-2}\theta\asymp\theta^{-1-\nu}$ (and $C_*\ge 4/\sin(\inf A/2)$ in the finite angular case). On $S=\{|v|>R, |w|\le B_0\}$ use the probability $p_r(k,d\sigma)$ uniform in surface measure on $L/r\le\theta\le2L/r$. In the finite angular case use the normalized set $A$ instead. Then
\begin{equation}\label{display:6.3}
r^\kappa p_r(k,d\sigma)\le C L^\nu B\,d\sigma,\qquad
 |v'|\ge c |v|,\quad |w'|\ge cL.
\end{equation}
In the singular case the moving band has surface measure comparable to $(L/r)^{d-1}$. On it $B\asymp r^\gamma(r/L)^{d-1+\nu}$, which gives the factor $r^\nu$ in~\eqref{display:6.3}. The geometry explains the choice of band. Measured from the incoming slow particle, the two outgoing velocities satisfy
\[
 |v'-w|=r\cos(\theta/2)\ge r/\sqrt2,\qquad
 |w'-w|=r\sin(\theta/2)\ge r\theta/\pi .
\]
Thus $|v'|\ge r/\sqrt2-B_0$ and $|w'|\ge L/\pi-B_0\ge L/(2\pi)$. For finite angular mass, the normalized restriction to $A$ gives the first bound in~\eqref{display:6.3} with $\nu=0$, and both distances are at least a fixed fraction of $r$. The constants in~\eqref{display:6.3} are independent of $R,L$.

Extend $p_r$ by any symmetric zonal probability at unused radii. The measure $dv\,dw\,p_r(k,d\sigma)$ is invariant under exchange of incoming and outgoing pairs. Indeed the pair volume is $dV\,r^{d-1}dr\,dk$, and the transition between $k$ and $\sigma$ is symmetric.

\subsection{A uniform tail estimate}\label{local:6.2.2}

For $2\le s\le\kappa$, $N\ge1$, put
\[
W_N(v)=\langle v\rangle^2\min(\langle v\rangle^{s-2},N),\qquad
 a_N(r)=r^2\min(r^{s-2},N).
\]
On $S$, $W_N(v)\le C a_N(r)\le C' W_N(v')$, uniformly in $N$, and $a_N(r)\le r^\kappa$. Write $\|Z\|_W^2=\int W_N(v)|Z(v)|^2dv$ for one-body functions.

First, for $s=2$, use $U^2\le2|U-U'|^2+2(U')^2$. Integrate on $S$ against $r^2 p_r$ and use \eqref{display:6.1}, \eqref{display:6.3}. In the primed integral retain the weight on the fast output, drop all restrictions except $|w'|\ge cL$, and exchange pre and post. This gives
\begin{equation}\label{display:6.4}
\int_{|v|>R}|v|^2 f(v)\,dv
 \le C L^\nu D+C\left(\int\langle v\rangle^2 f\right)\left(\int_{|w|>cL} f\right)
 \le C L^\nu D+C L^{-2}.
\end{equation}

Next use $|G(v)F(w)|^2\le3(|T-T'|^2+|T'|^2+M(v)G(w)^2)$ and integrate against $a_N p_r$ on $S$. The last term costs at most $C_s\|G\|_2^2$ by the Gaussian moment. For the middle term use
\[
|T'|^2\le2G(v')^2 f(w')+2M(v')G(w')^2 .
\]
After the same exchange the first summand costs at most $C_s L^{-2}\|G\|_W^2$, the second at most $C_s\|G\|_2^2$. To see the lower bound explicitly, use $a_N(r)\ge c_s W_N(v)$ on $S$ and integrate out $\sigma$ and $w$ to obtain
\[
 \int_S a_N(r)|G(v)F(w)|^2\dd v\dd w
 \ge \tfrac34 c_s\int_{|v|>R} W_N(v)G(v)^2\dd v .
\] Adding the part $|v|\le R$ gives
\[
\|G\|_W^2\le C_s L^\nu D+C_s L^{-2}\|G\|_W^2+C_{s,R}\|G\|_2^2 .
\]
This is an inequality between finite quantities since $W_N\le N\langle v\rangle^2$. Fix $L$ large enough to absorb, then fix $R=C_*L$, then send $N$ to infinity. Thus
\begin{equation}\label{display:6.5}
\int\langle v\rangle^s G^2\le C_s(D+\|G\|_2^2).
\end{equation}
The factor $L^\nu$ is harmless even at $\kappa=2$. The small factor comes from the other output having speed at least $cL$.

\subsection{Compactness at zero dissipation}\label{local:6.2.3}

An integrable angular law gives no direct derivative estimate on $F$. The product $U=F\otimes F$ has a useful substitute. Its correlation under a pair of translations factors into two one-particle correlations. Near invariance under collisions then relates a small translation to two shorter perpendicular ones. We use this relation to rule out oscillations.

First, the bound on relative entropy implies $\int f\log_+ f\le C$: the negative part of $f\log(f/M)$ integrates to at most $1/e$, so its positive part has integral at most $H_0+1/e$, and $M<1$. Hence $\int_E f\le A_0|E|+C/\log A_0$ for every $A_0>1$; in particular, mass on small balls is uniformly small across $\mathcal F_{H_0}$.

Write $D_n=D_B(f_n)$ for a sequence in $\mathcal F_{H_0}$, using subscripts also for its square roots and products, and let $D_n\to0$. By \eqref{display:6.2} and the small-ball bound applied to $\int_{r<\delta} U_n^2$, we have $\|(I-P)U_n\|_2\to0$. Here $P$ commutes with the radial restriction, and
\[
 \int_{|v-w|<\delta}U_n^2\,dv\,dw
 \le \sup_x\int_{B(x,\delta)}f_n(w)\,dw\longrightarrow0
 \quad(\delta\downarrow0)
\]
uniformly in $n$. First let $n\to\infty$ at fixed $\delta$ in the complementary region, and only then let $\delta\downarrow0$. We prove strong $L^2$ compactness so that high-frequency oscillations cannot alter the nonlinear limit.

For $u\in L^2$ write $c_u(x)=\int u(v+x)u(v)\dd v$. We use the symmetry behind Bobylev's Fourier representation~\cite{Bob88} directly on these correlations. Two displacements $(x,y)$ and $(x',y')$ lie on the same collision orbit if $x+y=x'+y'$ and $|x-y|=|x'-y'|$. For any bounded sequence $Z_n$ in pair $L^2$ with $\|(I-P)Z_n\|_2\to0$,
\begin{equation}\label{display:6.6}
 c_{Z_n}(x,y)=c_{Z_n}(x',y')+o(1)
\end{equation}
uniformly on such pairs. Indeed, replacing $Z_n$ by $PZ_n$ costs at most $2\|Z_n\|_2\|(I-P)Z_n\|_2$ in each correlation. The assertion for $PZ_n$ follows by a rotation of the relative coordinate.

\emph{Small translations.}
Set $c_n=c_{F_n}$. Since $c_{U_n}(x,y)=c_n(x)c_n(y)$ and $0\le c_n\le c_n(0)=1$, we obtain
\[
 c_n(x)=c_n(y)+o(1)\quad (|x|=|y|),\qquad
 c_n(x+y)=c_n(x)c_n(y)+o(1)\quad (x\perp y).
\]
For the first relation compare $(x,-x)$ with $(y,-y)$ and take square roots. For the second compare $(x,y)$ with $(x+y,0)$. In particular $c_n(y)\le c_n(x)+o(1)$ if $|x|\le |y|$, by completing $x$ to a right triangle with hypotenuse of length $|y|$.

The correlations cannot all be small away from zero. Choose $A_0$ so that $g_n=f_n\mathbf1_{\{|v|\le B_0,\,f_n\le A_0\}}$ has mass at least $1/2$. Then $\int c_{g_n}\ge1/4$, $c_{g_n}\le A_0$ and $c_{g_n}$ vanishes outside the ball of radius $2B_0$. Since $g_n\le\sqrt{A_0}F_n$, there are $a,r_0>0$ and $|y_n|\ge r_0$ with $c_n(y_n)\ge a$.

Suppose that $x_n\to0$ and $c_n(x_n)\le1-\epsilon$ along a subsequence. Adding a perpendicular vector of equal length squares this upper bound up to $o(1)$. After $j$ steps the length is $2^{j/2}|x_n|$, and the bound is $(1-\epsilon)^{2^j}+o(1)$. Fix $j$ making the first term smaller than $a/2$, then let $n\to\infty$. This contradicts the comparison with $c_n(y_n)$.

Thus $\|F_n(\cdot+x_n)-F_n\|_2^2=2(1-c_n(x_n))\to0$ whenever $x_n\to0$. Together with the energy bound, this gives strong $L^2$ precompactness by the Kolmogorov--Riesz criterion (see also Pego~\cite{Peg85} for the equivalent Fourier criterion). Along a convergent subsequence write $F_n\to F\ge0$. The energy tails are tight by~\eqref{display:6.4}, taking the upper limit in $n$ before increasing $L$. Thus $f=F^2$ retains all three constraints. The limit $F\otimes F$ is invariant under relative rotations, hence so is $f\otimes f$.

\emph{Identifying the limit.}
We give the argument also for the linearized problem below. Suppose $h$ is integrable with finite absolute second moment and $\int ph=0$ for every
$p(v)=a+b\cdot v+c|v|^2$. We claim $h=0$ under either condition below.
\[
 \begin{array}{ll}
 \text{(i)}\quad & h=f-M,\quad f\ge0,\quad f\otimes f\ \text{is invariant},\\
 \text{(ii)}\quad & h\otimes M+M\otimes h\ \text{is invariant}.
 \end{array}
\]
Here and below invariance means equality a.e.\ under each relative rotation. The null set may depend on the rotation.

For $\lambda>0$ put $q_\lambda(x)=\int M(x-\lambda v)q(v)\dd v$. The moment identities persist for $h_\lambda$, since $v\mapsto p(w+\lambda v)$ is again a test of the same form. Smoothing both variables preserves invariance pointwise by a simultaneous change of variables in the two integrals. Indeed $M\otimes M$ is invariant. In the first case take $L=\log f_\lambda-\log M_\lambda$, and in the second take $L=h_\lambda/M_\lambda$. The denominators and logarithm arguments are strictly positive. In both cases $L$ is continuous and $L(x)+L(y)$ depends only on $x+y$ and $|x-y|$.

For completeness, this last property gives the rectangle identity
\[
 L(z+x+y)+L(z)=L(z+x)+L(z+y)\qquad (x\perp y).
\]
The function $L(x)+L(-x)-2L(0)$ is radial and additive on perpendicular sums. As a function of $|x|^2$ it is therefore continuous and additive on the positive half-line, hence equals $2c|x|^2$. The same second difference at any center $z$ has the same value. To see this, rotate $x$ to a vector perpendicular to $z$ and apply the rectangle identity with both signs. Subtracting $c|x|^2$ from $L$ leaves a continuous solution of the midpoint equation, hence an affine function.

It follows that $\int h_\lambda L=0$. The integrand is nonnegative in either case and vanishes only where $h_\lambda=0$. Finally, testing $h_\lambda$ against $\varphi(x/\lambda)$ and sending $\lambda$ to infinity gives $\int h\varphi=0$ for every bounded continuous $\varphi$, by dominated convergence. This proves the claim. Applied to the limit above it gives $f=M$. Every subsequential limit is thus $m$, and $F_n\to m$ in $L^2$.

\subsection{Quantitative stability}\label{local:6.2.4}

We isolate the argument in a form that also works for weights decaying at infinity. Write $V$ for a positive weight with $V$ and $1/V$ of at most polynomial growth. Suppose vanishing production implies $F_n\to m$ in $L^2$ and, for some fixed $R$,
\begin{equation}\label{local-error}
 \int V G^2\le C\left(D+\int_{|v|\le R}G^2\right).
\end{equation}
In the present case take $V=\langle v\rangle^\kappa$. This gives~\eqref{local-error} by absorbing the part of $\|G\|_2^2$ outside a large ball in~\eqref{display:6.5}. We will indicate exactly where a second moment of $G^2$ is used.

We measure the local error by $\tau=\|\chi G\|_2$ with $\chi=M^{1/4}$. This choice does two things. The Gaussian makes the normalized perturbations tight even for a decaying $V$, and the product $\chi\otimes\chi$ is unchanged by collisions.

The error on the right of~\eqref{local-error} is at most $C_R\tau^2$. Suppose $\tau^2\le CD$ fails and choose a sequence with $\tau_n>0$ and $D_n/\tau_n^2\to0$. Since $\chi\le1$ and the masses are fixed, $D_n\to0$, whence $\tau_n\to0$. Set $u_n=\chi G_n/\tau_n$ and $\mu=\chi m$. Then $\|u_n\|_2=1$, and $u_n^2$ is tight since $\chi^2/V$ tends to zero and $\int V G_n^2=O(\tau_n^2)$. Also
\[
 (\chi\otimes\chi)T_n/\tau_n
 =Z_n+\tau_n u_n\otimes u_n,\qquad
 Z_n=u_n\otimes\mu+\mu\otimes u_n .
\]
The last quadratic term tends to zero in $L^2$. The multiplier is collision invariant, so \eqref{display:6.1} and the angular estimate give $\|(I-P)Z_n\|_2\to0$ on each fixed annulus of relative speeds. The omitted large relative speeds cost uniformly little by tightness. On $r<\delta$ each mixed tensor has squared norm $O(\delta^d)$ since $\mu$ is bounded. Hence~\eqref{display:6.6} applies to $Z_n$.

\emph{Compactness of the signed perturbations.}
For $x,y\to0$ as $n\to\infty$, expansion of the correlation gives
\[
 c_{Z_n}(x,y)=\|\mu\|_2^2\big(c_{u_n}(x)+c_{u_n}(y)\big)
                +2\langle u_n,\mu\rangle^2+o(1).
\]
Indeed a translation can be moved from $u_n$ to $\mu$ in each mixed inner product, and translations of $\mu$ are continuous in $L^2$. Thus $e_n(x)=\|u_n(\cdot+x)-u_n\|_2^2$ satisfies
\[
 e_n(x)=e_n(y)+o(1)\quad (|x|=|y|),\qquad
 e_n(x+y)=e_n(x)+e_n(y)+o(1)\quad (x\perp y)
\]
by the same two orbit comparisons as before. Starting from any $x_n\to0$, adding an equal perpendicular displacement now doubles the defect up to $o(1)$. After any fixed $j$ steps the defect is at most $4$, so $\limsup_n e_n(x_n)\le 4\,2^{-j}$. Letting $j\to\infty$ gives translation continuity uniformly along the sequence. This reasoning works for any bounded sequence with tight squares and any fixed nonzero $\mu\in L^2$, with $4\sup_n\|u_n\|_2^2$ in the bound. We may therefore take $u_n\to u$ strongly in $L^2$, with $\|u\|_2=1$.

\emph{Passing the constraints.}
Multiply the invariant limit of $Z_n$ once more by $\chi\otimes\chi$. Since $\chi\mu=M$, the result is $h\otimes M+M\otimes h$ with $h=\chi u$. In particular $h$ has all absolute moments. For $p=1,v_i,|v|^2$,
\[
 2\int p\chi u_n=-\tau_n^{-1}\int pG_n^2 .
\]
Here $\int\langle v\rangle^2G_n^2=O(\tau_n^2)$ because $\kappa\ge2$. Thus the right-hand side vanishes in the limit. The left-hand side tends to $2\int ph$ since $p\chi\in L^2$. The linear assertion in Section~\ref{local:6.2.3} gives $h=0$, contradicting $\|u\|_2=1$. We have proved $\tau^2\le CD$, and substitution in~\eqref{local-error} yields
\begin{equation}\label{display:6.7}
\int\langle v\rangle^\kappa(\sqrt f-\sqrt M)^2\le C D.
\end{equation}

\subsection{Large density spikes and the entropy}\label{local:6.2.5}

We still have to pass from~\eqref{display:6.7} to $E_{\kappa-2}(f)$. At moderate densities $f\le A_1$ the bound $\log_+(f/M)\lesssim\langle v\rangle^2$ accounts for the loss of two powers of velocity. A high density spike can exceed this bound even at small velocities. We collide the spike with the thermal core. The outgoing velocities range over enough volume that Chebyshev's inequality leaves a positive fraction of collisions with both output densities bounded.

Specifically, for each fixed $v$ restrict $w$ to $|w|\le B_0$, $f(w)\ge a_0$, $|w-v|\ge\delta_0$. Choosing $a_0,\delta_0$ small makes this set carry mass at least $1/2$, uniformly across $\mathcal F_{H_0}$ by the $f\log_+f$ bound of Section~\ref{local:6.2.3}. Uniform integrability then gives it Lebesgue measure bounded below. Restrict $\theta$ to $A$.

For fixed $v,\sigma$ each output determines $w$ with a uniformly Lipschitz inverse on this set. To see this, put $x=v-w$ and $T(x)=x-|x|\sigma=2(v-v')$. If $|x|\ge|y|$ and $x\cdot\sigma\le c|x|$ with $c<1$, then
\[
 |x|\,|T(x)-T(y)|\ge x\cdot(T(x)-T(y))
 \ge (1-c)|x|(|x|-|y|).
\]
Thus $|x-y|\le(1+(1-c)^{-1})|T(x)-T(y)|$. We may take $c=\cos(\inf A)$ for both $\sigma$ and $-\sigma$, since the angles in $A$ are at most $\pi/2$. A Lipschitz map with constant $K$ multiplies $d$-dimensional volume by at most $K^d$. For either output the $w$-volume with output density above $L$ is therefore at most $C|\{f>L\}|\le C/L$. Integrating in $\sigma$ and choosing $L$ large leaves a set of $dw\,d\sigma$ measure bounded below, uniformly in $v$ and $f$.

There $X\ge a_0 f(v)$ and $Y\le L^2$. For $f(v)>A_1$ with $A_1$ large, $X-Y\ge a_0 f(v)/2$ and $\log(X/Y)\ge\frac12\log f(v)$, with the usual convention if $Y=0$. Also $r\asymp\langle v\rangle$ by the partner restrictions. Consequently
\begin{equation}\label{display:6.8}
\int_{f>A_1}\langle v\rangle^\gamma f\log f\le C D.
\end{equation}

For $0\le x\le4$ we have $\Phi(x)\le(x-1)^2\le9(\sqrt x-1)^2$. For $x>4$ we use $\Phi(x)\le x\log x$ and $x\le4(\sqrt x-1)^2$. In the latter range set $x=f/M$ and write
\[
 \log(f/M)\le C\langle v\rangle^2+\mathbf1_{\{f>A_1\}}\log f .
\]
Since $\kappa-2\le\gamma$, \eqref{display:6.7} and \eqref{display:6.8} give $E_{\kappa-2}\le CD$. Smaller exponents follow by positivity. This proves sufficiency in Theorem~\ref{sublevel-power}.

\section{Two temperatures and two obstructions}\label{mixtures}
One family of distributions tests both restrictions in Theorem~\ref{sublevel-power}. We use the two-temperature idea of Bobylev and Cercignani~\cite{BC}, writing $D=D_B$. If the hot population carries a fixed share of the energy, the cooler bulk detects the failure of the strong inequality. If that share tends to zero, the bulk approaches equilibrium and the hot population tests the largest possible weight. The main estimate below keeps the angular cancellation in both regimes.

Let $M_s$ be the centered Gaussian with covariance $s I$. For $R\to\infty$ use
\[
f_R=(1-a)M_c+aM_{R^2},\qquad c=(1-aR^2)/(1-a).
\]
Take either $a=\epsilon R^{-2}$ with $0<\epsilon<1/2$ fixed or $a=R^{-4}$. Then $1/2\le c\le1$ for large $R$ and all three invariants are exact. Convexity gives
\[
H(f_R|M)\le-\tfrac d2[(1-a)\log c+a\log R^2].
\]
The right side tends to $-(d/2)\log(1-\epsilon)$ or zero respectively. Choose $\epsilon$ strictly small enough for the cap.

\subsection{Angular estimate without a cutoff}\label{local:6.3.1}

For either choice, in the power-singular case $0<\nu<2$,
\begin{equation}\label{display:6.9}
D(f_R)\le C a R^{\gamma+\nu}(\log R)^{1-\nu/2}.
\end{equation}
For a finite angular integral use $\nu=0$ on the right. For a logarithmic angular singularity replace $\nu$ on the right by any fixed $\nu'\in(0,2)$ by domination. Constants may depend on $\epsilon$ or $\nu'$, never on $R$.

To prove this, decompose the incoming product $X=I+Z$. The two equal-temperature products in $I$ are invariant. The cross term is
\[
Z=a(1-a)[M_{R^2}(v)M_c(w)+M_c(v)M_{R^2}(w)].
\]
Thus $Y=I+Z'$. Put $e=|v|^2+|w|^2$, $\ell=\log R+e/R^2$, $A=r(1+\min(|v|,|w|))$, $t=A\theta$. Take $R\ge 3$. Since both products are bounded above by a fixed constant and below by the hot-hot term $a^2(2\pi R^2)^{-d}\exp(-e/(2R^2))$, we have $|\log X|,|\log Y|\le C+2|\log a|+d\log(2\pi R^2)+e/(2R^2)\le C\ell$ for both choices of $a$, hence $|\log(X/Y)|\le C\ell$.

The changes of the two squared speeds have opposite signs and equal magnitudes. If $|w|\le|v|$, then using $|w'-w|=r\sin(\theta/2)\le r\theta/2$ gives
\[
 \big||w'|^2-|w|^2\big|\le |w'-w|^2+2|w|\,|w'-w|\le\tfrac14(r\theta)^2+|w|r\theta\le t^2+t,
\]
and the same bound holds when $|v|\le|w|$. The logarithm of each cross summand changes by at most $(\frac{1}{2c}+\frac{1}{2R^2})(t+t^2)\le C(t+t^2)$. Summing preserves the resulting two-sided ratio bound, also after adding $I$. Therefore
\[
|\log(X/Y)|\le C\min(\ell,t+t^2),\qquad
 |X-Y|=|Z-Z'|\le C(Z+Z')\min(1,t).
\]
For the last assertion use the logarithmic ratio of $Z,Z'$ when $t\le1$ and positivity otherwise. Hence the dissipation integrand without $B$ is bounded by $C(Z+Z')\min(t^2,\ell)$. The reversed argument with $t'$ defined from the outgoing speeds gives another bound. Writing $a_*=\min(t^2,\ell)$ and $b_*=\min((t')^2,\ell)$, the two bounds give $C(Z+Z')\min(a_*,b_*)$. Since
$(Z+Z')\min(a_*,b_*)\le Z a_*+Z'b_*$, this yields
\[
(X-Y)\log(X/Y)\le C[Z\min(t^2,\ell)+Z'\min((t')^2,\ell)] .
\]
Taking the minimum of the pre- and post-collisional bounds is essential without an angular cutoff: a large deflection can kick an initially thermal partner to speed $O(R)$, so one cannot treat $\min(|v|,|w|)$ as collision-invariant, whereas pairing $Z'$ with $t'$ transfers the second integral back to the first by pre/post exchange.

Integrating the first term in angle costs $C A^\nu\ell^{1-\nu/2}$ by splitting the integral of $\theta^{-1-\nu}\min(A^2\theta^2,\ell)$ at $\sqrt\ell/A$. Away from zero use $\min(A^2\theta^2,\ell)\le (A\theta)^\nu\ell^{1-\nu/2}$. In the finite case simply use $\ell$. In this calculation use $\kappa=\gamma+\nu'$ for the logarithmic majorant. In the hot-cold integral put $v=Rx$ and $z=x-w/R$. Then $r^\kappa=R^\kappa |z|^\kappa$ and
\[
 \ell\le C\log R\,(1+|x|^2+|w|^2),\qquad
 |z|^2+|w|^2\le3(|x|^2+|w|^2).
\]
Use $\min(|v|,|w|)\le |w|$. The remaining polynomial factors are absorbed by half of the Gaussian decay, leaving at most
\[
 C\int_{\R^d\times\R^d}|z|^\kappa
            \exp\!\left(-\frac{|z|^2+|w|^2}{12}\right)\dd z\dd w .
\]
This integral is finite for the entire range $\kappa>-d$. Exchanging the two particles gives the same bound for the other cross term. This proves \eqref{display:6.9}.

\subsection{Failure below the strong threshold}\label{local:6.3.2}

If $\kappa<2$, choose the first sequence. In the logarithmic case take $\gamma+\nu'<2$. Formula \eqref{display:6.9} gives $D\to0$. On each fixed ball $f_R\to M_{1-\epsilon}$ uniformly. The compensated entropy on a ball centered at zero has a strictly positive limit for every finite $q$, since this limit Gaussian differs from $M$ at zero. Thus even an arbitrarily negative weight cannot restore a uniform estimate on the class. In particular the relative entropy stays bounded away from zero.

\subsection{Failure above the best weight}\label{local:6.3.3}

For $\kappa\ge2$ and $q>\kappa-2$, choose the second sequence. On $R\le|v|\le2R$ we have $f_R\ge C a R^{-d}$ and $\log(f_R/M)\ge c_1 R^2$ for large $R$. Integrating there yields $E_q\ge c_2 a R^{q+2}$. The ratio $D/E_q$ tends to zero by \eqref{display:6.9}, with $\nu'$ small enough that $\gamma+\nu'<q+2$ in the logarithmic case. Each density is strictly positive, smooth and has all polynomial moments. No bound uniform in $R$ on those higher moments is asserted.

\begin{proof}[Conclusion of the proof of Theorem~\ref{sublevel-power}]
Section~\ref{direct} gives sufficiency. The first sequence forces $\kappa\ge2$ and the second then forces $q\le\kappa-2$. For a kernel between two positive multiples of $B$, the same comparison holds for the productions because the integrand multiplying the kernel is nonnegative.
\end{proof}

\subsection{Robustness and a consequence for relaxation}\label{local:6.5}
For Theorem~\ref{sublevel-power}, the classification also holds if $r^\gamma$ is replaced by a positive radial factor $\Lambda(r)$ comparable to $r^\gamma$ for $r\ge1$, bounded away from zero on compact subintervals of $(0,\infty)$, and satisfying $\int_0^1 \Lambda(r) r^{d-1}\dd r<\infty$. For sufficiency $\kappa\ge2$ implies $\gamma>0$; consequently $\Lambda$ has a positive essential infimum on $r\ge\delta$. In \eqref{display:6.2} use its reciprocal. The spike argument uses a fixed positive separation, and all moving bands occur at $r>1$. For the converse, in $r<1$ the integrated angular bound from Section~\ref{mixtures} is at most $C(1+|w|)^2(\log R+1+|w|^2)$ for the hot-cold ordering. The hot density is at most $CR^{-d}$ and the cold density has a uniform Gaussian tail. By $\int_0^1\Lambda(r)r^{d-1}\dd r<\infty$, this contributes $O(aR^{-d}\log R)$, which is $o(1)$ for the first sequence and $o(aR^{q+2})$ for the second because $q>\kappa-2\ge0$. This covers, for example, a regularized kinetic power at the origin.

For a conservative homogeneous trajectory with absolutely continuous entropy and $H'(t)\le-D(t)$ almost everywhere, choose any positive $H_0\ge H(0)$. The entropy is nonincreasing, so the trajectory stays in $\mathcal F_{H_0}$ even if $H(0)=0$. For $\kappa\ge2$, Theorem~\ref{sublevel-power} at $q=0$ then gives $H(t)\le H(0)e^{-ct}$. For $\kappa<2$ (such as cutoff hard spheres, $\gamma=1,\nu=0$), the inequality fails on the full entropy sublevel.

Exponential relaxation of individual solutions is nevertheless known under additional hypotheses~\cite{Mou06CMP,Tri14,GMM17}. For hard potentials, the generation and propagation of moments~\cite{Bob97,MW99,GPV09,LM12} can give stronger control of the tails. Section~\ref{moments-section} quantifies when this control suffices.

\section{The angular distribution and the exact weight}\label{endpoint}

A small deflection can matter even if it barely changes either velocity. For example,
$\beta(\theta)=\theta^{-3}\log^{-2}(1/\theta)$ near zero has finite angular second moment.
At speed $R$ the rate of deflections larger than $1/R$ is of order
$R^2/\log^2 R$, apart from the kinetic factor. The smaller deflections contribute
$R^2/\log R$ when weighted by $(R\theta)^2$. Discarding them would lose a logarithm.

\subsection{Two angular integrals}
For $B=r^\gamma b(\theta)$, $\gamma>-d$, impose only
\begin{equation}\label{moment-angle}
 \beta(\theta)=b(\theta)\sin^{d-2}\theta\ge0,\qquad
 0<\int_0^{\pi/2}\theta^2\beta(\theta)\dd\theta<\infty .
\end{equation}
Define
\begin{align}
 H_*(s)&=\int_0^{\pi/2}\min\{1,s^2\theta^2\}\beta(\theta)\dd\theta,
 &A(s)&=(1+s)^\gamma H_*(1+s),\label{count}\\
 J_*(s)&=\int_0^{\pi/2}\log(1+s^2\theta^2)\beta(\theta)\dd\theta,
 &K(s)&=(1+s)^\gamma J_*(1+s).\label{cost}
\end{align}
For $s\theta\le1$ the two integrands are comparable to $(s\theta)^2$. For $s\theta>1$ the first stays at one, while the second grows with the distance the slow partner travels in velocity space. The square-root estimate will give $A$. To reach $K$ we will use the logarithm in the entropy production a second time.
Both angular integrals are increasing and satisfy $F(ts)\le t^2 F(s)$ for $t\ge1$ by concavity in $s^2$.

For positive measurable radial profiles $W$ bounded above on compact subsets of $[0,\infty)$, write
$E_W=\int W(|v|)M\Phi(f/M)\dd v$. We require $W(t)\asymp W(s)$ uniformly for $s\ge1$ and $s\le t\le2s$.

\begin{theorem}[Angular criterion]\label{exact}
Under~\eqref{moment-angle}, there exists $c>0$ such that $D_B(f)\ge c E_W(f)$ for every $f\in\mathcal F_{H_0}$ if and only if
\begin{equation}\label{optimal}
 \liminf_{s\to\infty}\frac{K(s)}{s^2}>0
 \qquad\text{and}\qquad W(s)\le C\,\frac{K(s)}{s^2}\quad(s\gg1).
\end{equation}
In particular, the first condition alone characterizes the strong inequality.
\end{theorem}

The two conditions in~\eqref{optimal} come from looking at the same test density in two places. On a fixed ball near the origin a cooler gas has a positive entropy defect for every positive weight. On a unit ball around the fast population the entropy per particle is of order $s^2$, and the weight there is comparable to $W(s)$. The proof at the end of this section makes both comparisons with one choice of temperature.

To recover a familiar cumulative angular count put
\[
 H_b(s)=\int_{1/s}^{\pi/2}\beta(\theta)\dd\theta,\qquad
 \mathcal J_b(s)=\int_{1/s}^{\pi/2}\log(s\theta)\beta(\theta)\dd\theta
 =\int_{2/\pi}^s H_b(y)\frac{\dd y}{y}\qquad (s\ge 2/\pi).
\]
The identity follows by Tonelli. If for some $s_0\ge1$ and $0\le\alpha<2$
\begin{equation}\label{dyadic}
 0<H_b(s)\le H_b(2s)\le 2^\alpha H_b(s)<\infty\quad(s\ge s_0),
\end{equation}
then $H_*\asymp H_b$ and $J_*\asymp\mathcal J_b$ at infinity. To see this, set $a=2^\alpha$ and $C=4a/(4-a)$. On $\theta<1/(2s)$ the integrand of $H_*$ quadruples when $s$ doubles. On the remaining angles it is at most one. Hence
\[
 4H_*(s)\le 4H_b(2s)+H_*(2s),\qquad
 \frac{H_*(s)-C H_b(s)}{s^2}
 \le \frac{H_*(2s)-C H_b(2s)}{(2s)^2}.
\]
Iterate. Since $H_*(t)/t^2\to0$ by dominated convergence with majorant $\theta^2$, this gives $H_b(s)\le H_*(s)\le C H_b(s)$. For the logarithm use
\[
 \mathcal J_b(s)\le J_*(s)\le H_*(s)+2\mathcal J_b(s),
 \qquad
 \mathcal J_b(s)\ge(\log 2)H_b(s/2).
\]
The upper bound follows by comparing $\log(1+x^2)$ with $x^2$ for $x\le1$ and with $\log 2+2\log x$ for $x\ge1$. A final application of~\eqref{dyadic} gives the second comparison. In particular the three cases of
Table~\ref{summary-table} follow by direct integration for exact powers and then by comparison, even if the density itself oscillates.
For the example opening this section $J_*(s)\asymp H_*(s)\asymp s^2/\log s$.
Indeed the angular integral below $1/s$ is comparable to $s^2/\log s$, while
$\mathcal J_b(s)\asymp s^2/\log^2 s$ by integration of $H_b$.
Thus $K(s)/s^2\asymp s^\gamma/\log s$ and the strong inequality holds exactly for $\gamma>0$.

For example, take $\beta(\theta)\asymp\theta^{-1-\nu}(\log(1/\theta))^a$ near zero, $0<\nu<2$ and $a\in\R$. For the exact model, integration gives $H_b(s)\sim s^\nu(\log s)^a/\nu$ and $\mathcal J_b(s)\sim H_b(s)/\nu$, by differentiating the comparison functions. Comparison with constant multiples of the model gives the same orders. At $\gamma+\nu=2$ the strong inequality holds exactly for $a\ge0$. A slowly varying loss of small deflections can therefore reverse the conclusion at the critical power.

\subsection{The square-root estimate with weight \texorpdfstring{$A$}{A}}
We prove sufficiency. We use $F,m,G,U,T,D$ as in Section~\ref{direct}. For large $s$,
\[
 H_*(s)\lesssim J_*(s)\lesssim H_*(s)\log s,\qquad J_*(s)=o(s^2).
\]
The first comparisons follow by splitting at $1/s$, the last by dominated convergence with majorant $\theta^2\beta(\theta)$ after division by $s^2$. Thus~\eqref{optimal} forces $\gamma>0$ and $A(s)\gtrsim s^2/\log s$. Both $A$ and $K$ are comparable at comparable arguments.

\begin{lemma}[Accumulation of small deflections]\label{accumulate}
For $L\ge1$ and $r\ge4L$ there is a symmetric angular probability $p_r(k,\dd\sigma)$ supported on $L/r\le\theta\le\pi/2$ such that for every $Z\in L^2(\mathbb S^{d-1})$,
\[
 A(r)\int\dd k\int p_r(k,\dd\sigma)|Z(k)-Z(\sigma)|^2
 \le C L^2 r^\gamma\iint b(\theta)|Z(k)-Z(\sigma)|^2\dd k\dd\sigma .
\]
Here the estimate itself holds for every fixed $\gamma>-d$.
\end{lemma}
\begin{proof}
Given $k$, draw $\sigma$ on the forward hemisphere with density
\[
 \frac{\min\{1,r^2\theta^2\}\, b(\theta)}
      {|\mathbb S^{d-2}|H_*(r)}
\]
with respect to surface measure. Set $k_0=k$, $k_1=\sigma$ and
$k_{j+2}=2(k_j\cdot k_{j+1})k_{j+1}-k_j$.
The successive points advance by $\theta$ along a great circle.
Stop at $n=\lceil L/(r\theta)\rceil$ and let $p_r(k,\cdot)$ be the law of $k_n$.
If $n>1$, then $L/r\le n\theta<2L/r\le1/2$. For $n=1$ the support claim is immediate.

The step $(k_j,k_{j+1})\mapsto(k_{j+1},k_{j+2})$ preserves the product of surface measures.
Indeed, for fixed $k_{j+1}$ we reflect $k_j$ in the line through $k_{j+1}$ and then exchange the two entries.
The angle is unchanged, so the same holds with the density above and on each set of fixed $n$.
Starting from $(k_n,k_{n-1})$ traces the path backwards, which proves symmetry.

On each such set, integrate
\[
 |Z(k_n)-Z(k_0)|^2\le n\sum_{j=0}^{n-1}|Z(k_{j+1})-Z(k_j)|^2.
\]
All summands have the same integral. The estimate follows on summing over $n$, since
$n^2\min\{1,r^2\theta^2\}\le4L^2$ and $H_*(1+r)\le4H_*(r)$.
\end{proof}

On $S=\{|v|>R,\,|w|\le B_0\}$ choose $L$ large and $R\ge C_*L$ so that $r\ge4L$.
Use this probability at each radius. Only for the difference term do we enlarge the domain to all directions at fixed $(V,r)$ and apply Lemma~\ref{accumulate}. For the reversed product keep the final angle, so $|v'|\asymp r\asymp |v|$ and $|w'|\gtrsim L$. The probability is reversible since its construction depends on $r$ and the relative directions alone.

Put $A_N=\min(A,N)$. Apply the decomposition preceding~\eqref{display:6.5} against $A_N(r)p_r$ on $S$. The difference term costs at most $CL^2 D$. After reversal the term with $G(v')^2 f(w')$ costs at most $CL^{-2}\int A_N G^2$, since $A_N(r)\lesssim A_N(|v'|)$ uniformly in $N,L$. The terms weighted by a Maxwellian in the fast variable cost $C\|G\|_2^2$. The left side controls $\int_{|v|>R}A_N G^2$. Absorbing for fixed large $L$, adding the bounded region and passing to the limit gives
\begin{equation}\label{a-tail}
 \int A(|v|)G(v)^2\dd v\le C(D+\|G\|_2^2).
\end{equation}
In particular $\int A f\le C(D+1)$. For a sequence with $D_n\to0$ these weighted densities are tight in the velocity variable. Indeed, applying $U^2\le2|U-U'|^2+2(U')^2$ with weight $A(r)$ gives
\[
 \int_{|v|>R} A f_n\le C L^2 D_n+C L^{-2}\int A f_n .
\]
The first term comes from the difference, and the second from $|w^\prime|\ge cL$ after reversal. First take the upper limit in $n$ and then increase $L$ with $R=C_*L$. The constant in the second term is independent of $L$.

\subsection{What the logarithm adds}\label{logcost}
From now on fix $L$ large. For $z=r\theta$,
\[
 J_*(r)\le C_L H_*(r)+C\int_{z\ge L}\log z\,\beta(\theta)\dd\theta .
\]
The first term covers $z<L$ by the pointwise comparison of the integrands. For the second term we use actual collisions.
Write $\Psi(X,Y)=(X-Y)\log(X/Y)$.

For $z\ge L\ge2$ and $Y\le X/z$ we have $X\log z\le2\Psi(X,Y)$. Otherwise $X\log z\le z\log z\,Y$. On $S$ we have $z\log z\le C|w'|^2$ and $r\le C|v'|$. Integrating over $S$ and these angles, retaining $|v'|\ge cR$ and $r\asymp|v'|$ before reversing the second term, gives
\begin{equation}\label{k-tail}
 \int_{|v|>R} K f\le C_L D+C_L\int_{|v|>cR} A f .
\end{equation}
Here the part $C_L H_*$ already costs $C_L\int_{|v|>R} A f$. For the rest, after reversal the retained comparison $r\asymp|v|$ gives $A(r)\le C A(|v|)$ even when the new partner $w$ is large, while the angular integral costs at most $C H_*(r)$ once the factor $z\log z$ has been paid by the initially slow partner through its second moment after impact. More explicitly, the reversed integral is bounded by
\[
 C\int_{|v'|>cR} A(|v'|) f(v')\dd v'
       \int |w'|^2 f(w')\dd w' .
\]
The second factor is $d$. Thus $K f_n$ is tight when $D_n\to0$. By~\eqref{optimal} this gives energy tightness, precisely the use of~\eqref{display:6.4} in Section~\ref{local:6.2.3}. For the fixed-angle estimate restrict first to $\delta\le r\le P_0$, where $r^\gamma$ has a positive lower bound. The part $r>P_0$ costs uniformly little by the second moment, and the small-ball estimate treats $r<\delta$. Thus $F_n\to m$ in $L^2$.

For a bound vanishing at equilibrium we need a centered version of~\eqref{k-tail}. Keep only slow partners with $f(w)\ge M(w)/4$.
The ball $|w|\le B_0$ carries at least $3/4$ of the mass, and this restriction discards at most $\frac14\int M=\frac14$.
For the fast particle take
\[
 \Omega=\{|v|>R,\ f(v)>|v|^2 M(v)\}.
\]
Then $M(v)M(w)\le 4X/|v|^2$. In the case $Y>X/z$, this is at most $Y/4$ for large $R$ since $z\le\pi r/2$. Hence $Y\le4|T'|^2$ and in either case
\[
 X\log z\le 2\Psi(X,Y)+4z\log z\,|T'|^2 .
\]
The $C_L H_*$ part on $\Omega$ costs $C_L\int A G^2$ since $f\le4G^2$ there. Reverse the large angles as before, using $|T'|^2\le2G(v')^2 f(w')+2M(v')G(w')^2$. For the first product put $z\log z$ on $|w'|^2$ as before. For the second use $z\log z\le C(1+|v'|)^2$ and the Gaussian moment. Consequently
\begin{equation}\label{center-tail}
 \int_\Omega K f\le C\left(D+\int A G^2+\|G\|_2^2\right)
 \le C'(D+\|G\|_2^2).
\end{equation}

\subsection{Eliminating the error and passing to entropy}\label{removing-error}
We apply Section~\ref{local:6.2.4} with $V=A$. Since $K(s)\lesssim A(s)\log(2+s)$, the first condition in~\eqref{optimal} implies $A(s)\to\infty$. Thus~\eqref{a-tail} gives~\eqref{local-error} by absorption. The only remaining point is the passage of the moment constraints. We need
\[
 \int \langle v\rangle^2 G_n^2=o(\tau_n)
 \qquad\text{when}\qquad D_n=o(\tau_n^2),\quad \tau_n=\|M^{1/4}G_n\|_2\to0.
\]
On $\Omega_n$ the left-hand integral is bounded by $C\int_{\Omega_n}K f_n=O(\tau_n^2)$ by~\eqref{center-tail}, since $\|G_n\|_2^2\lesssim\int A G_n^2=O(\tau_n^2)$. On its complement all polynomial moments of $G_n^2$ are uniformly bounded. Indeed, outside the fixed ball we have $f_n\le |v|^2M$. Write $w=\langle v\rangle^2$. For any $L\ge1$,
\[
 w\le LA+L^{-2}w^3/A^2 .
\]
The first term suffices where $w\le LA$, and the second elsewhere. Since $1/A$ grows at most polynomially, taking $L=\tau_n^{-2/3}$ bounds the contribution of $\Omega_n^c$ by $O(\tau_n^{4/3})$. This proves the required limit and hence $\int A G^2\le CD$.

The comparability of $K$ on dyadic intervals and its strict positivity on compact intervals (by~\eqref{moment-angle} and continuity) reduce the proof to the maximal weight. For the optimal weight $K(s)/(1+s)^2$, bounded speeds are covered by the square-root and spike estimates of Section~\ref{local:6.2.5}, using the stability just proved. Outside $\Omega$ at large speeds, $M\Phi(f/M)\le C\log |v|\,G^2$. Here $K(s)\log s/s^2\lesssim A(s)$. On $\Omega$ use $M\Phi(f/M)\le C(\langle v\rangle^2 f+f\log_+f)$. The first term is covered by~\eqref{center-tail}. Where $1<f\le A_1$ the second is absorbed by the first. For higher spikes use~\eqref{display:6.8}, since $J_*(1+s)\lesssim(1+s)^2$. This proves sufficiency.

\subsection{A cold background with a small algebraic tail}
A Gaussian shifted by a distance $z$ from the origin loses order $z^2$ in its log density. A small algebraic component reduces this loss to order $\log(1+z)$ for large $z$. We use the same algebraic density for the fast particles, translating it in two opposite directions to keep the momentum zero. Translation will also let us test a collision law that changes rapidly with speed.

Take a probability density $P(v)$ proportional to $(1+|v|)^{-m}$, where $m$ will be chosen large, and put $e=\int |v|^2P(v)\dd v$. For $|u|=R$ write
\begin{equation}\label{algebraic}
 f_R(v)=(1-p)M_{t^{-2}}(v)+\tau P(v)+\alpha\big(P(v-u)+P(v+u)\big),
 \qquad p=\tau+2\alpha .
\end{equation}
Here $1\le t\le2$, $\tau,\alpha>0$ and $p<1$. The energy is $d$ precisely when
\[
 (1-p)d/t^2+h=d,\qquad h=pe+2\alpha R^2 .
\]
We will use the bound $H(f_R\mid M)\le d\log t+Cp+h$. Indeed write $f_R=g+j$ with $g=(1-p)M_{t^{-2}}$. Then $g/M\le t^d$ and $g\log(1+j/g)\le j$. Since $f_R$ is bounded above uniformly, $\log(f_R/M)\le C+|v|^2$. Integrate $g\log(g/M)+g\log(1+j/g)+j\log(f_R/M)$.

We claim that for $R\ge1$
\begin{equation}\label{algebraic-cost}
 D_B(f_R)\le C\tau+C_\tau\big(\alpha K(R)+\alpha^2\big).
\end{equation}
The first constant is independent of $\tau$ and both are independent of $t,\alpha,R$. We give the argument in a form that also applies to the exponential moment test and to speed-dependent angular laws.

\emph{Separating the products.}
By collision reversal it suffices to integrate over $X\ge Y$ and double the result. If we estimate the logarithm separately for each pair of components of the mixture, we lose the benefit of the algebraic background. Instead we keep the logarithm of the full ratio $X/Y$ and split the expression multiplying it. For an incoming product $U$ with outgoing value $U'$ set
\[
 L(U,U')=(U-U')\log(X/Y)+(X-Y)(U/X-U'/Y).
\]
The second term sums to zero with the original mixture coefficients. It lets us use either the loss of an individual product or the loss of the whole mixture, whichever is smaller. Indeed, the weighted sum of $L$ equals $(X-Y)\log(X/Y)$. If $U\le U'$ then $L\le0$. Otherwise put $\lambda=\log(U/U')$. We have
\[
 L(U,U')\le U\min\{\lambda^2,\lambda,2\log(X/Y)\}.
\]
To see the first two bounds, put $s=XU'/(YU)$. Subtracting $(U-U')\lambda$ from $L$ gives
\[
 U(\log s-s+1)+U'(\log(1/s)-1/s+1)\le0.
\]
Now use $1-e^{-\lambda}\le\min(1,\lambda)$. For the last bound, drop the terms with $U'$ and use $1-Y/X\le\log(X/Y)$. We may thus bound the sum by the sum of the positive parts before integrating.

\emph{From displacement to angular cost.}
For a product with centers $u_1,u_2$ put $S=1+|v-u_1|+|w-u_2|$ and $z=r\theta$. The displacement of either particle is at most $z$. Each translated factor has log loss at most $m\log(1+z)$ by the triangle inequality. A centered Gaussian has log loss at most $CS(z+z^2)$ by expanding the square. The same bound holds for a sum of such factors, since the ratio of two sums is bounded by the largest corresponding ratio. Thus $L_+\le C U S^2 z^2$, using $\lambda^2$ for $z\le1$ and $\lambda$ for $z>1$.

For two background particles expand the two centered terms of~\eqref{algebraic}. The Gaussian product is invariant. The other coefficients are at most $\tau$, and $r\le S$, so $z^2\le C S^2\log(1+z^2)$. In products with a translated factor keep the background together. It lies between $\tau P$ and $C P$, so for $z\ge1$ its log loss is at most $C_\tau\log(1+z^2)$. In both cases we can therefore use
\[
 L_+\le C_* U S^4\log(1+z^2),
\]
where $C_*$ is independent of $\tau$ in the first case.

\emph{Averaging the relative speed.}
After angular integration put $J(r)=r^\gamma J_*(r)$ and $s=\max(1,|u_1-u_2|)$. For $r\ge1$ dyadic comparison gives $J(r)\le C J(s)\max(r/s,s/r)^N$ for some finite $N$. Both ratios are at most $2S$ by the triangle inequality. For $r<1$ we have $J(r)\le C r^\gamma$ and $s\le2S$, so comparison of $J(1)$ and $J(s)$ gives
\[
 J(r)\le C J(s) S^N\big(1+\mathbf1_{\{r<1\}} r^\gamma\big).
\]
Choose $m>N+d+6$. After multiplication by $S^{N+4}$ the product $U$ is bounded by a constant times the product of two translated copies of $(1+|v|)^{-d-1}$. They are bounded and integrable. For the singular term bound one copy by its supremum and use $\gamma>-d$. This proves a uniform bound $C_* J(s)$ for each product. The centers are either equal or separated by $R$ or $2R$. Since $J(R)\asymp K(R)$ for $R\ge1$, the coefficients in~\eqref{algebraic} give~\eqref{algebraic-cost}.

\emph{The two lower bounds.}
Choose $t>1$ close enough to one that $d\log t+d-d/t^2<H_0$. For all sufficiently small fixed $\tau>0$ take
\[
 \alpha=\frac{d-d/t^2-\tau(e-d/t^2)}{2(R^2+e-d/t^2)} .
\]
Then $\alpha\asymp R^{-2}$, the energy is exact, and the entropy bound holds for all large $R$. Near zero a fixed multiple of $M_{t^{-2}}$ strictly exceeds $M$ even if the multiplier is slightly below one. Thus $E_W(f_R)\ge b>0$ uniformly for small $\tau$ and large $R$, by integration over a fixed ball and positivity of $W$. On $|v-u|\le1$ we have $f_R\gtrsim\alpha$ and $\log(f_R/M)\gtrsim R^2$, giving $E_W(f_R)\gtrsim\alpha R^2W(R)$.

\begin{proof}[Conclusion of the proof of Theorem~\ref{exact}]
If $D_B\ge c E_W$, first choose $\tau$ so small that $C\tau<cb/4$. With this $\tau$ fixed the term $C_\tau\alpha^2$ is also less than $cb/4$ for all large $R$. Together these two terms cost at most $cb/2\le D_B(f_R)/2$. Absorbing them gives $cb\le D_B(f_R)\le 2 C_\tau\alpha K(R)$. Since $\alpha\asymp R^{-2}$, the cold ball gives the positive lower limit in~\eqref{optimal}. The fast ball gives $c'\alpha R^2 W(R)\le 2C_\tau\alpha K(R)$ and hence the second condition. Section~\ref{removing-error} proved sufficiency.
\end{proof}

\section{Sharp weights under an exponential moment bound}\label{moments-section}

For hard spheres, an entropy cap alone allows an arbitrarily small fraction of particles to carry a fixed fraction of the energy to infinity. What changes if we impose a common bound on an exponential moment? The answer depends on the order of that moment. In particular, a bound on $\int e^{a|v|}f$ suffices for the strong hard-sphere inequality, whereas no order strictly below one suffices.

Fix $0<\eta\le2$, $a>0$ (with $a<1/2$ if $\eta=2$) and
$B_{\exp}<\infty$ strictly larger than $\int e^{a|v|^\eta}M$. Consider
\[
 \mathcal E=\left\{ f\in\mathcal F_{H_0}:\ \int e^{a|v|^\eta}f(v)\dd v\le B_{\exp}\right\}.
\]
The constants below may depend on $d,H_0,a,\eta,B_{\exp}$, the kernel and the chosen weight. This is an integral hypothesis. It permits zeros and arbitrarily high density spikes. It differs from the tail equivalence in~\cite[Conjecture~4]{DMV}.

\begin{theorem}[Sharp gain from an exponential moment]\label{expo}
Let $B=r^\gamma b(\theta)$ with $\gamma>-d$ and assume~\eqref{moment-angle}. For every profile $W$ as in Theorem~\ref{exact},
$D_B\ge c E_W$ uniformly on $\mathcal E$ for some $c>0$ if and only if
\[
 W(R)\lesssim W_\eta(R):=R^{\gamma+\eta-2} H_*(R^{1-\eta/2})
 \qquad(R\ge1).
\]
In particular, for $0<\nu<2$ and $\beta(\theta)\asymp\theta^{-1-\nu}$ near zero the largest power is
\begin{equation}\label{gain}
 q_\eta=\gamma+\nu-2+(1-\nu/2)\eta .
\end{equation}
For finite angular mass the largest power is $\gamma+\eta-2$. For $\beta(\theta)\asymp\theta^{-1}$ near zero the optimal weight acquires an additional factor $\log R$ if $\eta<2$. At $\eta=2$ the optimal weight is comparable to $R^\gamma$ for every law satisfying~\eqref{moment-angle}.
\end{theorem}

Even a moment of very low positive order makes the energy tails uniformly small. This removes the first condition in~\eqref{optimal}. There is still a test on a distant ball. The mass there may be exponentially small, but it occurs on both sides of the inequality and cancels in their ratio. We must therefore determine how much entropy the collisions can dissipate per fast particle.

The relevant angular scale is $R^{\eta/2-1}$. Indeed,
\begin{equation}\label{truncate-kick}
 R^2 W_\eta(R)=R^\gamma\int_0^{\pi/2}
    \min\{(R\theta)^2,R^\eta\}\beta(\theta)\dd\theta .
\end{equation}
When $z=R\theta$ is large, the initially slow partner reaches a speed at least $cz$. In the reversed collision one term contains the Maxwellian at this output and allows a factor $e^{c' z^2}$. The other uses the moment bound on the fast output and allows a factor $e^{c'R^\eta}$. The smaller exponent is decisive. We first prove the square-root estimate needed to control both terms, then use this angular integral to estimate the weighted entropy.

To read off the powers, split $H_*(s)$ at $1/s$. As $s\to\infty$ this gives orders $s^\nu$, $\log s$ and $1$ for power singularities with $\nu>0$, the logarithmic singularity and finite angular mass, respectively. At $\eta=2$ the argument of $H_*$ stays equal to one.

\subsection{Stability when the weight can decay}\label{weighted-stability}
We first prove for all $\gamma>-d$ that
\begin{equation}\label{heavy-stability}
 t^2:=\int A(|v|)G^2\dd v\le C D_B,\qquad G=\sqrt f-m .
\end{equation}
Here $A$ and $1/A$ grow at most polynomially by~\eqref{count}. They are comparable at comparable speeds above one. The exponential bound makes $t$ uniformly bounded.

On $S$ of Section~\ref{direct} integrate the decomposition
$G(v)F(w)=T-T'+T'-m(v)G(w)$ against $A(r)p_r$ from Lemma~\ref{accumulate}, after squaring. With $R\ge C_* L$ we obtain
\begin{equation}\label{expo-tight}
 \int_{|v|>R} A(|v|)G^2\dd v
 \le C L^2 D_B+C(e^{-cL^\eta}+e^{-cR^2})t^2 .
\end{equation}
Indeed the first reversed product costs at most $Ct^2\int_{|w|\ge cL}f(w)\dd w$. In the other product $M(v')G(w')^2$ we have $|v'|\asymp r$, $|w'|\le Cr$ and hence $A(r)/A(|w'|)\le C(1+|v'|)^N$ for some fixed $N$. The Gaussian absorbs this power and supplies $e^{-cR^2}$. The unprimed Gaussian term has the same bound. These constants are independent of $L,R$.

Consider a sequence with $D_n\to0$. Let $P$ denote spherical averaging. The fixed-angle argument of Section~\ref{local:6.2.1} gives, at each $V,r$, for the angular function $Z$,
\begin{equation}\label{at-radius}
 \int |(I-P)Z|^2\dd k
 \le C r^{-\gamma}\iint B(r,\theta)|Z(k)-Z(\sigma)|^2\dd k\dd\sigma .
\end{equation}
Apply this to $U_n$ on $\delta\le r\le P_0$. On $r>P_0$ one speed exceeds $P_0/2$, and on $r<\delta$ the small-ball estimate of Section~\ref{local:6.2.3} applies. Both omitted squared norms are uniformly small as $P_0\to\infty$ and $\delta\downarrow0$. Thus vanishing dissipation gives $\|(I-P)U_n\|_2\to0$. The common exponential moment gives energy tightness, so the correlation argument of that section proves $F_n\to m$ in $L^2$.

We can now use Section~\ref{local:6.2.4} with $V=A$, even when $A$ tends to zero. Indeed, fix $L$ large in~\eqref{expo-tight} and then $R$ large enough to absorb the last term after adding the contribution on $|v|\le R$. This gives~\eqref{local-error}. On annuli of relative speeds the required angular estimate is precisely~\eqref{at-radius}. For the constraints, the common exponential moment gives uniform bounds on all polynomial moments of $G_n^2\le f_n+M$. Thus the estimate $w\le LA+L^{-2}w^3/A^2$ from Section~\ref{removing-error} applies on the entire space, with $w=\langle v\rangle^2$. Along the contradiction sequence of Section~\ref{local:6.2.4}, take $L=\tau_n^{-2/3}$ to get $\int wG_n^2=O(\tau_n^{4/3})$. This completes the proof of~\eqref{heavy-stability}.

\subsection{Which particle controls the reversed collision?}\label{reverse-expo}
Extend $W_\eta$ constantly below one. We have $W_\eta(R)\lesssim R^\gamma$ by~\eqref{truncate-kick} and $W_\eta(R)\lesssim A(R)$ by monotonicity. Spikes $f>A_1$ satisfy~\eqref{display:6.8} also for negative $\gamma$, since the chosen partners give $r\asymp\langle v\rangle$. Thus on spikes the term $W_\eta f\log f$ is controlled. We still need to control the energy part, including on spikes.

As in Section~\ref{logcost}, take $|v|>R$, $|w|\le B_0$ and $f(w)\ge M(w)/4$.
Where $f(v)<e^{16}M(v)$ the entropy density is at most $C G(v)^2$.
On the remaining set write $l=\log(f(v)/M(v))$ and put
\[
 \rho_v=\min(1,l/|v|^2),\qquad z=r\theta,\qquad
 h=\rho_v\min(z^2,r^\eta).
\]
We keep $\rho_v$ independent of the partner and the angle. By~\eqref{truncate-kick} the full angular integral of $r^\gamma h$ is then $\rho_v r^2 W_\eta(r)$.
The part $z<L$ costs at most $C_L A(r)$, and hence at most $C_L t^2$ after integration against $X$ on these pairs, since $f(v)\le 4G(v)^2$.

For $z\ge L$ we have $|w'|\ge z/(2\pi)$ and $r/4\le |v'|\le 2r$, $|w'|\le 2r$ by~\eqref{display:6.3}.
Choose $\lambda>0$ so small that
\[
 \lambda h\le \min\{l/2,\,|w'|^2/8,\,a|v'|^\eta/2\}.
\]
Indeed $h\le \rho_v r^2\le 4l$, $h\le z^2$ and $h\le r^\eta$.
If $X\ge e^{1+\lambda h}Y$, then $\Psi(X,Y)\ge \lambda h X/2$.
In the other case
\[
 M(v')M(w')=M(v)M(w)\le 4e^{-l}X\le 4e^{1-l/2}Y\le Y/4.
\]
Thus $Y\le 4|T'|^2$ in this case. Together the two bounds give
\[
 hX\le C_\lambda\Psi(X,Y)+4h e^{1+\lambda h}|T'|^2 .
\]

We can use the two tail bounds separately by expanding the difference in the right order. Write $x=v'$, $y=w'$ and use
\[
 T'=G(x)m(y)+F(x)G(y).
\]
The first product places a Maxwellian at the initially slow particle's output.
Since $h\le z^2$, we have $h e^{1+\lambda h}M(y)\le C e^{-c|y|^2}$.
In the second product the exponential moment of the fast particle absorbs the change of weight. By the polynomial bound following~\eqref{expo-tight},
\[
 \frac{A(r)}{A(|y|)}h e^{1+\lambda h}
 \le C(1+|x|)^{N+\eta}e^{a|x|^\eta/2}
 \le C' e^{a|x|^\eta}.
\]
Use these bounds before reversing the collision, while $A(r)\asymp A(|x|)$ is still available.
After reversal retain only $z\ge L$ and use $r^\gamma\int_{z\ge L}\beta\le C A(r)$.
The contribution of the squared difference $|T'|^2$ is at most
\begin{align*}
 &C\int A(|x|)G(x)^2\dd x\int e^{-c|y|^2}\dd y\\
 &\quad+C\int e^{a|x|^\eta} f(x)\dd x
                   \int A(|y|)G(y)^2\dd y
 \le C' t^2 .
\end{align*}
The last inequality uses precisely the assumed exponential moment.

The chosen partners carry at least half the mass, and $r\asymp |v|$ on these pairs.
Since $W_\eta$ is comparable at comparable speeds, the full angular integral above and~\eqref{heavy-stability} give
\[
 \int_{|v|>R,\,l\ge16} W_\eta(|v|)f(v)\min(l,|v|^2)\dd v\le C D_B .
\]
On $l\ge16$ the entropy density is at most $fl$. If $l>|v|^2$, then $\log f=l-|v|^2/2-(d/2)\log(2\pi)\ge l/4$ for $R$ sufficiently large. In particular $f>A_1$, so~\eqref{display:6.8} controls the excess. Bounded speeds follow from the same spike bound and~\eqref{heavy-stability}. This proves sufficiency.

\subsection{A hot population on a distant shell}\label{hot-expo}
We again place two identical populations at $u$ and $-u$ with $|u|=R$. We now need their masses to decrease fast enough to respect the exponential moment bound, yet slowly enough for the particles to remain visible against the Maxwellian.

Choose $\rho>a$, with $\rho<1/2$ if $\eta=2$, and then $\delta>0$ so small that $A=a(1+\delta)^\eta<\rho$. Put $B'=1+a(1+1/\delta)^\eta$ and take a probability density
\[
 Q(x)=Z^{-1}\exp\{-B'\max(1,|x|)^\eta\},\qquad e=\int |x|^2 Q(x)\dd x .
\]
For $p_R=e^{-\rho R^\eta}$ put
\[
 f_R(v)=(1-2p_R)M_{t^{-2}}(v)+p_R\big(Q(v-u)+Q(v+u)\big),
 \qquad t^2=\frac{d(1-2p_R)}{d-2p_R(e+R^2)} .
\]
Mass, momentum and energy are exact. For large $R$, $t\ge1$ and $t\to1$. The entropy estimate following~\eqref{algebraic} gives $H(f_R\mid M)\to0$. The cold contribution to the exponential moment is at most $t^d$ times the Maxwellian value. For the translated part use
\[
 e^{a|x+u|^\eta} Q(x)\le Z^{-1}\exp\{AR^\eta-\max(1,|x|)^\eta\}.
\]
For $|x|\le\delta R$ use $|x+u|\le(1+\delta)R$, and otherwise use $|x+u|\le(1+1/\delta)|x|$. Multiplication by $p_R$ makes the integral tend to zero. Thus $f_R\in\mathcal E$ for large $R$. On $|v-u|\le1$,
\[
 \log(f_R/M)\ge (R-1)^2/2-\rho R^\eta-C\gtrsim R^2 .
\]
Here the choice $\rho<1/2$ matters precisely at $\eta=2$. Thus $E_W(f_R)\gtrsim p_R R^2 W(R)$.

To bound production use the linear expression $L(U,U')$ from Section~\ref{endpoint}. We claim that for every product in the expansion, with the same $S$ and $z$ as there,
\begin{equation}\label{shell-cost}
 L_+\le C U S^2\min(z^2,r^\eta).
\end{equation}
For the product of the two cold Gaussians, $U=U'$ by energy conservation, so $L_+=0$. The map $s\mapsto\max(1,s)^{\eta/2}$ is $1$-Lipschitz on $[0,\infty)$. Its value at the incoming distance to the center is at most $S$, and a displacement of length at most $z$ increases it by at most $z$. Squaring gives a log loss of at most $B'(2Sz+z^2)$ for either translated factor. This gives the quadratic bound exactly as before.

It remains to bound $L_+$ by $CUS^2r^\eta$. If $r\le1$, use $z^2\le(\pi/2)^2r^2\le(\pi/2)^2r^\eta$ in the quadratic bound. For $1\le r\le S$, we have $z\le\pi S/2$. Divide each displacement into steps of length at most one. Along the segment the distance from the relevant center is at most $S+z$. The log loss at each step is bounded by its length times $C(S+z)$, both for the Gaussian and for a translated factor. Adding the losses gives $\lambda\le C(S+z)z\le CS^2$. The linear bound $L\le U\lambda$ where $U>U^\prime$ now suffices, since $r^\eta\ge1$.

Finally, if $r>S$, the centers must be distinct, so $R\le r+S\le2r$. All incoming and outgoing speeds are then at most $Cr$ by conservation of energy. The upper bound on $f_R$ and the single term $p_R Q(v-u)$ give
\[
 -C(R+|v|)^\eta\le\log f_R(v)\le C .
\]
Consequently $\log(X/Y)\le Cr^\eta$ in this case. The last bound for $L$ proves~\eqref{shell-cost}.

After angular integration the cost is $J(r)=r^2W_\eta(r)$ for $r\ge1$ by~\eqref{truncate-kick}. It is comparable on dyadic intervals by~\eqref{count}, and for $r<1$ the angular integral with the kinetic factor is at most $Cr^{\gamma+2}$. The relative speed estimate following~\eqref{algebraic-cost} applies unchanged because both the cold and the translated densities are bounded by $C_m(1+|x|)^{-m}$ for every $m>0$, with $x$ measured from the corresponding center. Thus
\[
 D_B(f_R)\le C\big(p_R R^2 W_\eta(R)+p_R^2\big)\lesssim p_R R^2 W_\eta(R).
\]
Indeed dyadic comparison bounds $1/J(R)$ by a power of $R$.

\begin{proof}[Conclusion of the proof of Theorem~\ref{expo}]
The estimates on the unit ball about $u$ and on production contain the same factor $p_R R^2$. Cancelling it in $cE_W(f_R)\le D_B(f_R)$ gives $W(R)\lesssim W_\eta(R)$ for large $R$. This extends down to $R=1$ by local boundedness of $W$ and positivity and continuity of $W_\eta$. The converse follows from Section~\ref{reverse-expo}.
\end{proof}

\subsection{From moment creation to a rate after positive time}
Here is one consequence for conservative homogeneous solutions with the normalized invariants, absolutely continuous finite entropy and $H'(t)\le-D_B(f_t)$ almost everywhere. Fix $t_0>0$. For the cutoff kernels and solutions of Alonso, Ca\~nizo, Gamba and Mouhot~\cite[Theorem~1]{ACGM}, $0<\gamma\le2$, the moment of order $\eta=\gamma$ is uniformly bounded on $[t_0,\infty)$ for some positive coefficient. Thus $q_\eta=2\gamma-2$. For the three-dimensional non-cutoff kernels and weak solutions in Fournier~\cite[Theorem~2 and the remark following it]{Fou}, $0<\gamma\le1$, $0<\nu<2$, the corresponding order is
$\eta=\min(2,2\gamma/(2-\nu))$. Fournier normalizes the second moment to one. Writing $v=\sqrt d\,u$ takes it to $d$ and sends time $t$ in our variables to time $d^{\gamma/2}t$ in his variables. The coefficient in the exponential is rescaled accordingly and can be decreased. Here $q_\eta=2\gamma+\nu-2$ when $\gamma+\nu\le2$, and $q_\eta=\gamma$ otherwise. Consequently in either setting (taking $\nu=0$ for cutoff), for $2\gamma+\nu\ge2$,
\[
 H(f_t\mid M)\le e^{-c(t_0)(t-t_0)}H(f_{t_0}\mid M),\qquad t\ge t_0 .
\]
Indeed fix $H_0>H(f_{t_0}\mid M)$, enlarge the moment cap to include $M$ strictly and apply Theorem~\ref{expo} with $q=0$ before integrating. The condition describes the reach of this argument. Sharpness among states with the indicated moment gives no converse for solutions.

\section{Uniform bounds for grazing collisions and Landau diffusion}\label{grazing}
What remains of the proof if the available angles all tend to zero? There are two places where Section~\ref{direct} uses a fixed range of angles. For compactness we can recover a fixed deflection by following short arcs, as in Lemma~\ref{accumulate}. The harder point is the logarithm in the spike estimate. At the diffusion endpoint only a quadratic form remains. We recover the logarithm by counting how many angular scales see a given spike.

The passage from grazing Boltzmann collisions to the Landau diffusion operator is classical~\cite{Des92,Vil98,AV04}; for sharp unified operator bounds see He~\cite{He18}, for uniform estimates on the linearized operator and solutions near a global Maxwellian see Duan, He, Yang and Zhou~\cite{DHYZ}, and for the gradient-flow perspective on the grazing limit see~\cite{CDW22,CDDW24}.

\subsection{A normalized family}
Fix $0<\nu_0<2$, $0<\delta\le1$, and $\nu_0\le\nu<2$. In the folded convention take
\begin{equation}\label{normalized}
 b_{\nu,\delta}(\theta)\sin^{d-2}\theta
 =(2-\nu)\delta^{\nu-2}\theta^{-1-\nu}\mathbf 1_{(0,\delta)}(\theta).
\end{equation}
The second angular moment in the polar variable is one. Denote the production for $r^\gamma b_{\nu,\delta}$ by $D_{\gamma,\nu,\delta}$. For $\nu=2$ use instead
\[
 D_{L,\gamma}=\int r^\gamma\sum_{i<j}|L_{ij}U|^2\dd v\dd w,\qquad
 L_{ij}=u_i(\partial_{v_j}-\partial_{w_j})-u_j(\partial_{v_i}-\partial_{w_i}),\quad u=v-w .
\]
Here $U=\sqrt{f(v)f(w)}$. Use weak derivatives off $r=0$, with infinite production if the indicated weighted square densities are not integrable or the derivatives are not represented by functions there. For smooth positive $f$ the integrand is the usual Landau expression up to normalization, since the derivatives give $U/2$ times the components of $u\wedge(\nabla\log f(v)-\nabla\log f(w))$.

\begin{theorem}\label{uniform}
Fix $\Gamma>0$. There is $c=c(d,H_0,\nu_0,\Gamma)>0$ such that for all $f\in\mathcal F_{H_0}$, $0\le\gamma\le\Gamma$, $\nu_0\le\nu\le2$, $\gamma+\nu\ge2$ and $0<\delta\le1$,
\[
 \mathcal D(f)\ge c E_{\gamma+\nu-2}(f),\qquad
 \mathcal D=\begin{cases}
 D_{\gamma,\nu,\delta}&\nu<2,\\
 D_{L,\gamma}&\nu=2.
 \end{cases}
\]
For each fixed $\gamma>-d$ the uniform Landau inequality $D_{L,\gamma}\ge cE_q$ on $\mathcal F_{H_0}$ holds exactly for $\gamma\ge0$ and $q\le\gamma$.
\end{theorem}

For example one may let $\delta\downarrow0$ and $\nu\uparrow2$ simultaneously along $\gamma=2-\nu$: the unweighted constant stays strictly positive all the way to the Maxwellian Landau point $(\gamma,\nu)=(0,2)$. The Landau statement is a direct functional inequality for the quadratic diffusion form, requiring neither convergence of solutions nor convergence of optimal constants. Desvillettes and Villani~\cite{DV} established the unweighted hard-potential Landau estimate (see also Carrapatoso~\cite{Car15} for sharp exponential relaxation rates). For soft and Coulomb Landau potentials via weighted Fisher information see~\cite{Des15,CDH17}, and for recent monotonicity theorems for Fisher information in the Landau and Boltzmann equations see~\cite{GSi25,ISV26}. For a different approach via relative Fisher information, under a smallness condition involving the fourth moment and the $L^2$ norm in three dimensions, see Desvillettes~\cite[Theorem~1]{Des24}.

\subsection{Transferring a deflection to smaller angles}
At fixed $(V,r)$ and for $Z\in L^2(S^{d-1})$, let $A_Z(\theta)$ be the integral in $k$ of the mean square difference $|Z(k)-Z(\sigma)|^2$ at angle $\theta$, averaging over uniform tangent directions at $k$. In dimension two these are the two possible signs. For $0<t\le1/4$, choose the angle uniformly in $(t,2t)$ and the tangent direction uniformly at $k$. Denote this probability by $p_t(k,\dd\sigma)$. Thus
\[
 B_Z(t)=\int\dd k\int p_t(k,\dd\sigma)|Z(k)-Z(\sigma)|^2
       =\frac1t\int_t^{2t} A_Z(x)\dd x .
\]
Write $\mathcal A(Z)$ for the integral of squared differences against $b_{\nu,\delta}\dd k\dd\sigma$ when $\nu<2$, and for $4\int|\nabla_k Z|^2\dd k$ when $\nu=2$. Then
\begin{equation}\label{band}
 B_Z(t)\le C_d t^\nu\mathcal A(Z).
\end{equation}

To see where the normalization enters, split a great-circle arc at its midpoint. Both halves have the same distribution after a uniform orthogonal change of coordinates, so $A_Z(2x)\le4A_Z(x)$. For $\nu<2$ put
\[
 J(s)=\int_0^s A_Z(x)x^{-1-\nu}\dd x,\qquad \alpha=2-\nu .
\]
A change of variables gives $J(2s)\le 2^\alpha J(s)$. Choose $n\ge0$ with $1/2<2^n\delta\le1$. Since $2t\le1/2$,
\[
 J(2t)\le 2^{n\alpha}J(\delta)\le\delta^{-\alpha}J(\delta).
\]
We may suppose $J(\delta)<\infty$. The same doubling estimate now shows that a single annulus accounts for at most a fraction $1-2^{-\alpha}$ of the integral. In particular,
\[
 t^{-\nu} B_Z(t)
 \le 8\bigl[J(2t)-J(t)\bigr]
 \le 8(1-2^{-\alpha})J(2t)
 \le 8\alpha\delta^{-\alpha}J(\delta).
\]
The last expression is $8\mathcal A(Z)/|\mathbb S^{d-2}|$. This proves the estimate uniformly up to $\nu=2$ from below.

For diffusion, integrate along the great circle and use Cauchy--Schwarz. Rotation invariance gives $A_Z(\theta)\le\theta^2\int|\nabla_k Z|^2\dd k$ for smooth $Z$, and hence~\eqref{band}. We explain how to use this argument with only the weak derivatives in the definition of $D_{L,\gamma}$.

\subsection{Uniform control of the tails and of density spikes}
For any measurable $t=t(r)\in(0,1/4]$ and $Z=U$ or $T$ we claim
\begin{equation}\label{bandfull}
 \int r^\gamma t(r)^{-\nu}\int p_{t(r)}(k,\dd\sigma)|Z-Z'|^2\dd v\dd w
 \le C_{d,\Gamma}\mathcal D .
\end{equation}
It suffices to take $Z=U$ since the Maxwellian product is invariant. For $\nu<2$, integrate~\eqref{band} in the center and radius and use the square-root bound. For $\nu=2$, along a unit-speed great circle $k(x)$ at fixed $(V,r)$, a smooth function $F$ satisfies
\[
 2\frac{\dd}{\dd x}F(V+rk/2,V-rk/2)
   =\sum_{i,j}k_i\dot k_j L_{ij}F .
\]
Indeed $k\cdot\dot k=0$ and $|k|=1$. Thus the squared derivative is bounded by $\tfrac14\sum_{i,j}|L_{ij}F|^2$. Integrate as above, restricting both sides to $r>4\varepsilon$.

Take $F=U*\rho_\varepsilon$ with a smooth nonnegative radial mollifier of mass one supported in the $\varepsilon$-ball in $\mathbb R^{2d}$. On $r>4\varepsilon$,
\[
 L_{ij}F=(L_{ij}U)*\rho_\varepsilon .
\]
In fact the linear vector field generating $L_{ij}$ is skew-symmetric and annihilates the radial kernel. Moving the derivative onto the integration variable therefore gives the identity by the weak definition, with all tests supported off the diagonal. The relative speed at a point sampled by the convolution differs from $r$ by at most $2\varepsilon$, so its $\gamma$-th power is at least $2^{-\Gamma}r^\gamma$. Jensen's inequality followed by integration bounds the truncated energy by $2^\Gamma D_{L,\gamma}$. Now $F$ tends to $U$ almost everywhere. The same holds at the outgoing pair by invariance of surface measure under the angular averaging. Fatou's lemma gives~\eqref{bandfull}.

For fixed $t=1/4$, inequality~\eqref{bandfull} transfers the grazing singularity to the fixed band $[1/4,1/2]$ even when $\delta<1/4$ (where $b_{\nu,\delta}$ vanishes), so the angular Poincar\'e argument gives~\eqref{display:6.2} with $C\mathcal D$ times the inverse kinetic lower bound. On $S$ take $t(r)=\min(L/r,1/4)$, choosing $C_*$ large enough that $L/r\le1/4$ on $S$. In the difference term enlarge $S$ to all pairs at the radii in use before applying~\eqref{bandfull}. This costs at most $C L^\nu\mathcal D$ with weight $r^\kappa$. The primed products retain the geometry of~\eqref{display:6.3}. Thus~\eqref{display:6.4} and~\eqref{display:6.5} hold uniformly for $2\le s\le\gamma+\nu\le\Gamma+2$. The two compactness arguments use only these estimates and the fixed-band bound. In particular a contradicting sequence may have varying $\gamma,\nu,\delta$ since for $0<\rho<1$ the kinetic lower bound on $r\ge\rho$ is at least $\rho^\Gamma$. We obtain~\eqref{display:6.7} uniformly.

For the entropy step use the partners of Section~\ref{local:6.2.5}. For each $v$ they occupy a set of $w$ of uniformly positive measure, and $f(w)\ge a_0$ there. Restrict $\sigma$ to $t<\theta<2t$. This leaves measure at least $ct^{d-1}$ in $\dd w\dd\sigma$. For each fixed $\sigma$, the inverse of either output map on this set is $Ct^{-2}$-Lipschitz by the same geometric estimate as in that section. The measure where either output density exceeds $L$ is therefore at most $Ct^{-2d}/L$. This coarse power suffices. Take $L=L_0 t^{-(3d-1)}$ with $L_0$ large enough to keep at least half the partners and directions.

On the remaining set $X\ge a_0 f(v)$ and $Y\le L^2$. Hence $|U-U'|^2\ge a_0 f(v)/4$ whenever $f(v)>Kt^{-N}$, with $N=2(3d-1)$ and $K\ge\max(2,4L_0^2/a_0)$. The density of $p_t$ relative to surface measure is at least $c_dt^{1-d}$ on this band. Using $r^\gamma\ge c\langle v\rangle^\gamma$ for the chosen partners, we deduce from~\eqref{bandfull} that
\[
 \int_{f>Kt^{-N}}\langle v\rangle^\gamma f(v)\dd v\le C t^\nu\mathcal D .
\]
Sum over $t=2^{-j}/4$, $j\ge0$. Put $A=K4^N$ and $B=2^N$. If $AB^{n+1}\le x<AB^{n+2}$ for some $n\ge0$, then at least $n+1$ thresholds $AB^j$ are strictly below $x$, while $\log x\le(n+1)\log(AB^2)$. The sum on the right is bounded by $C\mathcal D/(1-2^{-\nu_0})$. Taking $A_1=AB$ as the spike threshold gives~\eqref{display:6.8} uniformly. Since $0\le\gamma+\nu-2\le\gamma$, the entropy comparison of Section~\ref{local:6.2.5} completes the lower bound.

\subsection{Sharpness for diffusion}
For $\nu<2$ the converse for each fixed kernel follows from Section~\ref{mixtures}. For diffusion, give all three Gaussian populations the same temperature and separate their centers. A pair from a single population then contributes zero to the angular derivative. The other pairs carry a small mass factor, while the separation fixes the energy of the fast population.

Fix $t>1$ close to one, let $G=M_{t^{-2}}$, and take $|u|=R$. Put
\[
 f_R=(1-2a)G+aG(\,\cdot-u)+aG(\,\cdot+u),\qquad
 2aR^2=d(1-t^{-2}).
\]
Mass, momentum and energy have the prescribed values. By convexity the relative entropy is at most $d\log t$, so the same $t$ works for all large $R$. On a fixed ball about zero, $f_R/M$ stays strictly above one. On the unit ball about $u$, $f_R\ge ca$ and $\log(f_R/M)\ge cR^2$. These two balls give
\[
 E_q(f_R)\ge c_q(1+aR^2\langle R\rangle^q).
\]

Write $X=f_R(v)f_R(w)=\sum_l b_l X_l$ with $X_l=G(v-u_1)G(w-u_2)$. Cauchy--Schwarz gives
\[
 4|L_{ij}\sqrt X|^2\le\sum_l b_l X_l |L_{ij}\log X_l|^2 .
\]
If $u_1=u_2$ the derivative vanishes. Otherwise $R\le|u_1-u_2|\le2R$, $b_l\le a$, and the log derivative is bounded by $Cr(|v-u_1|+|w-u_2|)$. The integral of $r^{\gamma+2}$ times this Gaussian product and the squared centered displacements is $O(R^{\gamma+2})$. Indeed on $r\ge R/2$ this follows from Gaussian moments and the triangle inequality. On $r<R/2$ at least one centered displacement exceeds $R/4$, so one can extract a factor $e^{-cR^2}$ and use local integrability of $r^{\gamma+2}$ at zero. Thus
\[
 D_{L,\gamma}(f_R)\le CaR^{\gamma+2}\le CR^\gamma .
\]
\begin{proof}[Conclusion of the proof of Theorem~\ref{uniform}]
The ball about zero rules out $\gamma<0$. On the ball about $u$ the weighted entropy is bounded below by a constant times $R^q$, which rules out $q>\gamma$. The uniform lower bound proved above gives every $q\le\gamma$ at $\nu=2$ by positivity.
\end{proof}

\section{When the angular range depends on speed}\label{window}
The strong inequality on an entropy sublevel probes angles that can shrink with speed. What if the singular part of the cross section is confined to angles much smaller than $1/r$? For a product law the separate exponents in~\cite[Sections~1.5 and~6.1]{DMV} give the power threshold. Without a product structure, two kernels can agree in both separate limits and give opposite answers.

Fix $0<\nu<2$, $\gamma>-d$ and $p>0$. Choose a smooth function $0\le\chi\le1$ equal to one on $[0,1/2]$ and zero on $[1,\infty)$. On the folded hemisphere set
\begin{equation}\label{wp-kernel}
 B_p(r,\theta)=r^\gamma\big[1+\theta^{-(d-1)-\nu}
                    \chi((1+r)^p\theta)\big].
\end{equation}
Neither of the following limits depends on $p$:
\[
 \lim_{r\to\infty}\frac{B_p(r,\theta)}{r^\gamma}=1
 \quad(0<\theta\le\pi/2\text{ fixed}),\qquad
 \lim_{\theta\downarrow0}\frac{\theta^{d-1+\nu}B_p(r,\theta)}{r^\gamma}=1
 \quad(r>0\text{ fixed}).
\]
Define the threshold and the corresponding weight by
\begin{equation}\label{wp-index}
 h_p=\min\{2,\max\{1,p\}(2-\nu)\},\qquad
 W_p(s)=(1+s)^{\gamma-h_p}
 \begin{cases}
  1 & h_p<2,\\
  \log(e+s)& h_p=2 .
 \end{cases}
\end{equation}

\begin{theorem}[Shrinking angular range]\label{wp}
For $B_p$ in~\eqref{wp-kernel}, the strong inequality on $\mathcal F_{H_0}$ holds if and only if $\gamma\ge h_p$. More generally, let $W$ be positive, measurable, bounded above on compact subsets of $[0,\infty)$ and uniformly comparable on $[s,2s]$ for $s\ge1$. Then
\[
 \big[\,\exists c>0\ \forall f\in\mathcal F_{H_0}:\ 
 D_{B_p}(f)\ge cE_W(f)\,\big]
 \quad\Longleftrightarrow\quad
 \gamma\ge h_p\ \text{ and }\ W(s)\lesssim W_p(s)\quad(s\gg1).
\]
All constants may depend on the fixed kernel. No uniformity as $p$ varies is asserted.
\end{theorem}

For example, take $\gamma=\nu=1$. At $p=1$ the strong inequality holds at the critical exponent. At $p=2$ it fails. Both kernels have the same separate limits above. At the larger value of $p$ the velocity change in the singular range is at most $r/(2(1+r)^2)$, which tends to zero.

The same collision cost explains both transitions in~\eqref{wp-index}. Write
\[
 \omega(z)=
 \begin{cases}
 z^2 & 0\le z\le1,\\
 1+\log z & z>1 .
 \end{cases}
\]
The small-displacement term is quadratic. For larger displacements we recover the logarithm of Section~\ref{endpoint}. In fact, for $r\gg1$,
\begin{equation}\label{wp-symbol}
 \int_0^{\pi/2}\omega(r\theta)B_p(r,\theta)\sin^{d-2}\theta\dd\theta
 \asymp r^2 W_p(r).
\end{equation}
To see this, divide by $r^\gamma$. The background contributes order $\log r$, as is seen by restricting to any fixed interval away from zero for the lower bound. In the singular part put $z=r\theta$ and $u=r/(1+r)^p$. Its contribution is comparable to
\[
 r^\nu\int_0^u\omega(z)z^{-1-\nu}\dd z
 \asymp
 \begin{cases}
 r^\nu & p\le1,\\
 r^{2-p(2-\nu)} & p>1.
 \end{cases}
\]
For the lower bound we may replace $u$ by $u/2$ at the expense of a constant. The two transitions now have different explanations. Up to $p=1$, the singular range still contains deflections that change a slow velocity by order one. For $1<p<2/(2-\nu)$ all velocity changes in the singular range tend to zero, yet their combined quadratic contribution grows like $r^{2-p(2-\nu)}$ after division by $r^\gamma$. It still dominates the background. At $p=2/(2-\nu)$ this power becomes zero. From then on the logarithm supplied by the background determines the weight.

To pass from this computation to an inequality for every density, we first prove a criterion that also covers angular laws with no explicit formula. We return to Theorem~\ref{wp} immediately after its proof.

\subsection{A criterion for speed-dependent angular laws}
Let $B=r^\gamma b_r(\theta)$, $\gamma>-d$, with jointly measurable polar densities $\beta_r=b_r\sin^{d-2}\theta\ge0$. Suppose
\begin{equation}\label{floor}
 \sup_{r>0}\int_0^{\pi/2}\theta^2\beta_r(\theta)\dd\theta<\infty,\qquad
 \beta_r\ge c\,\mathbf1_I
\end{equation}
for a fixed measurable set $I$ of positive length separated from zero. For $r\ge1$ define
\[
 (A_B,K_B,K_{B,\eta})(r)=r^\gamma\int_0^{\pi/2}
 \big(\min(1,z^2),\,\log(1+z^2),\,\min(r^\eta,z^2)\big)\beta_r(\theta)\dd\theta,
 \qquad z=r\theta .
\]
Extend the profiles constantly below one. We say that a profile $J$ is comparable on dyadic intervals if $J(t)\asymp J(s)$ uniformly for $1\le s\le t\le2s$.

\begin{theorem}[Speed-dependent angular laws]\label{coupled}
Assume~\eqref{floor}. Choose one row of the following table.
\[
\begin{array}{c|c|c}
 \text{class} & \text{angular cost }\mathcal K & \text{additional condition}\\ \hline
 \mathcal F_{H_0} & K_B & \displaystyle\liminf_{R\to\infty}\mathcal K(R)/R^2>0\\[3pt]
 \mathcal E\ \text{of Section~\ref{moments-section}} & K_{B,\eta} & \text{none}
\end{array}
\]
Suppose $A_B$ and $\mathcal K$ are comparable on dyadic intervals. For each $W$ as in Theorem~\ref{exact}, a uniform inequality $D_B\ge c E_W$ holds on the chosen class if and only if the additional condition in that row holds and
\[
 W(R)\lesssim \mathcal K(R)/R^2\qquad (R\ge1).
\]
\end{theorem}

It is the angular integrals that we compare at nearby speeds. The densities themselves may concentrate on different sets of angles. In the lower bound we must therefore keep the true relative speed $r=|v-w|$ until we have integrated over the angle. In the converse we place the particles near prescribed centers. A collision at a relative speed much smaller than the separation of the centers then requires a large deviation from at least one center.

\begin{proof}
By iteration there is a finite $N\ge0$ such that for $J=A_B,\mathcal K$,
\begin{equation}\label{radial-cost}
 J(r)\le C J(R)\max\{(r/R)^{-N},(r/R)^N\}\qquad (r,R\ge1).
\end{equation}
There is no restriction on $N$ in terms of the dimension.

\emph{Sufficiency.}
Write $k_r(z)=\log(1+z^2)$ or $\min(r^\eta,z^2)$ according to the row chosen. The angular bounds we need for $r,L\ge1$ are
\begin{align}
 c r^\gamma\le A_B(r)&\le C\mathcal K(r)\le C' r^{\gamma+2},\label{transfer-bounds}\\
 r^\gamma\int_{z\ge L}\beta_r\dd\theta&\le A_B(r),\qquad
 r^\gamma\int_{z<L} k_r(z)\beta_r\dd\theta\le C_L A_B(r).\nonumber
\end{align}
The lower bound follows by integration on $I$. The others follow by comparing the integrands, using $k_r(z)\le z^2$ and~\eqref{floor}. The set $I$ also supplies~\eqref{at-radius} and the spike estimate~\eqref{display:6.8}, with constants uniform in the relative speed after extracting $r^\gamma$.

At each $r\ge4L$ draw the initial angle of Lemma~\ref{accumulate} from
\[
 \frac{r^\gamma\min(1,r^2\theta^2)\beta_r(\theta)}{A_B(r)}\dd\theta .
\]
The construction is measurable in $r$ by joint measurability and the explicit integer subdivision. It gives the lemma with $A_B$ and $b_r$ since the telescoping estimate holds at each angle. Both this probability and the original collision measure are reversible at fixed $r$. On the fast--slow pairs of Section~\ref{direct}, for $L$ sufficiently large and $R\ge C_* L$, the final directions satisfy
\[
 |v|\asymp r\asymp |v'|,\qquad cL\le |w'|\le Cr .
\]
For actual collisions with $z\ge L$ we also have $|w'|\gtrsim z$. Thus, in reversed integrals, we retain the comparison of $r$ with $|v'|$ while integrating out the angle. By~\eqref{radial-cost} either integrated weight can then be placed on $v'$. This uses both sides of the speed comparison.

For $\mathcal F_{H_0}$ the lower-limit condition and~\eqref{transfer-bounds} force $\gamma\ge0$. Since $K_B(r)\lesssim A_B(r)\log(e+r)$, we have $A_B(r)\gtrsim r^2/\log(e+r)$ at large speeds. The preceding transfer applies also to $\min(A_B,n)$ uniformly in $n$. Hence the proof of~\eqref{a-tail} gives the same bound and tightness with $A_B$. On $z\ge L$ use $\log(1+z^2)\lesssim\log z$ for $L\ge2$. The estimates of Section~\ref{logcost} give, by~\eqref{transfer-bounds},
\[
 \int_{|v|>R} K_B f\le C_L D_B+C_L\int_{|v|>cR} A_B f,\qquad
 \int_\Omega K_B f\le C(D_B+\|G\|_2^2).
\]
Indeed the factor $z\log z$ on reversal is bounded by $C|w'|^2$ in the first product and by $C|v'|^2$ in the term containing $M(v')$. These are precisely the two tail bounds used to recover energy tightness and the moment identities in Section~\ref{endpoint}. The final entropy comparison there uses $K_B(r)\log r/r^2\lesssim A_B(r)$ and $K_B(r)/r^2\lesssim r^\gamma$ for $r\ge1$, both available here.

For $\mathcal E$,~\eqref{transfer-bounds} gives polynomial bounds on $A_B$ and its reciprocal. On the above pairs this gives $A_B(r)/A_B(|w'|)\le C(1+|v'|)^{N'}$ for some finite exponent $N'$. Thus~\eqref{expo-tight} and the compactness proof of Section~\ref{weighted-stability} apply. The two reversed integrals of Section~\ref{reverse-expo} use just this ratio, the fast speed comparison and~\eqref{transfer-bounds}. The full angular integral of $r^\gamma \rho_v k_r(z)$ against $\beta_r$ is $\rho_v K_{B,\eta}(r)$, where $\rho_v=\min(1,l/|v|^2)$ on $l\ge16$. As $K_{B,\eta}(r)/r^2\lesssim\min(A_B(r),r^\gamma)$, the low-density and spike estimates also apply. This proves sufficiency in both rows.

\emph{Necessity.}
The test populations in Sections~\ref{endpoint} and~\ref{hot-expo} are concentrated within a bounded distance of their centers. This matters when the exponent $N$ in~\eqref{radial-cost} is large. If $r$ is much smaller than the separation of the centers, at least one particle must have come from far out in its own distribution.

For each product keep $r$ fixed until the angular integration has been performed. The estimates for $L_+$ in those sections use only the displacement and conservation laws, and reversal preserves $r$. After angular integration the factor multiplying $CU S^4$ is bounded by $\mathcal K(r)$ for $r\ge1$ and by $Cr^\gamma$ for $r<1$, by~\eqref{floor}. With $s=\max(1,|u_1-u_2|)$ we have $|r-|u_1-u_2||\le S-1$. Hence~\eqref{radial-cost} gives the bound
\[
 C\mathcal K(s) S^N\big(1+\mathbf1_{\{r<1\}}r^\gamma\big)
\]
for this factor. Choose $m>N+d+6$ in the first row. The second row allows every finite $N$. Integrating as in Section~\ref{endpoint} yields
\begin{equation}\label{tilted-cost}
 D_B(f_R)\le
 \begin{cases}
 C\tau+C_\tau\big(\alpha K_B(R)+\alpha^2\big)&\text{in the first row},\\
 C\big(p_R K_{B,\eta}(R)+p_R^2\big)&\text{in the second}.
 \end{cases}
\end{equation}
The constant multiplying $\tau$ is independent of $\tau$. In the first row the entropy on the cold ball absorbs the $\tau$ and $\alpha^2$ terms as in~\eqref{algebraic-cost}, forcing the lower-limit condition. In the second row $p_R\le K_{B,\eta}(R)$ for all large $R$ by~\eqref{radial-cost}. In each row the entropy on the ball of radius one about the fast center gives the stated restriction on $W$. Dyadic comparison and the upper bound on $W$ on compact intervals extend it down to $R=1$.
\end{proof}

\emph{Changing the kinetic factor.}
The same calculation gives the robustness assertion in Section~\ref{mixtures} under the angular assumptions of Theorem~\ref{exact}. For $r\ge1$ the costs for the entropy sublevel change by bounded factors. For $r<1$ the upper estimate in the first row uses $\Lambda(r)$ in place of $r^\gamma$. At fixed $v$ the additional integral in $w$ is bounded by
\[
 \int_{|w-v|<1}\Lambda(|w-v|)\dd w
 =|\mathbb S^{d-1}|\int_0^1\Lambda(r)r^{d-1}\dd r .
\]
For the lower bound we may decrease the kernel after multiplying by a constant so that its kinetic factor equals $r^\gamma$ for $r\ge1$ and is at most $r^\gamma$ elsewhere. Uniform positivity on closed annuli is preserved. This is enough for compactness, and the spike estimate only uses pairs separated by a fixed positive distance.

\begin{proof}[Proof of Theorem~\ref{wp}]
The constant background gives~\eqref{floor}, since the singular contribution to the angular second moment is bounded by $C\int_0^1\theta^{1-\nu}\dd\theta$. As $\omega(z)\asymp\log(1+z^2)$, equation~\eqref{wp-symbol} gives $K_B(R)\asymp R^2 W_p(R)$. Replacing $\omega(z)$ there by $\min(1,z^2)$ leaves the singular contribution comparable and replaces the background logarithm by a constant. Hence $A_B(R)\asymp R^{\gamma+2-h_p}$. Both costs are comparable on dyadic intervals, including the bounded range by the background and the second moment bound. Since $\liminf W_p>0$ exactly when $\gamma\ge h_p$, the first row of Theorem~\ref{coupled} proves both assertions.
\end{proof}

\begin{corollary}\label{window-exp}
For $B_p$ and the exponential moment class, the optimal weight is comparable at infinity to $R^{\gamma-h_{p,\eta}}$, where
\[
 h_{p,\eta}=\min\{2-\eta,\,(2-\nu)\max(1-\eta/2,p)\}.
\]
\end{corollary}
\begin{proof}
The background gives~\eqref{floor}. The calculation of~\eqref{wp-symbol} with $\min(1,z^2)$ gives $A_B(R)\asymp R^{\gamma+2-h_p}$, with no logarithm. For the new cost divide out $R^\gamma$. The background contributes order $R^\eta$. In the singular part substitute $y=R^{1-\eta/2}\theta$ to obtain, up to constants,
\[
 R^{\eta+\nu(1-\eta/2)}
 \int_0^{R^{1-\eta/2}(1+R)^{-p}}\min(1,y^2)y^{-1-\nu}\dd y .
\]
For upper limit $u$ this integral is comparable to $\min(1,u^{2-\nu})$, also if $u$ is halved. Taking the larger contribution proves $K_{B,\eta}(R)\asymp R^{\gamma+2-h_{p,\eta}}$. Both profiles are therefore comparable on dyadic intervals, and Theorem~\ref{coupled} applies.
\end{proof}

For example, with $\nu=\eta=1$ the strong inequality requires $\gamma\ge\min(1,\max(1/2,p))$. Narrowing the singular range begins to matter at $p=1/2$, even though that range still contains angles of order $1/R$. The relevant displacement is now of order $\sqrt R$.

\subsection*{A collision rate that falls steeply between shells}
Here is a case where allowing large $N$ in~\eqref{radial-cost} matters. Take $\gamma=1$, $q=d+4$, $R_n=2^{4^n}$ for $n\ge1$, and
\[
 h(r)=\sup_{n\ge1}\min\{r/R_n,R_n/r\}^{q},\qquad
 \beta_r(\theta)=\sin^{d-2}\theta+
 \mathbf1_{\{r\ge1\}}r^3 h(r)\mathbf1_{\{1/2<r\theta<1\}} .
\]
The added collisions always give a velocity change of order one. Only their frequency varies. Their contribution to the angular second moment is $O(h(r))$, so~\eqref{floor} holds. On their support all three angular integrands in Theorem~\ref{coupled} are comparable to one. Thus for $r\ge1$,
\[
 A_B(r)\asymp r+r^3h(r),\quad
 K_B(r)\asymp r\log(e+r)+r^3h(r),\quad
 K_{B,1}(r)\asymp r^2+r^3h(r).
\]
Each profile is comparable on dyadic intervals, since each term in the supremum changes by at most a factor $2^q$ there. Yet for $S_n=R_n^{1+1/q}$ we have $h(S_n)=R_n^{-1}$, and for either cost $\mathcal K=K_B,K_{B,1}$,
\[
 \frac{\mathcal K(R_n)}{\mathcal K(S_n)}
 \asymp R_n^4/S_n^3=(S_n/R_n)^{d+1}.
\]
Thus an inward comparison exponent of $d$ in~\eqref{radial-cost} would already be too small. At $r=R_n^2$ we have $h(r)=R_n^{-q}$, so $K_B(r)/r^2\to0$ along this sequence, although it diverges at $R_n$. By Theorem~\ref{coupled} no positive weight works on the entropy sublevel. With a common exponential moment of order one the strong inequality holds, since $K_{B,1}(r)\gtrsim r^2$ throughout.

\section{Why the weighted logarithm fails}\label{obstruction}
So far the obstruction has been a small population at high speeds. There is a second obstruction that we can see by changing the gas only at speeds between one and two. Desvillettes, Mouhot and Villani~\cite[Sections~6.2 and~6.3]{DMV} use the weighted logarithm $\int(1+|v|)^q f\log(f/M)\dd v$ in their nonlinear conjectures. Its first variation at equilibrium is a change in weighted mass. For $q\ne0$ this change can be of first order in the perturbation, while the entropy production is of second order.

Here the precise weight matters even on a bounded set. For example, conservation of mass and energy fixes the integral of $\langle v\rangle^2=1+|v|^2$ against $f$. Replacing it by $(1+|v|)^2$ introduces the mean speed, which can change under the same constraints.

\subsection{The two proposed weights}
To test the printed formulas of~\cite{DMV} verbatim, we work throughout Sections~\ref{obstruction}--\ref{sharp} in dimension $d=3$ with velocity pair $(v,v_*)$, speed factor $1+|v|$, and notation $\D_B=D_B$. All identities involving weighted logarithms below are for finite integrals. For a positive probability density $f$ on $\R^3$ with zero mean velocity and unit temperature ($\int_{\R^3} |v|^2 f(v)\dd v=3$), define the velocity-weighted relative entropy
\begin{equation}\label{defW}
 \W_q(f)=\int_{\R^3}w_q(|v|)\,f(v)\log\frac{f(v)}{M(v)}\dd v,
 \qquad w_q(r)=(1+r)^q .
\end{equation}

For a kinetic exponent $\gamma>-3$ and angular singularity of order $\nu\in[0,2)$, Desvillettes, Mouhot and Villani~\cite[Sections~6.2 and~6.3]{DMV} proposed two weighted nonlinear inequalities of the form
\begin{equation}\label{target}
 \D_B(f)\geq \lambda\,\W_q(f) .
\end{equation}
Specifically, the nonlinear part of \cite[Conjecture~3]{DMV} posits \eqref{target} at the exponent
\[
 q_3=\gamma+\nu-2 ,
\]
reflecting the two-power gap between the conjectured nonlinear threshold $\gamma+\nu\geq 2$ and the linearized spectral-gap threshold $\gamma+\nu\geq 0$ for angular power singularities studied by Mouhot and Strain~\cite{MS} and Gressman and Strain~\cite{GS}. Motivated by soft-potential relaxation under additional decay assumptions~\cite{Caf80,SG08}, for distributions satisfying $f(v)\sim C\exp(-a|v|^\eta)$ as $|v|\to\infty$ ($a,C>0$, $0<\eta\leq 2$), \cite[Conjecture~4]{DMV} posits \eqref{target} at the boosted exponent
\[
 q_4=\gamma+\nu+\eta-2 ,
\]
which becomes $q_4=\gamma+\nu$ for a Gaussian tail ($\eta=2$).

We interpret~\eqref{target} uniformly, as in the discussion in~\cite[Section~2.3]{DMV}. The constant $\lambda>0$ may depend on the kernel, the conserved moments, the tail parameters and common a priori bounds, but must be independent of the perturbation amplitude. We use the nonlinear formulas as printed, without assuming that the weighted masses agree.

For the weighted functional the difficulty is already visible at moderate speeds. The following decomposition isolates it (see also~\cite{Gui,SSSK} for weighted entropy).
\begin{equation}\label{splitW}
 \W_q(f)=\int_{\R^3} w_q(|v|)\big(f(v)-M(v)\big)\dd v
 + \underbrace{\int_{\R^3} w_q(|v|)\Big(f(v)\log\frac{f(v)}{M(v)}-f(v)+M(v)\Big)\dd v}_{E_{w_q}(f)} .
\end{equation}
Here $E_{w_q}$ uses $(1+|v|)^q$ in place of $\langle v\rangle^q$. The first term is linear in $f-M$. The second is nonnegative and quadratic near $M$. Motivated by \cite[Section~2.6]{DMV}, one may attempt to suppress lower-order deviations by imposing the additional weighted energy normalizations $\int |v|^2 w_q(|v|)(f-M)\dd v=0$. For $\kappa=\gamma+\nu\notin\{0,1,2\}$, Theorem~\ref{main} shows that even with both weighted energies fixed, a smooth perturbation supported in the moderate-speed shell $\{1\leq |v|\leq 2\}$ violates both nonlinear bounds of~\cite[Conjectures~3 and~4]{DMV} simultaneously for Gaussian tails. We treat the exceptional exponents separately.

To state the result cleanly for both model and physical interactions, write $u=v-v_*$, let $\theta\in(0,\pi]$ be the deflection angle between $u$ and $\sigma\in S^2$, and consider product kernels $B(u,\sigma)=|u|^\gamma b(\theta)$ with $\gamma>-3$ and $b\geq 0$ measurable on $(0,\pi]$ satisfying the grazing-angle integrability condition
\begin{equation}\label{Jb}
 0 < J_b := 2\pi\int_0^{\pi/2}\theta^2\big[b(\theta)+b(\pi-\theta)\big]\sin\theta\dd\theta < \infty .
\end{equation}
In dimension three the convention of~\cite[Section~1.5]{DMV} gives $b(\theta)\sim c\,\theta^{-2-\nu}$ with respect to surface measure for the usual forward singularity, $0<\nu<2$. This singularity is admissible in~\eqref{Jb} provided the remaining angular integral is finite. We use $\nu=0$ for integrable angular kernels. A simple non-cutoff example is

\begin{equation}\label{kernel}
 B(u,\sigma)=|u|^{-3/2}\theta^{-5/2}\qquad (0<\theta\leq\pi),
\end{equation}
for which $(\gamma,\nu)=(-3/2,1/2)$ and $\kappa:=\gamma+\nu=-1$. In three dimensions a repulsive potential $\varphi(r)=r^{-(s-1)}$ with $s>2$ gives~\cite[Section~1]{GS}
\[
 \gamma=\frac{s-5}{s-1}>-3,\qquad \nu=\frac{2}{s-1}\in(0,2),\qquad \kappa=\gamma+\nu=\frac{s-3}{s-1}\in(-1,1) .
\]

\begin{theorem}[First variations of the two weights]\label{main}
Let $\gamma>-3$ and assume~\eqref{Jb}. For any real $\kappa$ put $q_3=\kappa-2$, $q_4=\kappa$. There is a nonzero smooth radial $h$ supported on $1\le |v|\le2$ such that $f_\eps=M(1+\eps h)$ satisfies, for all sufficiently small $|\eps|$,
\begin{align}
 &\tfrac12 M\leq f_\eps\leq\tfrac32 M,\qquad
 \int_{\R^3}(f_\eps-M)(1,v,|v|^2)\dd v=0, \label{physical}\\
 &\int_{\R^3}(f_\eps-M)|v|^2 w_q(|v|)\dd v=0
                 \quad(q=q_3,q_4). \label{extra}
\end{align}
With $Q_B$ defined in~\eqref{Q}, we have $0<Q_B(h)<\infty$ and
\begin{equation}\label{asym}
 \W_{q_i}(f_\eps)=c_i\eps+O(\eps^2)\quad(i=3,4),\qquad
 \D_B(f_\eps)=\eps^2 Q_B(h)+O(|\eps|^3).
\end{equation}
The coefficients can be chosen as follows:
\[
 \begin{array}{c|ccccc}
 \kappa &0&1&2&3&\text{all other values}\\ \hline
 (c_3,c_4)&(1,0)&(-1,1)&(0,1)&(1,3)&(1,1)
 \end{array}
\]
With~\eqref{physical} alone one can take $(1,1)$ for all $\kappa\notin\{0,2\}$.
\end{theorem}

Thus one perturbation with $\eps>0$ disproves both bounds simultaneously for $\kappa\notin\{0,1,2\}$, even with~\eqref{extra}. For hard spheres ($\kappa=1$) this remains true under~\eqref{physical} alone. Adding~\eqref{extra} forces the two derivatives to be opposite, so we use the same direction with opposite signs. At $\kappa=0,2$ the zero coefficient corresponds to ordinary entropy. Only the nonconstant weight is refuted by this construction.

The family converges to $M$ in the Schwartz space and equals $M$ for $|v|\geq 2$. Thus the Gaussian tail, including its prefactor and onset radius, is common to the whole family. The obstruction persists under uniform Sobolev and polynomial moment bounds. We address only the nonlinear inequality in~\cite[Conjecture~3]{DMV}. The linearized coercivity estimate used below is stated separately in~\eqref{gs}.

\subsection{Prescribing the first variations}\label{projection}

For a radial profile $a:(0,\infty)\to\R$ and a radial perturbation direction $h$, write
\[
 \M_a(h)=\int_{\R^3}M(v)h(|v|)a(|v|)\dd v
       =\int_0^\infty h(r)a(r)\dd\mu(r),\qquad
 \dd\mu(r)=\sqrt{\frac{2}{\pi}}\,r^2e^{-r^2/2}\dd r .
\]
Identifying radial functions on $\R^3$ with their one-dimensional profiles on $(0,\infty)$, the G\^ateaux derivative of $\W_q$ at $M$ in a mass-preserving direction $Mh$ equals $\M_{w_q}(h)$. A simple Hilbert-space projection on a compact speed annulus characterizes exactly which tuples of weighted mass derivatives can be prescribed simultaneously while annihilating a given finite-dimensional constraint space.

\begin{proposition}\label{range}
Let $I=(a,b)$ with $0<a<b<\infty$, and let $S$ be a finite-dimensional
space of smooth real functions on a neighborhood of $\overline I$.
Let $a_1,\ldots,a_m$ be smooth there as well. A vector $y\in\R^m$ can be
realized as $(\M_{a_j}(h))_{j=1}^m$ by a smooth radial $h$ supported
in $\overline I$ with $\M_s(h)=0$ for every $s\in S$ if and only if
\begin{equation}\label{compat}
 \sum_{j=1}^m z_ja_j\in S\ \text{on }I
 \quad\Longrightarrow\quad z\cdot y=0 .
\end{equation}
In particular, every $y\in\R^m$ is attainable if and only if $a_1,\ldots,a_m$ are linearly
independent modulo $S$ on $I$.
\end{proposition}

\begin{proof}
Necessity is immediate upon integrating a linear relation $\sum_j z_j a_j=s\in S$ against $h\dd\mu$.
For sufficiency, fix the smooth cutoff
\[
 \chi(r)=
 \begin{cases}
 \exp\!\big(-1/((r-a)(b-r))\big),&a<r<b,\\
 0,&\text{otherwise},
 \end{cases}
\]
equip restrictions to $I$ with the inner product $\pair{p}{s}=\int_I ps\chi\dd\mu$, and let $P$ denote orthogonal projection onto $S|_I$. Setting $g_j=a_j-Pa_j$ and $G_{ij}=\pair{g_i}{g_j}$, we have $z^\top Gz=\|\sum_j z_jg_j\|_\chi^2$. Strict positivity of $\chi$ on $I$ and continuity identify $\ker G$ with the subspace of vectors $z\in\R^m$ satisfying the antecedent of~\eqref{compat}. Condition~\eqref{compat} therefore places $y$ in $(\ker G)^\perp=\operatorname{ran}G$. Choosing $c\in\R^m$ with $Gc=y$ and defining
\begin{equation}\label{direction}
 h(r)=\chi(r)\sum_{j=1}^m c_jg_j(r)
\end{equation}
on $I$ (extended by zero outside $I$) yields a $C_c^\infty(\R^3)$ radial profile, since $I$ is bounded away from the origin and $\chi$ vanishes to infinite order at $a$ and $b$. By construction, $\M_s(h)=\pair{s}{\sum_j c_j g_j}=0$ for all $s\in S$ and $\M_{a_i}(h)=\sum_j c_j\pair{g_j}{a_i}=(Gc)_i=y_i$.
\end{proof}

\subsection*{Complete classification for the two conjectured weights}
Fix the annulus $I=(1,2)$. Given any $\kappa\in\R$, set $q_3=\kappa-2$, $q_4=\kappa$, and consider the two target weights $w_{q_3},w_{q_4}$ against either the physical radial constraint space $S_{\rm phys}=\spn\{1,r^2\}$ or the enlarged constraint space
\begin{equation}\label{space}
 S_\kappa=\spn\{1,r^2,r^2w_{\kappa-2},r^2w_\kappa\}.
\end{equation}

\begin{lemma}\label{algebra}
Put $x=1+r\in(2,3)$.
\begin{enumerate}
\item Modulo $S_{\rm phys}$, the pair $(w_{\kappa-2},w_\kappa)$ is linearly independent on $I$ for every $\kappa\in\R\setminus\{0,2\}$.
\item Modulo $S_\kappa$, the pair $(w_{\kappa-2},w_\kappa)$ is linearly independent on $I$ for every $\kappa\in\R\setminus\{0,1,2,3\}$. At the four exceptional integers, the relations $\sum_{j\in\{3,4\}} z_j w_{q_j}\in S_\kappa$ on $I$ are generated as follows. At $\kappa=0$ we have $w_0=1\in S_0$. For $\kappa=1,3$ the generators are
\begin{equation}\label{rel13}
 w_1+w_{-1}=2+r^2w_{-1}\in S_1\quad(\kappa=1),\qquad
 w_3-3w_1=-2+2r^2+r^2w_1\in S_3\quad(\kappa=3),
\end{equation}
and the remaining relation is $w_0=1\in S_2$ ($\kappa=2$).
\end{enumerate}
\end{lemma}

\begin{proof}
Put $x=1+r$. A linear relation among $1,r^2,r^2w_{\kappa-2},r^2w_\kappa,w_{\kappa-2},w_\kappa$ reads $x^{\kappa-2}P(x)=Q(x)$ on $(2,3)$, where
\begin{align*}
 P(x)&=C+D(x-1)^2+Ex^2+Fx^2(x-1)^2=(C+D)-2Dx+(D+E+F)x^2-2Fx^3+Fx^4,\\
 Q(x)&=-A-B(x-1)^2=-(A+B)+2Bx-Bx^2 .
\end{align*}
Notice first that $P\equiv 0$ forces $F=0$ (from $x^4$), $D=0$ (from $x$), and then $C=E=0$ (from $1,x^2$); likewise $Q\equiv 0$ forces $B=A=0$. Hence a nontrivial relation requires $P\not\equiv 0$ and $Q\not\equiv 0$, so $x^{\kappa-2}=Q(x)/P(x)$ is rational wherever $P$ is nonzero, which is possible only when $m:=\kappa-2\in\mathbb Z$ (for $m\notin\mathbb Z$, setting $x=e^y$ yields real exponentials with disjoint exponents).

Suppose $m\in\mathbb Z$ and $x^m P(x)=Q(x)$ as Laurent polynomials. If $m\geq 2$ ($\kappa\geq 4$), the left-hand side contains only powers $x^d$ with $d\geq 2$ while $\deg Q\leq 2$, so the constant and linear terms of $Q$ must vanish: $2B=0$ and $-(A+B)=0$, giving $Q\equiv 0$. If $m\leq -3$ ($\kappa\leq -1$), write $P(x)=x^k Q(x)$ with $k=-m\geq 3$ and $\deg P\leq 4$. For $k\geq 5$ this forces $Q\equiv 0$ immediately; for $k=4$ ($\kappa=-2$) it forces $B=0$ and $P(x)=-Ax^4$, whence $F=-A$ and $-2F=0$ give $A=0$; for $k=3$ ($\kappa=-1$, the case of~\eqref{kernel}) $\deg(x^3 Q)\leq 4$ forces $\deg Q\leq 1$, so $-B=0$, $P(x)=-Ax^3$, and comparing $x^4,x^3$ gives $F=0$ and $-A=-2F=0$. This proves full independence of all six profiles for every $\kappa\notin\{0,1,2,3\}$.

For $\kappa=1,3$, expansion gives~\eqref{rel13}. For $\kappa=0,2$, one target is $w_0=1$. In each case there is a relation, and it remains to rule out a second independent one. Every member of $S_\kappa$ has derivative zero at $r=0$. If $w_q$ belonged to $S_\kappa$ on $I$, real analyticity on $(-1,\infty)$ would extend the identity to all $r>-1$, forcing $q=w_q'(0)=0$. At least one target has nonzero exponent, so the quotient rank is exactly one.

Finally, restricting to $S_{\rm phys}$ sets $D=F=0$, so $x^m(C+Ex^2)=Q(x)$; at $\kappa=1$ ($m=-1$) and $\kappa=3$ ($m=1$) the absence of $x^{-1}$ or $x^3$ in $Q$ leaves a purely linear left-hand side, forcing $-B=0$ and then $2B=0$, hence $A=B=C=E=0$.
\end{proof}

Proposition~\ref{range} and Lemma~\ref{algebra} now give a smooth radial $h$ supported on $1\leq |v|\leq2$ with

\begin{equation}\label{moments}
 \M_s(h)=0\quad (s\in S_\kappa),\qquad
 \big(\M_{w_{q_3}}(h),\M_{w_{q_4}}(h)\big)=(c_3,c_4).
\end{equation}
The coefficients are those in Theorem~\ref{main}. With only $S_{\rm phys}$ imposed, we may take $(1,1)$ for every $\kappa\notin\{0,2\}$.

\subsection*{Lower bounds and expansions of the denominators}
Let $H=\|h\|_\infty$. Whenever $|\eps|H\leq 1/2$, the density $f_\eps=M(1+\eps h)$ satisfies $\frac12 M\leq f_\eps\leq \frac32 M$. Radial symmetry ensures zero momentum, and~\eqref{moments} gives~\eqref{physical} and~\eqref{extra}; in particular, the global Maxwellian sharing the mass, momentum, and energy of $f_\eps$ is $M$ for every $\eps$. Since $F(s)=(1+s)\log(1+s)$ satisfies $F(s)\geq s$ for all $s>-1$ by convexity and $F(s)=s+\frac12 s^2+O(|s|^3)$ uniformly on $[-1/2,1/2]$, integrating $w_q M F(\eps h)$ yields, for $q=q_i$ with $i=3,4$,
\begin{equation}\label{denom}
 \W_q(f_\eps)=c_i\eps+\frac{\eps^2}{2}\M_{w_q}(h^2)+O(|\eps|^3),
 \qquad \W_q(f_\eps)\geq c_i\eps .
\end{equation}
Whenever $c_3,c_4\geq 1$, the same positive sign $\eps>0$ makes both denominators at least $\eps$.

\subsection{Entropy production at grazing angles}\label{collision}

In the $\sigma$-parametrization on the unit sphere $S^2$, post- and pre-collisional velocities are related by
\[
 v'=\frac{v+v_*}{2}+\frac{|u|}{2}\sigma,\qquad
 v_*'=\frac{v+v_*}{2}-\frac{|u|}{2}\sigma,\qquad u=v-v_* .
\]
Primes and stars denote evaluation at $v',v_*',v_*$. Writing $\dd\Gamma=\dd v\dd v_*\dd\sigma$ on $\R^3\times\R^3\times S^2$, the Boltzmann entropy production and its linearized Dirichlet form are given by
\begin{align}
 \D_B(f)&=\frac14\iiint B(u,\sigma)(f'f_*'-ff_*)\log\frac{f'f_*'}{ff_*}\dd\Gamma,
 \label{D}\\
 Q_B(h)&=\frac14\iiint B(u,\sigma)MM_*(h'+h_*'-h-h_*)^2\dd\Gamma .\label{Q}
\end{align}
Sending $\sigma\mapsto -\sigma$ exchanges $v'$ and $v_*'$, leaving the symmetric factors in~\eqref{D} and~\eqref{Q} unchanged while mapping $\theta=\arccos(\frac{u}{|u|}\cdot\sigma)$ to $\pi-\theta$. For any product kernel $B(u,\sigma)=|u|^\gamma b(\theta)$, we may therefore replace $b(\theta)$ without changing either functional by the folded forward-hemisphere density
\begin{equation}\label{bfolddef}
 b_{\rm f}(\theta)=\big[b(\theta)+b(\pi-\theta)\big]\mathbf 1_{(0,\pi/2]}(\theta)
\end{equation}
up to the immaterial choice of value on the equator $\theta=\pi/2$. When $b_{\rm f}(\theta)\sin\theta$ is not integrable on $(0,\pi/2]$, bounding the cubic Taylor remainder in $\D_B(M(1+\eps h))$ requires preserving a factor of $\theta$ in the quadratic product fluctuation before angular integration.

\begin{lemma}\label{estimate}
Suppose $B(u,\sigma)=|u|^\gamma b(\theta)$ with $\gamma>-3$, $b\geq 0$ measurable, and $J_b<\infty$ in~\eqref{Jb}. If $h\in C_c^\infty(\R^3)$ with $H=\|h\|_\infty$ and $L=\|\nabla h\|_\infty$, then for $|\eps|H\leq 1/2$,
\begin{equation}\label{bound}
 0\leq\D_B(M(1+\eps h))
 \leq\frac94\eps^2 L^2 J_b
      \iint_{\R^3\times\R^3} MM_*|u|^{\gamma+2}\dd v\dd v_* < \infty ,
\end{equation}
and $\D_B(M(1+\eps h))=\eps^2Q_B(h)+O(|\eps|^3)$. Moreover, if $J_b>0$ and $h$ is not identically zero, then $0<Q_B(h)<\infty$.
\end{lemma}

\begin{proof}
Replace $b$ by $b_{\rm f}$ so that $0<\theta\leq\pi/2$. Put $p=1+\eps h$, $A=pp_*$, $A'=p'p_*'$, and $Z=A'-A$. By microscopic energy conservation $M'M_*'=MM_*$, so the integrand of~\eqref{D} apart from $B_{\rm f}MM_*/4$ reads
\begin{equation}\label{log}
 Z\log\frac{A'}{A}=Z^2 T,\qquad
 T=\int_0^1\frac{\dd t}{(1-t)A+tA'} .
\end{equation}
Since $p\in[1/2,3/2]$, both $A$ and $A'$ lie in $[1/4,9/4]$, whence $0<T\leq 4$. Using the exact collisional displacements $|v'-v|=|v_*'-v_*|=|u|\sin(\theta/2)\leq \frac12|u|\theta$ and splitting $Z=(p'-p)p_*'+p(p_*'-p_*)$ one factor at a time gives
\[
 |Z|\leq |p_*'|\,|p'-p|+|p|\,|p_*'-p_*|
      \leq \tfrac32|\eps|L|u|\theta .
\]
Inserting this into~\eqref{log} yields~\eqref{bound}; the velocity integral is finite because $\gamma+2>-1$ and $u=v-v_*$ is centered Gaussian with covariance $2I_3$ under $MM_*\dd v\dd v_*$.

For the cubic remainder, write $Z=\eps\Delta+\eps^2\Xi$ with $\Delta=h'+h_*'-h-h_*$ and $\Xi=h'h_*'-hh_*$. Factorwise splitting $\Xi=(h'-h)h_*'+h(h_*'-h_*)$ retains the grazing factor $\theta$:
\[
 |\Delta|\leq L|u|\theta,\qquad |\Xi|\leq HL|u|\theta .
\]
Because $|A-1|,|A'-1|\leq (2+|\eps|H)|\eps|H\leq \frac52|\eps|H$, we have $|T-1|\leq 4\cdot\frac52|\eps|H=10|\eps|H$ and $|Z+\eps\Delta|=|2\eps\Delta+\eps^2\Xi|\leq \frac52|\eps|L|u|\theta$. Therefore
\[
 |Z^2T-\eps^2\Delta^2|
 \leq T|Z-\eps\Delta|\,|Z+\eps\Delta|+\eps^2\Delta^2|T-1|
 \leq 20|\eps|^3HL^2 |u|^2\theta^2 ,
\]
which is integrable against $B_{\rm f}MM_*\dd\Gamma$ and gives $\D_B(M(1+\eps h))=\eps^2Q_B(h)+O(|\eps|^3)$.

Finally, suppose $J_b>0$ and $\operatorname{supp}h\subset\{|v|\leq R_0\}$ with $h(v_0)\neq 0$. Note that $|v'-v|=|u|\sin(\theta/2)$ and $|v_*'-v|=\frac12|u+|u|\sigma|=|u|\cos(\theta/2)\geq |u|\sin(\theta/2)$ for every $\theta\in(0,\pi/2]$. Fix $\theta_0\in(0,\pi/2)$ small enough that $\int_{\theta_0}^{\pi/2}b_{\rm f}(\theta)\sin\theta\dd\theta>0$. For $v$ in a small ball around $v_0$ where $h(v)\neq 0$, any partner $v_*$ with $|v_*|>R_0+2R_0/\sin(\theta_0/2)$ satisfies $|v_*|>R_0$ and $|u|\geq |v_*|-R_0>2R_0/\sin(\theta_0/2)$, so for every $\theta\in[\theta_0,\pi/2]$ both $|v'|\geq |u|\sin(\theta/2)-|v|>R_0$ and $|v_*'|\geq |u|\cos(\theta/2)-|v|>R_0$. On this set $h(v_*)=h(v')=h(v_*')=0$, hence $\Delta^2=h(v)^2>0$, proving $Q_B(h)>0$.
\end{proof}

\begin{proof}[Proof of Theorem~\ref{main}]
Take $h$ from~\eqref{moments}. At least one moment is nonzero, so Lemma~\ref{estimate} gives $0<Q_B(h)<\infty$. For every $i\in\{3,4\}$ with $c_i\ne0$, equation~\eqref{denom} yields
\[
 \frac{\D_B(f_\eps)}{\W_{q_i}(f_\eps)}
 =\frac{\eps}{c_i}Q_B(h)+O(\eps^2).
\]
Choose $\eps$ of the same sign as $c_i$. The denominator is then positive and the ratio tends to zero. This choice works for both targets at once if $c_3,c_4>0$. For $\kappa=1$ with both weighted energies fixed, the first identity in~\eqref{rel13} forces $c_3+c_4=0$, and we use opposite signs. For $\kappa=0,2$ the argument applies only to the nonconstant weight. The physical constraints alone give the remaining assertion by Lemma~\ref{algebra}(1).

\end{proof}

\subsection{Which moment constraints remove the first variation?}\label{variants}

Proposition~\ref{range} yields a sharp algebraic test for any single smooth positive radial weight $w=w(r)$ on $(0,\infty)$ whose moments against $M$ under consideration are finite. Set $\mathcal{F}_w(f)=\int_{\R^3} w(|v|)f(v)\log(f(v)/M(v))\dd v$, and suppose the three radial moments corresponding to $1$, $r^2$, and $r^2w(r)$ are fixed at their Maxwellian values.

\begin{proposition}\label{criterion}
On a fixed open annulus $I=(a,b)$ with $0<a<b<\infty$, the first variation
of $\mathcal{F}_w$ at $M$ vanishes along every smooth radial perturbation supported in
$[a,b]$ preserving the moments $1,r^2,r^2w$ if and only if there exist real constants
$\alpha,\beta,\delta$ such that
\begin{equation}\label{rational}
 (1-\delta r^2)w(r)=\alpha+\beta r^2\qquad(a<r<b).
\end{equation}
Whenever~\eqref{rational} fails on $I$, every kernel satisfying Lemma~\ref{estimate} with $J_b>0$
admits a family $f_\eps=M(1+\eps h)$ ($\operatorname{supp}h\subset[a,b]$) preserving mass, momentum, energy, and the $w$-weighted energy such that
$\mathcal{F}_w(f_\eps)\geq\eps$ and $\D_B(f_\eps)/\mathcal{F}_w(f_\eps)\to 0$ as $\eps\downarrow 0$.
\end{proposition}

\begin{proof}
Relation~\eqref{rational} is equivalent to $w\in\spn\{1,r^2,r^2w\}$ on $I$. When it holds, $\M_w(h)=0$ follows from the three moment constraints. When it fails, Proposition~\ref{range} produces $h$ supported in $[a,b]$ with $\M_1(h)=\M_{r^2}(h)=\M_{r^2w}(h)=0$ and $\M_w(h)=1$; convexity of $F(s)=(1+s)\log(1+s)$ and Lemma~\ref{estimate} complete the proof.
\end{proof}

\begin{corollary}\label{powcor}
For $w_q(r)=(1+r)^q$ and every real $q\neq 0$, condition~\eqref{rational} fails on every annulus $0<a<b<\infty$.
\end{corollary}

\begin{proof}
If~\eqref{rational} held on $(a,b)$, real analyticity of $(1-\delta r^2)(1+r)^q-\alpha-\beta r^2$ on $(0,\infty)$ would extend the identity to all $r>0$. Differentiating from the right at $r=0$ yields $q=0$.
\end{proof}

\paragraph{A different sign for the weighted entropy difference.}
The weighted entropy $H_w(f)=\int w f\log f\dd v$ in~\cite[Section~2.6]{DMV} gives another reason to distinguish weighted energy from weighted mass. With $c_0=-\frac32\log(2\pi)$,
\[
 H_w(f)-H_w(M)=\mathcal F_w(f)+c_0\int w(f-M)\dd v
             -\tfrac12\int w|v|^2(f-M)\dd v .
\]
Take $\kappa\notin\{0,1,2\}$ in Theorem~\ref{main}. For $w=w_{q_i}$ the last integral vanishes, and the difference is $(1+c_0)c_i\eps+O(\eps^2)$. Since $1+c_0<0$ and $c_i>0$, both differences are negative for small positive $\eps$, although both weighted logarithms are positive. Reversing the perturbation makes both differences positive and linear in $|\eps|$, while production remains quadratic. Fixing both weighted mass and weighted energy restores equality of the two functionals. See also the weighted Gibbs condition in~\cite[Theorem~1.3]{SSSK}.

For the inverse-power potentials above, $2<s<3$ gives two negative exponents and $s>3$ gives exponents of opposite sign. In either case one perturbation suffices. At $s=3$ only $q_3=-2$ gives a nonzero first variation. The other functional is ordinary entropy, whose control depends on the class of densities, as we show next.

\section{The sharp weight after compensation}\label{sharp}
Subtracting the change in weighted mass removes the first variation. How much weight can the remaining entropy carry? Under the pointwise bound $f\le LM$ the ratio $f/M$ stays in a fixed compact interval. On this interval $M\Phi(f/M)$ is comparable to $(\sqrt f-\sqrt M)^2$, even at zeros of $f$. The factor of $R^2$ incurred on a distant shell in Section~\ref{hot-expo} has disappeared. The sharp weight is now $A$ of~\eqref{count}, the one already present in the square-root estimate. We give the linearized estimate first and then return to the nonlinear problem.

We return to the compensated functional
\[
 E_W(f)=\int M(v)W(|v|)\Phi(f/M)\dd v,\qquad \Phi(x)=x\log x-x+1 .
\]
For $W=w_q$ this is equivalent to $E_q$ of Section~1 and coincides with the second term of~\eqref{splitW}. In dimension three let $\gamma>-3$ and set $\beta(\theta)=b_{\rm f}(\theta)\sin\theta$ on the forward hemisphere. Assume either
\begin{equation}\label{cutoff}
 0<\int_0^{\pi/2}\beta(\theta)\dd\theta<\infty ,
\end{equation}
or, for some $0\le\nu<2$,
\begin{equation}\label{fold}
 \beta(\theta)\asymp\theta^{-1-\nu}\quad\text{near zero},
 \qquad \int_a^{\pi/2}\beta(\theta)\dd\theta<\infty\quad(0<a<\pi/2).
\end{equation}
Assign $\nu=0$ to \eqref{cutoff}. Define
\[
 \kappa=\gamma+\nu,\quad
 j=\begin{cases}1&\text{in \eqref{fold} with }\nu=0,\\0&\text{otherwise},\end{cases}
 \qquad W_{q,b}(r)=(1+r)^q\log^b(e+r),\qquad W_*=W_{\kappa,j}.
\]
Here the second index in $W_{q,b}$ is a real exponent unrelated to the angular kernel.

\begin{theorem}\label{threshold}
Fix $0<m<1<L$. Let $f=Mp$ have the mass, momentum and energy of $M$ and satisfy $m\le p\le L$ almost everywhere. For fixed $q,b\in\R$ the criterion on this class $\mathcal C$ is
\[
 [\,\exists c>0\ \forall f\in\mathcal C:\ \D_B(f)\ge c E_{W_{q,b}}(f)\,]
 \quad\Longleftrightarrow\quad
 q<\kappa\quad\text{or}\quad(q=\kappa,\ b\le j).
\]
Here the equivalence concerns existence of the uniform bound. It remains true under any finite collection of additional constraints $\int(f-M)a(|v|)\dd v=0$ for real-analytic profiles on $(0,\infty)$ bounded near zero and of at most polynomial growth at infinity. The negative statements already hold for radial $p$ with $p-1$ smooth and compactly supported, allowing the support to vary.
\end{theorem}

For classical cutoff kernels the underlying linear estimate is related to Mouhot~\cite[Theorem~1.1]{Mou06}. For power singularities the anisotropic coercivity theorem of Gressman and Strain~\cite[Theorem~8.1]{GS} gives the weighted $L^2$ component under their angular hypotheses with $s=\nu/2$. We give a direct proof of the component needed here. This allows an arbitrary nonzero integrable angular density in \eqref{cutoff} and treats the logarithmic case in the same argument.

\begin{lemma}\label{linear-tail}
Let $\Pi$ be the orthogonal projection in $L^2(M\dd v)$ onto $\spn\{1,v_1,v_2,v_3,|v|^2\}$. For $g$ in that space of square-integrable functions with $\int MW_*g^2<\infty$,
\begin{equation}\label{gs}
 Q_B(g)\ge c_B \int M W_* (g-\Pi g)^2 .
\end{equation}
\end{lemma}

\begin{proof}
Put $m_0=\sqrt M$, $G=m_0(g-\Pi g)$ and $Z=G\otimes m_0+m_0\otimes G$. The collision difference of $Z$ has squared integral against $B\dd\Gamma$ equal to $4Q_B(g)$.

In fact we can use $A$ in place of $W_*$ under~\eqref{moment-angle} alone. For the laws of the lemma, $A\asymp W_*$ by integration at the scale $1/r$. Put $\chi=M^{1/4}$. We first show
\[
 \int A G^2\dd v\lesssim Q_B(g)+\|\chi G\|_2^2.
\]
Apply Lemma~\ref{accumulate} to $Z$ at relative speed $r$ with a fixed large parameter $L$. On $|v|>8L$, $|v_*|\le B_0$ use
\[
 G(v)m_0(v_*)=(Z-Z')+G(v')m_0(v_*')+m_0(v')G(v_*')-m_0(v)G(v_*).
\]
Square and integrate with the angular probability of that lemma and weight $A(|v|)\wedge n$. The left side after squaring controls the corresponding tail of $G^2$, since $M$ has positive mass on the partner ball. The difference costs $C_L Q_B(g)$ after enlarging to all pairs with $r\ge4L$. Reverse the collisions in the two primed terms. On the chosen paths $|v_*'|\gtrsim L$ and $|v'|\asymp r\asymp |v|$. Thus the first primed product costs at most a Gaussian tail times $\int (A\wedge n)G^2$. For the other two products the Gaussian is on the fast particle. The ratio of the truncated weights at the fast and slow velocities is bounded by a polynomial in the fast speed, uniformly in $n$, by dyadic comparison. Their sum therefore costs $o_{L\to\infty}(1)\int(A\wedge n)G^2$. Absorb these terms, bound the integral on $|v|\le8L$ by $C_L\|\chi G\|_2^2$ and let $n\to\infty$.

It remains to control $\|\chi G\|_2^2$ by $Q_B(g)$. Otherwise, by homogeneity take $\|\chi G_i\|_2=1$ and $Q_B(g_i)\to0$. The squares of $u_i=\chi G_i$ are tight by the preceding bound and $\chi^2/A\to0$. With $\mu=\chi m_0$ the signed pair
\[
 u_i\otimes\mu+\mu\otimes u_i=(\chi\otimes\chi)Z_i
\]
is asymptotically invariant under relative rotations on each fixed annulus of relative speeds, by the fixed-angle estimate. The omitted small relative speeds cost uniformly little since $\mu$ is bounded, and the large ones by tightness. The signed compactness argument of Section~\ref{local:6.2.4} now gives a strong $L^2$ limit $u$ along a subsequence. Multiplication by $\chi\otimes\chi$ gives an invariant $h\otimes M+M\otimes h$ with $h=\chi u$. For every collision invariant $p$, we have $\int p\chi u_i=0$ by orthogonality, and $p\chi\in L^2$. The same moments of $h$ vanish. The linear assertion in Section~\ref{local:6.2.3} yields $h=0$, contradicting $\|u\|_2=1$.
\end{proof}

\begin{proof}[Proof of Theorem~\ref{threshold}]
\emph{The upper envelope.}
Write $p=f/M$. There are constants $c_L,C_L>0$ such that
\[
 c_L(\sqrt p-1)^2\le\Phi(p)\le C_L(\sqrt p-1)^2\qquad(0\le p\le L).
\]
Indeed the quotient extends continuously to $p=1$ with value two, and its value at zero is one. Also $H(f\mid M)\le\log L$ and $\int e^{a|v|^2}f\le L\int e^{a|v|^2}M$ for every $0<a<1/2$. Thus~\eqref{heavy-stability} gives
\[
 E_A(f)\le C_L\int A(|v|)(\sqrt f-\sqrt M)^2\dd v\le C D_B(f).
\]
In the two angular regimes of the theorem $A\asymp W_*$, and $W_{q,b}\lesssim W_*$ precisely for the indicated exponents. This proves sufficiency, independently of the extra constraints.

\emph{Thin shells with the prescribed moments.}
We prove necessity directly for the weight $A$ under~\eqref{moment-angle}. This will also give the negative assertion of Corollary~\ref{angular-tail}. The idea is to enforce all the extra moments on the distant shells themselves. The coefficients of the perturbation may depend badly on $R$, but both sides of the inequality will contain the same quadratic expression in those coefficients.

Let $N$ exceed by one the number of scalar constraints, counting mass, the three components of momentum, energy and all prescribed moments. Fix a smooth function $\psi$ on $\R$ vanishing outside $(0,1)$ and equal to one on $[1/4,3/4]$. For $R>N$ put
\[
 s_i=R+i,\quad h_i(v)=\psi(|v|^2-s_i^2),\quad
 U_i=\{v:0<|v|^2-s_i^2<1\},\qquad 0\le i<N.
\]
The $U_i$ are disjoint and lie in $R<|v|<2R$. The homogeneous moment equations for $h=\sum_i a_i h_i$ form a linear system with fewer rows than columns, so choose a nonzero solution. Disjointness gives
\[
 F:=\int Mh^2\dd v=\sum_i a_i^2\int Mh_i^2\dd v>0,\qquad
 \int MT\dd v\lesssim F,\qquad T=\sum_i a_i^2\mathbf 1_{U_i}.
\]
Indeed, in the radial integral the substitution $t=|v|^2-s_i^2$ gives a density proportional to $\sqrt{s_i^2+t}\,e^{-(s_i^2+t)/2}$. Its maximum and minimum on $[0,1]$ are comparable uniformly in $i,R$. No estimate on the individual coefficients $a_i$ is needed.

For each $R$ choose $\eps>0$ so small that $p=1+\eps h$ takes values in $[m,L]\cap[1/2,2]$. For any weight $W$ as in Theorem~\ref{exact}, the dyadic comparison and $\Phi(p)\gtrsim(p-1)^2$ give
\begin{equation}\label{necessary}
 E_W(Mp)\gtrsim \eps^2 W(R)F,\qquad
 \D_B(Mp)\lesssim \eps^2 A(R)F.
\end{equation}
To prove the second inequality, use $MM_*=M'M_*'$ and the Lipschitz bound for $\log$ on $[1/4,4]$. The entropy production is bounded by a constant times
\[
 \eps^2\int BMM_*\big[(h'-h)^2+(h_*'-h_*)^2\big]\dd\Gamma.
\]
Write $r=|v-v_*|$, $z=v'-v$. Then $|z|\le r\theta$ and
\[
 |v'|^2-|v|^2=2v_*\cdot z-|z|^2.
\]
For $r\theta\le1$ use the Lipschitz bound for $\psi$, and for $r\theta>1$ its supremum. Whenever $h_i'-h_i\ne0$, either $v$ or $v'$ belongs to $U_i$. Thus Cauchy--Schwarz in the sum of $N$ terms gives
\[
 (h'-h)^2\lesssim \min(1,r^2\theta^2)
 \big[(1+|v_*|)^2T(v)+(1+|v_*'|)^2T(v')\big].
\]
The two terms have equal integrals by reversal of the collision. Interchanging the particles treats the other difference. After angular integration it remains to estimate
\[
 \int M(v_*)(1+|v_*|)^2r^\gamma H_*(r)\dd v_*\lesssim A(|v|).
\]
For $r\ge1$, iterate the dyadic comparison for $A$ and use that the ratio of $1+r$ and $1+|v|$ in either order is at most $1+|v_*|$. For $r<1$ use $H_*(r)\lesssim 1$, retain the locally integrable factor $r^\gamma$ and absorb the polynomial loss into the Gaussian in $v_*$. This proves~\eqref{necessary} since $A(|v|)\asymp A(R)$ on the shells.

A uniform inequality now requires $W(R)\lesssim A(R)$, after cancelling the positive factor $\eps^2F$. For the angular laws of the theorem, $A(R)\asymp R^\kappa\log^j R$. Comparing exponents gives the stated threshold. The construction uses only continuity of the extra profiles on $(0,\infty)$.
\end{proof}

\subsection*{Reading the weight from the angular distribution}
The weight $A$ counts deflections through angles larger than $1/r$ and also accounts for the accumulated effect of all smaller deflections. The latter can dominate, as in the example opening Section~\ref{endpoint}.

\begin{corollary}\label{angular-tail}
In dimension three let $\gamma>-3$ and assume only~\eqref{moment-angle} for the folded density. Fix $L>1$. Among densities with the same mass, momentum and energy as $M$ and with $0\le f\le LM$, with or without the additional constraints of Theorem~\ref{threshold}, one has $\D_B\ge cE_W$ uniformly for some $c>0$ if and only if
\[
 W(r)\lesssim A(r) \qquad(r\ge1)
\]
for the profiles of Theorem~\ref{exact}.
\end{corollary}
\begin{proof}
The upper-envelope argument above gives $E_A(f)\le C D_B(f)$ under~\eqref{moment-angle} alone. On $[0,1]$, $W$ is bounded and $A$ has a positive minimum. Thus the comparison at $r\ge1$ suffices.

For necessity, apply the shell construction in the proof of Theorem~\ref{threshold} with $m=1/2$. Both bounds in~\eqref{necessary} were proved under~\eqref{moment-angle} alone, and all the tests satisfy the prescribed moment equations.
\end{proof}

For example, if $\beta(\theta)\asymp\theta^{-1}(\log(1/\theta))^{a-1}$ near zero with $a>0$ and finite mass away from zero, then $H_b(s)\asymp(\log s)^a$. Moreover $H_b(2s)-H_b(s)=O((\log s)^{a-1})$, so~\eqref{dyadic} holds after increasing $s_0$. The optimal weight is comparable to $(1+r)^\gamma\log^a(e+r)$. The logarithmic scale also arises in the regularity theory of Maxwell molecules with Debye--Yukawa interactions \cite{GL}. Here it measures velocity growth in a nonlinear entropy inequality.

\subsection*{Returning to the weighted logarithm}
\begin{corollary}\label{classification}
Under the hypotheses of Theorem~\ref{threshold} with any prescribed finite family of real-analytic radial moment constraints, let $S$ denote the span on $(0,\infty)$ of $1$, $r^2$, and the prescribed constraint profiles. A uniform bound $\D_B(f)\geq \lambda\,\W_q(f)$ ($\lambda>0$) holds on the class of Theorem~\ref{threshold} if and only if
\[
 w_q\in S\qquad\text{and}\qquad q\leq\gamma+\nu .
\]
\end{corollary}

\begin{proof}
If $w_q\notin S$, real analyticity preserves $w_q\notin S|_{(1,2)}$, so Proposition~\ref{range} yields $h\in C_c^\infty(\R^3)$ supported on $1\leq |v|\leq2$ annihilating $S$ with $\M_{w_q}(h)=1$; expansion~\eqref{denom} and Lemma~\ref{estimate} then give $\D_B(f_\eps)/\W_q(f_\eps)\to 0$. Conversely, if $w_q\in S$, then $\int w_q(f-M)\dd v=0$ across the class, so $\W_q=E_{w_q}\asymp E_q$ and Theorem~\ref{threshold} applies directly.
\end{proof}

\section{How much energy can fast particles carry?}\label{energy}
Consider a detector that records velocities only up to speed $R$. How much energy could it miss if we know the relative entropy and the instantaneous dissipation? We measure energy by the second moment. A particle at speed $s$ carries energy $s^2$, and Section~\ref{endpoint} assigns it a collision cost of order $K(s)$ in the tail estimate. The gas can place its fast population anywhere beyond the detector. This is why we need the infimum of $K(s)/s^2$ over all $s\ge R$, even if the cost is high at $R$ itself.

\begin{theorem}[Energy above a speed threshold]\label{shell}
Under~\eqref{moment-angle}, fix any $D_0>0$. Put
\[
 \ell(R)=\inf_{s\ge R}\frac{K(s)}{s^2},\qquad
 \mathcal T(R)=
 \sup_{\substack{f\in\mathcal F_{H_0}\\D_B(f)\le D_0}}
 \int_{|v|>R}|v|^2f(v)\dd v .
\]
Then, as $R\to\infty$,
\[
 \boxed{\displaystyle \mathcal T(R)\asymp\frac{1}{1+\ell(R)}.}
\]
In particular the energies are uniformly integrable at high speeds exactly when $K(s)/s^2\to\infty$.
\end{theorem}
\begin{proof}
For all sufficiently large $R$ the tail bounds give $\int_{|v|>R} K(|v|) f(v)\dd v\le C D_B(f)+1$. To see the order of choices, first fix $L$ in~\eqref{k-tail}. The estimate preceding Section~\ref{logcost}, applied with a second parameter $L'$ on $|v|>cR$, bounds the $A$-tail by $C(L')^2 D_B+C(L')^{-2}\int A f$. Since $\int A f\le C(D_B+1)$, we can make the constant term at most one by taking $L'$ large and then $R$ sufficiently large. Adding the total energy gives
\[
 (1+\ell(R))\int_{|v|>R}|v|^2 f(v)\dd v\le d+C D_B(f)+1.
\]
This proves the upper bound without a lower bound on $\ell$.

When $\ell$ is eventually positive there is a useful refinement. Take $W(s)=K(s)/(1+s)^2$ in Theorem~\ref{exact}, noting that $W(s)\ge\frac14 K(s)/s^2\ge\ell(R)/4$ for $s\ge R\ge1$. For $|v|>R\ge3$ with $f\ge e^{-|v|^2/4}$ we have $\log(f/M)\ge |v|^2/4$, so $8M\Phi(f/M)\ge |v|^2 f$. The remaining integral is bounded by $e^{-R^2/8}\int |v|^2 e^{-|v|^2/8}\dd v$. Thus
\begin{equation}\label{instant}
 \int_{|v|>R}|v|^2 f(v)\dd v\le
 C\,D_B(f)/\ell(R)+C e^{-cR^2}.
\end{equation}
For the reverse bound in the theorem use~\eqref{algebraic}. We want the energy $e$ of $P$ to be at least $d$. To arrange this, replace $P$ by the average of its two translates by a fixed vector of length $d$ and its negative. This adds $d^2$ to $e$. The average is even, comparable to the original density and satisfies the same log ratio bound, so~\eqref{algebraic-cost} still holds.

Choose $s\ge R$ with $K(s)/s^2\le1+\ell(R)$ and place the fast centers at speed $S=2s$. By dyadic comparison $K(S)\le C S^2(1+\ell(R))$. Put
\[
 \alpha=\frac{\epsilon_0}{S^2(1+\ell(R))},\qquad
 p=\tau+2\alpha,\qquad h=pe+2\alpha S^2,\qquad
 t^2=\frac{(1-p)d}{d-h}.
\]
We have $pd\le h\le(\tau+2\epsilon_0)e+2\epsilon_0$. For small $\tau,\epsilon_0$ this ensures $h\le d/2$ and $1\le t^2\le2$. In particular $d\log t\le d(t^2-1)\le2h$, and the entropy bound following~\eqref{algebraic} applies. Fix $\tau$ small enough that the first term of~\eqref{algebraic-cost} is at most $D_0/2$ and the entropy bound has room to spare. Then take $\epsilon_0>0$ sufficiently small to meet both caps, uniformly in $R$, since $\alpha K(S)\le C\epsilon_0$.

The unit ball about either fast center lies entirely beyond the detector for $R>2$. On this ball the density is at least $c\alpha$ and the speed is at least $S/2$. This contributes at least $c'\alpha S^2$ to the unseen energy and proves the lower bound.
\end{proof}

Two gases can therefore obey the strong inequality and differ in their high-speed tails. With a finite nonzero angular mass and $\gamma=2$, the largest possible energy above $R$ is of order $1/\log R$ (and $1/(\log R)^2$ for $\beta(\theta)\asymp\theta^{-1}$). With a pure angular power $0<\nu<2$ and $\gamma=2-\nu$, it stays bounded away from zero. The supremum allows the density to vary with $R$.

For Landau diffusion the corresponding supremum is comparable to $(1+R^\gamma)^{-1}$ for $\gamma>-d$. If $\gamma\ge0$, Theorem~\ref{uniform} and the same entropy estimate bound the energy by $C D_{L,\gamma}(f)R^{-\gamma}+Ce^{-cR^2}$. If $\gamma<0$, use the total energy. For the lower bound place the two translates from Section~\ref{grazing} at speed $S=2R$ and choose
\[
 aS^2=\frac{\epsilon_0}{1+R^\gamma},\qquad
 t^{-2}=1-\frac{2aS^2}{d}.
\]
For small $\epsilon_0$ we have $1\le t\le2$ and $d\log t\le4aS^2$. The estimate $D_{L,\gamma}\le CaS^{\gamma+2}$ is uniform over these temperatures. Thus a fixed $\epsilon_0>0$ suffices for both caps. A unit ball about either fast center contributes at least $caS^2$ to the energy beyond $R$.

For a trajectory as in Section~\ref{local:6.5}, when $\ell(R)>0$ for large $R$, integration of~\eqref{instant} gives
\[
 \int_{t_1}^{t_2}\int_{|v|>R}|v|^2 f_t(v)\dd v\dd t
 \le C\frac{H(t_1)-H(t_2)}{\ell(R)}
       +C(t_2-t_1)e^{-cR^2}.
\]
This uses the entropy lost over the observation interval and requires no pointwise bound on production. The lower bound in Theorem~\ref{shell} concerns individual states only.

\subsection*{Inverse-power interactions}
For the three-dimensional repulsive potentials $\varphi(r)=r^{-(s-1)}$, $s>2$, the exponents of Section~\ref{obstruction} give $\gamma+\nu=(s-3)/(s-1)<1$. On the entropy sublevel the strong inequality always fails. How much tail information restores it? Substitution in~\eqref{gain} gives
\[
 q_\eta=\frac{(s-2)\eta-(s+1)}{s-1},\qquad
 q_\eta\ge0\quad\Longleftrightarrow\quad
 \eta\ge\frac{s+1}{s-2}.
\]
At $s=5$ the critical order is two. For $s>5$ the critical order decreases towards the hard-sphere value one. For $2<s<5$ even a Gaussian moment of the form in Section~\ref{moments-section} is insufficient. Generation of such moments by the evolution is a separate question.

At $s=3$ the strong inequality does hold under two-sided Maxwellian bounds by Theorem~\ref{threshold}. Under those bounds the entropy density is comparable to $(\sqrt f-\sqrt M)^2$. With an integral Gaussian moment a shell at speed $R$ can still carry entropy of order $R^2$ per particle, as in Section~\ref{hot-expo}.

\subsection*{The energy cost of narrowing the angular range}
\begin{corollary}\label{wp-energy}
For the nonproduct kernels~\eqref{wp-kernel}, define $\mathcal T_p(R)$ as in Theorem~\ref{shell} with $B=B_p$. For every fixed $H_0,D_0>0$,
\[
 \mathcal T_p(R)\asymp\frac{1}{1+W_p(R)}\qquad(R\to\infty).
\]
\end{corollary}
\begin{proof}
More generally the proof of Theorem~\ref{shell} applies to $K_B$ under~\eqref{floor} and dyadic comparability of $A_B,K_B$. Its upper bound uses the same integrated tail estimate. In the lower bound use the first row of~\eqref{tilted-cost} at twice the selected speed. Dyadic comparison again bounds the cost at the new speed, and the same unit ball lies beyond $R$.

For $B_p$,~\eqref{wp-symbol} gives $K_B(s)\asymp s^2 W_p(s)$ at infinity. As in Corollary~\ref{window-exp}, $A_B$ is comparable on dyadic intervals. If $\gamma\ge h_p$, then $W_p$ is nondecreasing, and the tail infimum of $K_B(s)/s^2$ is comparable to $W_p(R)$. Otherwise $W_p$ tends to zero and that infimum vanishes. In the latter case both sides of the asserted comparison are of order one.
\end{proof}

With $\gamma=2$ and $\nu=1$, changing $p=1$ to $p=2$ raises the maximum unseen energy from order $1/R$ to order $1/\log R$. Both gases obey the strong inequality.

\subsection*{What the threshold tells us}
Return to the colder gas at the start of the paper. To rule out a fixed loss of energy along a sequence with \emph{vanishing} production, a positive lower limit of $K(s)/s^2$ suffices. If production is merely \emph{bounded}, a positive amount of energy can remain beyond any prescribed range as the state varies unless $K(s)/s^2$ tends to infinity. This is the difference between the two critical examples following Theorem~\ref{shell}. With $\gamma=2$ and angular cutoff the cost per unit energy grows logarithmically. For a pure angular power with $0<\nu<2$ and $\gamma+\nu=2$, it stays of order one. The strong inequality holds in both cases.

These are statements about the cost at a given time. They use no monotonicity of $D_B$, which can fail for hard spheres~\cite{Sil}. The first variation in Section~\ref{obstruction} concerns a different measurement. Even if the tails agree exactly with $M$, a bounded range of speeds can reveal a change of first order in the distribution. The appendices examine what such a measurement can tell us about a hard-sphere gas.

Two questions remain. Can the constants be made explicit uniformly up to diffusion? Without~\eqref{radial-cost}, how narrow a dip in the collision cost can thermal averaging detect?

\clearpage
\appendix
\section{Speed observables and detectability in a hard-sphere gas}\label{gas}

Consider two expanding gas clouds with the same initial mass, momentum and energy densities at every point. Two bounded speed measurements will separate the clouds to first order in $\eps$, while the entropy produced on a fixed short interval is of order $\eps^2$. We first prove this for the kinetic equation. We then use Deng, Hani and Ma~\cite{DHM} to estimate the errors in empirical measurements in the Boltzmann--Grad limit. For the development of the hierarchy approach see~\cite{Lan75,Spo91,GSRT13,PS}. Finally we ask how well an observer with the entire microscopic configuration can distinguish the preparations.

\subsection{The hard-sphere kernel and its algebraic moment constraint}
In the impact-direction parametrization $\omega\in S^2$, the hard-sphere collision kernel in \cite[(1.13)--(1.14)]{DHM} is $(u\cdot\omega)_+$. Setting $k=u/|u|$ and mapping $\omega$ on the incoming hemisphere $\{k\cdot\omega>0\}$ to the scattering direction $\sigma=k-2(k\cdot\omega)\omega\in S^2\setminus\{k\}$, differentiation of $k\cdot\sigma=1-2(k\cdot\omega)^2$ yields the surface-area Jacobian $\dd\sigma=4(k\cdot\omega)\dd\omega$. Thus the hard-sphere kernel in~\eqref{D} takes the constant-cross-section form $B_{\rm hs}(u,\sigma)=|u|/4$, corresponding in the cutoff classification ($\gamma=1$, $\nu=0$, $\kappa=1$) to the Gaussian-tail weights $w_{-1}$ and $w_1$.

For hard spheres the two exponents in Theorem~\ref{main} are $-1$ and $1$. The choice of constraints matters here. By Lemma~\ref{algebra}(2),
\begin{equation}\label{hsidentity}
 r^2 w_{-1}(r)=\frac{r^2}{1+r}=(1+r)+\frac{1}{1+r}-2=w_1(r)+w_{-1}(r)-2 ,
\end{equation}
so fixing both mass and the $w_{-1}$-weighted energy forces the first variations of $\W_1$ and $\W_{-1}$ to sum to zero. Each bound still fails separately. To obtain two positive signals with the same perturbation, we impose only the physical moments $1,v,|v|^2$. By Lemma~\ref{algebra}(1) and Proposition~\ref{range}, we fix a radial profile $h\in C_c^\infty(\R^3)$ supported on $1\leq |v|\leq2$ satisfying
\[
 \M_1(h)=\M_{r^2}(h)=0,\qquad
 \M_{w_{-1}}(h)=\M_{w_1}(h)=1 .
\]

\subsection{A freely expanding inhomogeneous cloud}
Write $z=(x,v)\in\R^6$, $\dd z=\dd x\dd v$, and consider the freely expanding local-Maxwellian cloud and its velocity-perturbed counterpart
\[
 F(t,x,v)=M(x-tv)M(v),\qquad
 f_\eps(0,x,v)=F(0,x,v)\big(1+\eps h(v)\big),
\]
where $M(x)=(2\pi)^{-3/2}e^{-|x|^2/2}$ denotes the spatial Gaussian of unit mass. At $t=0$, $f_\eps(0)$ and $F(0)$ share identical local mass, momentum, and kinetic energy densities at every $x\in\R^3$. Because $F(t,x,v)=(2\pi)^{-3}\exp(-\frac12(|x-tv|^2+|v|^2))$ solves free transport $(\partial_t+v\cdot\nabla_x)F=0$ and is locally Maxwellian in $v$ at each $(t,x)$, its collision integral vanishes identically and its global velocity marginal remains $M(v)$ for all $t\geq 0$.

To limit the influence of any one fast particle, use the bounded speed scores
\[
 a_-(v)=(1+|v|)^{-1},\qquad a_+(v)=\min\{1+|v|,3\}.
\]
Notice that $a_+(v)=w_1(|v|)$ throughout the support $\{1\leq |v|\leq 2\}$ of $h$, so the cap at~$3$ leaves the initial variation $\M_{a_+}(h)=\M_{w_1}(h)=1$ untouched. Define the macroscopic score shifts and spatially integrated entropy production rate by
\[
 S_a(t)=\int_{\R^6} a(v)\big(f_\eps(t,z)-F(t,z)\big)\dd z,\qquad
 \mathcal P(t)=\int_{\R^3}\D_{B_{\rm hs}}\big(f_\eps(t,x,\cdot)\big)\dd x .
\]
\par\goodbreak
Here and in Theorem~\ref{cloud}, $f_\eps$ is the mild solution constructed below. We prove uniqueness in the closed ball of the Gaussian weighted space used in the construction.\par\nopagebreak[4]

\begin{theorem}\label{cloud}
There exist constants $T,c,C>0$ independent of $\eps$ such that, for all sufficiently small $\eps>0$, the mild solution $f_\eps$ to the hard-sphere Boltzmann equation on $[0,T]\times\R^6$ satisfies
\begin{align}
 \tfrac12\eps\leq S_a(t)&\leq \tfrac32\eps
       &&(a=a_-,a_+,\quad 0\leq t\leq T),\label{signal}\\
 c\eps^2\leq\int_0^T\mathcal P(t)\dd t&\leq C\eps^2 .\label{budget}
\end{align}
Moreover, uniformly for $t\in[0,T]$ and $q\in\{-1,1\}$,
\begin{equation}\label{moving}
 \int_{\R^6} w_q(|v|) f_\eps(t,z)\log\frac{f_\eps(t,z)}{F(t,z)}\dd z
   =\int_{\R^6} w_q(|v|)\big(f_\eps(t,z)-F(t,z)\big)\dd z+O(\eps^2)
   =\eps+O(t\eps+\eps^2).
\end{equation}
\end{theorem}

\begin{proof}
\emph{Dispersive control along free trajectories.}
Following the Illner--Pulvirenti dispersive framework~\cite{IP86,IP}, set $Y_t(x,v)=|x-tv|^2+|v|^2$, $b_t=\frac38-t$, and restrict to $0\leq t\leq T\leq \frac{1}{16}$ (so $b_t\in[\frac{5}{16},\frac38]$). On the Banach space $X_T=\{g\in C([0,T]\times\R^6):\|g\|_*<\infty\}$ equipped with $\|g\|_*=\sup_{t,z} e^{b_tY_t}|g(t,z)|$, write $Q(g,l)=\iint B_{\rm hs}(g'l_*'-gl_*)\dd v_*\dd\sigma$.

In any elastic collision at fixed $(t,x)$, conservation of momentum $v'+v_*'=v+v_*$ and energy $|v'|^2+|v_*'|^2=|v|^2+|v_*|^2$ implies $Y_t(x,v')+Y_t(x,v_*')=Y_t(x,v)+Y_t(x,v_*)$. Integrating out $v_*$ against $e^{-b_t|v_*|^2}\geq e^{-b_t Y_t(x,v_*)}$ bounds both gain and loss terms pointwise by $C\|g\|_*\|l\|_*(1+|v|)e^{-b_tY_t(x,v)}$.

Along free characteristics $(s,x-(t-s)v,v)$, $Y_s$ equals $Y_t(x,v)=:Y$ independently of $s$, while $b_t-b_s=-(t-s)$, so
\[
 \sup_{Y\geq 0}\int_0^t(1+\sqrt Y)e^{-(t-s)Y}\dd s
 \leq t+C\sqrt t .
\]
Consequently the Duhamel bilinear operator has norm $O(\sqrt T)$. It preserves continuity. Indeed, in the impact parametrization the outgoing velocities depend continuously on the incoming data for each fixed normal. On compact velocity sets the partner Gaussian gives an integrable majorant. For the time integral, extend to $[0,T]$ with the indicator of $s\le t$ and use dominated convergence, since the single endpoint is immaterial.

To obtain positivity, replace the collision term by $Q(g^+,g^+)$, where $g^+=\max(g,0)$. The positive-part map is nonexpansive. For $|\eps|\|h\|_\infty\le1/2$ the free evolution of the initial data has norm at most $\frac32(2\pi)^{-3}$. Thus for $T$ small the modified integral equation is a contraction on the closed ball of radius $3(2\pi)^{-3}$. Along each characteristic the solution is absolutely continuous. Wherever it is negative, the loss term is zero and the gain term is nonnegative, so it cannot cross below zero. We have thus obtained a solution of the original equation. The same bilinear estimate makes the original map a contraction on this ball as well, proving uniqueness there. Its collision frequency is at most $C(1+|v|)$, so integration along characteristics gives $f_\eps(t,z)\ge\tfrac12 F(t,z)e^{-Ct(1+|v|)}$.

Subtracting the free-transport equation for $F$ and iterating once more gives
\begin{equation}\label{cloudnorm}
 \|f_\eps-F\|_*\leq C\eps,\qquad
 \big\|(f_\eps-F)/\eps-F\,h(v)\big\|_*\leq C\sqrt T ,
\end{equation}
with constants uniform for all smaller $T>0$.

\emph{Macroscopic signals and entropy dissipation.}
Integrate the mild identity along characteristics and change variables by the free shear, whose Jacobian is one. Against each velocity test in $\{a_\pm,w_{\pm 1}\}$ the free transport term preserves the integral. The identity
\[
 Q(f_\eps,f_\eps)-Q(F,F)=Q(f_\eps-F,f_\eps)+Q(F,f_\eps-F)
\]
and~\eqref{cloudnorm} bound the time derivative of the integral almost everywhere by $C\eps$ in absolute value. Each initial shift is $\eps$, so the shift at time $t$ is $\eps+O(t\eps)$. Shrinking $T$ gives~\eqref{signal}.

Since $0\leq\Phi(p)\leq(p-1)^2$ for all $p>0$ and $F=(2\pi)^{-3}e^{-Y_t/2}$, bound~\eqref{cloudnorm} yields
\[
 0\leq\int_{\R^6} w_q(|v|) F\Phi(f_\eps/F)\dd z
 \leq C\eps^2\int_{\R^6} w_q(|v|) e^{-(2b_t-1/2)Y_t}\dd z\leq C'\eps^2
\]
because $2b_t-\frac12\geq \frac18>0$ on $[0,\frac{1}{16}]$, proving~\eqref{moving}.

The function $\log F=-3\log(2\pi)-\frac12 Y_t$ is constant along free transport and is a collision invariant at each $(t,x)$. Also $|\log f_\eps|\leq C(1+Y_t)$ by the upper and lower Gaussian bounds. Differentiating $f_\eps\log(f_\eps/F)-f_\eps+F$ along characteristics and symmetrizing as in~\eqref{D} therefore yields the exact entropy identity
\[
 \int_0^T\mathcal P(t)\dd t
 =\int_{\R^6} F(0)\Phi(1+\eps h)\dd z
  -\int_{\R^6} F(T)\Phi\big(f_\eps(T)/F(T)\big)\dd z
 \leq C\eps^2 .
\]
For the matching lower bound in~\eqref{budget}, choose a bounded open set of collision parameters $(v,v_*,\sigma)$ of positive measure on which $|u|>0$ and $|\Delta h|$ are bounded away from zero (as in Lemma~\ref{estimate}) and restrict position to $|x|\leq 1$. On the closure of this bounded set $F$ and its three collision partners are bounded below, and~\eqref{cloudnorm} gives $f_\eps/F=1+\eps(h+O(\sqrt T))$ across all four velocities, so $(f_\eps'f_{\eps*}')/(F'F_*')-(f_\eps f_{\eps*})/(FF_*)=\eps(\Delta h+O(\sqrt T)+O(\eps))$. Fixing $T>0$ sufficiently small first and then taking $\eps>0$ small bounds the dissipation integrand below by $c\eps^2$ on this set for all $t\in[0,T]$.
\end{proof}

\subsection{Empirical speed counts in the Boltzmann--Grad limit}
Let $\delta\in(0,1)$ denote the microscopic hard-sphere diameter (independent of the perturbation amplitude $\eps$), and consider the grand-canonical hard-sphere ensemble of \cite[Definition~1.3]{DHM} on $\R^3\times\R^3$ with initial one-particle profile $f_\eps(0)$ and Boltzmann--Grad activity $\lambda_\delta=\delta^{-2}$ (so the expected particle number is $\bar n=\mathbb E N\sim\delta^{-2}$). Write $D_n=\{(x_1,\ldots,x_n):|x_i-x_j|>\delta\ \text{for }i\ne j\}$. The initial law $P_\eps^\delta(0)$ is a Poisson process with intensity $\lambda_\delta f_\eps(0,z)\dd z$ conditioned on the centers lying in $D_N$. Its image under the elastic flow is $P_\eps^\delta(t)$. Denote its sector densities relative to $\dd Z_n/n!$ by $W_n(t)$, where $Z_n=(z_1,\ldots,z_n)$. We normalize the correlation densities by
\[
 \int \psi f_s^\delta(t)\dd Z_s
 =\delta^{2s}\mathbb E\sum_{i_1,\ldots,i_s}^{\rm distinct}
       \psi(z_{i_1}(t),\ldots,z_{i_s}(t))
\]
for bounded measurable $\psi$, with the sum over ordered tuples. For a bounded measurable velocity test $a$, define the centered empirical readout
\[
 X_a(t)=\delta^2\sum_{i=1}^{N} a\big(V_i(t)\big)-\int_{\R^3} a(v)M(v)\dd v .
\]

\begin{corollary}\label{particles}
There exists an exponent $\theta\in(0,1]$ such that, uniformly for $t\in[0,T]$ and small $\eps,\delta>0$,
\[
 \mathbb E\big|X_a(t)-S_a(t)\big|^2 \leq C\|a\|_\infty^2\delta^\theta .
\]
At any prescribed time $t\in[0,T]$, if $\delta^\theta=o(\eps^2)$, both empirical readings $X_{a_-}(t)$ and $X_{a_+}(t)$ (as well as their time averages over $[0,T]$) simultaneously exceed $\eps/4$ with probability tending to~$1$.
\end{corollary}

\begin{proof}
Apply \cite[Theorem~1]{DHM} with velocity-decay parameter $\beta=\frac{1}{16}$ (so $2\beta=\frac18<\frac{5}{16}\leq b_t$). Bound~\eqref{cloudnorm} verifies their uniform Maxwellian upper bound~(1.16) on $[0,T]$, while the spatial Gaussian $M(x)$ and $\nabla_x M(x)$ give finite lattice-supremum norms in~(1.17) uniformly in $\eps$. Their correlation estimate~(1.18) therefore supplies $\theta_0>0$ (which we replace by $\theta=\min\{\theta_0,1\}\in(0,1]$ so that $\delta^2\leq\delta^\theta$) such that the rescaled one- and two-particle correlation functions $f_1^\delta(t),f_2^\delta(t)$ satisfy
\[
 \|f_1^\delta(t)-f_\eps(t)\|_1
 +\big\|f_2^\delta(t)-f_\eps(t)^{\otimes 2}\mathbf 1_{\{|x_1-x_2|>\delta\}}\big\|_1
 \leq 2\delta^\theta .
\]
Because the spatial marginal of $f_\eps(t)$ has mass~$1$ and uniformly bounded $L^\infty$ norm by~\eqref{cloudnorm}, removing the exclusion indicator costs $O(\delta^3)$. Writing $Y=X_a(t)+\int aM\dd v$, the factorial-moment normalization \cite[(1.11)]{DHM} gives
\[
 \mathbb E Y=\int_{\R^6} a(v)f_1^\delta(t,z)\dd z,\qquad
 \mathbb E Y^2=\delta^2\int_{\R^6} a(v)^2 f_1^\delta(t,z)\dd z
   +\iint_{\R^{12}} a(v_1)a(v_2)f_2^\delta(t,z_1,z_2)\dd z_1\dd z_2 ,
\]
where the $\delta^2$ term accounts for diagonal pairs $i=j$. By scaling we may assume $\|a\|_\infty\leq1$. Expanding $\mathbb E|Y-\int a f_\eps(t)|^2$ gives $O(\delta^\theta+\delta^2+\delta^3)\leq C\delta^\theta$. Chebyshev's inequality and a union bound yield the single-time detection statement, and Jensen's inequality gives the same bound for time averages.
\end{proof}

\subsection{Optimal microscopic distinguishability at the fluctuation scale}
The two signals in Corollary~\ref{particles} use only averages of bounded functions of speed. What changes if every position and velocity is available? Suppose an ideal observer records the complete microscopic configuration $(X_1(t),V_1(t),\ldots,X_N(t),V_N(t))$ of a single cloud at time $t$ (up to particle permutation). Let $P_\eps^\delta(t)$ and $P_0^\delta(t)$ denote the resulting probability laws on the grand-canonical phase space for the perturbed and reference preparations, set $I_h=\int_{\R^3} M(v)h(v)^2\dd v>0$, and write $G(u)=(2\pi)^{-1/2}\int_{-\infty}^u e^{-r^2/2}\dd r$.

\begin{proposition}\label{test}
Assign the two preparations equal prior probabilities $1/2$. As $\delta,\eps\downarrow 0$ with $\eps/\delta\to\tau\in[0,\infty]$, the minimal Bayes error probability for distinguishing $P_\eps^\delta(t)$ from $P_0^\delta(t)$ at any time $t\geq 0$ converges to
\[
 G\!\left(-\tfrac12\tau\sqrt{I_h}\right)
\]
(interpreted as $0$ when $\tau=\infty$). Observing the entire microscopic trajectory over time yields the exact same optimal error probability.
\end{proposition}

\begin{proof}
Outside a Lebesgue-null set of initial states, the hard-sphere flow $H(t)$ is an invertible measure-preserving transformation on each $N$-particle sector~\cite[Proposition~1.2]{DHM}. A snapshot at time $t$ thus determines the initial state almost surely. The full trajectory does too, by evaluation at time zero. Conversely, both observations are measurable functions of the initial state, so each preserves the likelihood ratio and the minimal Bayes error.

At $t=0$, hard-sphere exclusion constrains positions alone, and $f_\eps(0)$ shares the exact spatial marginal $M(x)$ of $F(0)$. Hence $P_\eps^\delta(0)$ and $P_0^\delta(0)$ induce the same joint law on the particle count $N$ and initial centers $X_1(0),\ldots,X_N(0)$; conditioned on these, the initial velocities $V_1(0),\ldots,V_N(0)$ are independent draws from $M$ under $P_0^\delta(0)$ and from $M(1+\eps h)$ under $P_\eps^\delta(0)$. The log-likelihood ratio $\log(\dd P_\eps^\delta(0)/\dd P_0^\delta(0))$ is thus
\[
 Z=\sum_{i=1}^N\log\big(1+\eps h(V_i(0))\big)
  =\eps\sum_{i=1}^N h(V_i(0))-\frac{\eps^2}{2}\sum_{i=1}^N h(V_i(0))^2+O(N\eps^3)
\]
uniformly in the velocities since $h$ is bounded. Applying Corollary~\ref{particles} (whose estimate also applies at $\eps=0$) at $t=0$ with $a\equiv 1$ gives $\delta^2 N\to 1$ in mean square under both laws. When $\tau\in[0,\infty)$, conditioning on $N$ shows that for each $\xi\in\R$,
\[
 \mathbb E_0\big[e^{i\xi Z}\mid N\big]
 =\Big(\mathbb E_M\big[e^{i\xi\log(1+\eps h(V))}\big]\Big)^N
 =\Big(1-\tfrac12(i\xi+\xi^2)\eps^2 I_h+O_\xi(\eps^3)\Big)^N
 \longrightarrow \exp\!\big(-\tfrac12(i\xi+\xi^2)s^2\big)
\]
in probability as $N\eps^2=(\delta^2 N)(\eps/\delta)^2\to\tau^2$, where $s=\tau\sqrt{I_h}$ (since $\mathbb E_M[h]=0$ and $\mathbb E_M[h^2]=I_h$). In particular $N\eps^3\to0$ in probability. The conditional characteristic functions have modulus at most one, so taking expectations preserves the limit. By L\'evy's continuity theorem, $Z\Rightarrow sU-\frac12 s^2$ with $U\sim\mathcal N(0,1)$, so the minimal Bayes error $\frac12\mathbb E_0[\min\{1,e^Z\}]$ converges to $\frac12\mathbb E[\min\{1,e^{sU-s^2/2}\}]=G(-s/2)$. When $\tau=\infty$, decide arbitrarily on $\{N=0\}$, whose probability tends to zero. For $N>0$, thresholding the empirical mean $N^{-1}\sum_{i=1}^N h(V_i(0))$ at $\frac12\eps I_h$ yields conditional means $0$ and $\eps I_h$ with conditional variances $O(1/N)$, so $N\eps^2\to\infty$ in probability sends the error to zero.
\end{proof}

At $\eps=0$ the initial one-particle density has score $h$ and Fisher information $I_h=\int Mh^2\dd v$. The initial kinetic relative entropy $\int f_\eps(0)\log(f_\eps(0)/F(0))\dd z$ equals $\frac12 I_h\eps^2+O(\eps^3)$, while by conditional independence the full ensemble relative entropy satisfies
\[
 \operatorname{KL}\big(P_\eps^\delta(t)\mid P_0^\delta(t)\big)
 =\operatorname{KL}\big(P_\eps^\delta(0)\mid P_0^\delta(0)\big)
 =\bar n\int_{\R^3} M(1+\eps h)\log(1+\eps h)\dd v
 =\tfrac12\bar n I_h\eps^2+O(\bar n\eps^3) .
\]
At the fluctuation scale $\eps\sim\tau\delta$ with $0<\tau<\infty$ ($\bar n\eps^2\sim\tau^2$), a vanishing per-particle kinetic entropy $O(\delta^2)$ corresponds to an $O(1)$ total statistical information content across the cloud, conserved for all time by the reversible Liouville flow even as the one-particle relative entropy dissipates according to~\eqref{budget}. Proposition~\ref{test} uses only initial conditional independence and reversibility. It gives no central limit theorem for the restricted scores $X_{a_\pm}(t)$ at $t>0$. For dynamical fluctuations see Bodineau, Gallagher, Saint-Raymond and Simonella~\cite{BGSS} and, for finite-dimensional limits in the whole space with exact microscopic centering, the preprint~\cite{OAI}. A small ratio of short-time dissipation to a linear speed signal does not imply slow long-time thermalization.

\section{The information cost of independent sampling}\label{info}

Because the hard-sphere Liouville flow is reversible and volume-preserving on every $N$-particle sector, the full microscopic state loses neither Gibbs--Shannon entropy~\cite{Jay} nor statistical distinguishability between preparations (Proposition~\ref{test}). Where, then, does the strictly positive Boltzmann entropy production $\int_0^T\mathcal P(s)\dd s=\Theta(\eps^2)$ of Theorem~\ref{cloud} reside at the particle level? A classical physical insight~\cite{Jay,Spo91,Leb93,CIP,GL04,Vil13,one} is that kinetic irreversibility measures the information discarded when one forgets multi-particle correlations built by collisions and reconstructs the gas by drawing particles independently from its evolving one-particle profile. We make this quantitative in the grand-canonical Boltzmann--Grad limit by separating the static $O(\delta)$ hard-core excluded-volume cost at $t=0$ from the dynamical increment over the fixed interval $[0,T]$.

Cen~\cite[Sec.~III]{Cen} discusses the difference between the Boltzmann $H$-function and the conserved entropy of the full hard-sphere ensemble, and suggests that neglecting the correlations in the kinetic limit has infinitesimal entropy cost. The size of the sample is decisive here. The correlation estimate of~\cite{DHM} concerns at most logarithmically many labels. For the whole cloud, fix a small $\eps>0$ and the positive time $T$ of Theorem~\ref{best}. As $\delta\downarrow0$, the cost per expected particle at $T$ has a positive limit even after optimizing the common sampling density.

Entropy and chaos have also been studied extensively for stochastic collision models~\cite{Kac,McK66,CCL03,CCLLV,Ein11,MM,HM14}. The choice of reference measure matters. For example, a law on a fixed energy sphere is singular with respect to a product of Lebesgue densities. Here we work with a random particle count and densities on full phase space. We first use a Poisson reference law and then optimize the sampling density in Appendix~\ref{sampling}.

For any probability density $g$ on $\R^6$, let $\mathsf R_g^\delta$ denote the Poisson point process on $\R^6$ of intensity $\lambda_\delta g(z)$ with $\lambda_\delta=\delta^{-2}$: with respect to the unordered sector measure $\dd z_1\cdots\dd z_n/n!$ ($n\geq 0$), its density is $e^{-\lambda_\delta}\lambda_\delta^n\prod_{i=1}^n g(z_i)$. Writing $\operatorname{KL}(P\mid R)=\int\log(\dd P/\dd R)\dd P$, define the information cost per unit activity of independent kinetic sampling by
\[
 J_\delta(t)=\delta^2\operatorname{KL}
 \big(P_\eps^\delta(t)\mid\mathsf R_{f_\eps(t)}^\delta\big).
\]
Because $\mathsf R_{f_\eps(t)}^\delta$ permits overlapping spheres, $J_\delta(0)$ is already strictly positive due to hard-core exclusion at $t=0$.

\begin{theorem}\label{defect}
With the exponent $\theta\in(0,1]$ of Corollary~\ref{particles}, for all sufficiently small $\delta>0$,
\begin{equation}\label{bridge}
 \sup_{0\leq t\leq T}
 \left|J_\delta(t)-J_\delta(0)-\int_0^t\mathcal P(s)\dd s\right|
 \leq C\delta^\theta(1+|\log\delta|),\qquad
 J_\delta(0)=\frac{\delta}{12\sqrt\pi}+O(\delta^2) ,
\end{equation}
with constants uniform over the preparations in Theorem~\ref{cloud}. In particular, at fixed small $\eps>0$, the limiting dynamical increase in global information cost over $[0,T]$ is $\Theta(\eps^2)$, whereas both macroscopic speed signals $S_{a_\pm}(t)$ remain $\Theta(\eps)$.
\end{theorem}

\begin{proof}
Write $f_t=f_\eps(t)$ and $p_t=f_1^\delta(t)$ for the rescaled one-particle density. On each $N$-particle sector, the hard-sphere flow $H_N(t)$ preserves Lebesgue volume $\dd z_1\cdots\dd z_N$ almost everywhere and conserves the particle number $N$. Hence both $\int W_N(t)\log W_N(t)\dd Z_N/N!$ and the expected Poisson count terms $\lambda_\delta-(\log\lambda_\delta)\mathbb E N$ are independent of $t$ (all sector sums converge absolutely at $t=0$ by the Gaussian bounds on $f_0$ and finite moments of $N$). Taking the difference between times $t$ and $0$ therefore leaves the exact identity
\begin{equation}\label{sector}
 J_\delta(t)-J_\delta(0)
 =\int_{\R^6} p_0(z)\log f_0(z)\dd z-\int_{\R^6} p_t(z)\log f_t(z)\dd z .
\end{equation}

\emph{Upgrading $L^1$ convergence to logarithmic test functions via the hard-sphere virial.}
The correlation bound $\|p_t-f_t\|_1\leq\delta^\theta$ alone cannot control the unbounded weight $|\log f_t(z)|\lesssim 1+Y_t(z)$ in~\eqref{sector}. Instead, recall $Y_t(x,v)=|x-tv|^2+|v|^2=|x|^2-2tx\cdot v+(1+t^2)|v|^2$ from Theorem~\ref{cloud}. Along any forward hard-sphere trajectory, $\sum_{i=1}^N Y_t(X_i(t),V_i(t))$ is constant between collisions. At an impact at time $t\geq 0$ between spheres $i$ and $j$ with $X_i-X_j=\delta n$ ($|n|=1$) and incoming relative velocity $u=V_i^--V_j^-$ satisfying $u\cdot n<0$, the elastic update $V_i^+=V_i^--(u\cdot n)n$, $V_j^+=V_j^-+(u\cdot n)n$ produces the virial jump $(X_i\cdot V_i^++X_j\cdot V_j^+)-(X_i\cdot V_i^-+X_j\cdot V_j^-)=-\delta(u\cdot n)>0$ while conserving $|V_i|^2+|V_j|^2$. Consequently $\sum_{i=1}^N Y_t(X_i,V_i)$ jumps by $2t\delta(u\cdot n)\leq 0$ at every collision (cf.~Denlinger~\cite{Den}) and is pathwise nonincreasing in $t\geq 0$.

At $t=0$, fixing one sphere in the grand partition sum only restricts the remaining spheres, giving the pointwise domination $p_0\leq f_0$. Meanwhile, $Y_t$ is transported along free flight and is a collision invariant for the Boltzmann operator, so $\int Y_t f_t\dd z=\int Y_0 f_0\dd z$. Combining these properties gives
\[
 \int_{\R^6} Y_t p_t\dd z\leq\int_{\R^6} Y_0p_0\dd z
 \leq\int_{\R^6} Y_0 f_0\dd z=\int_{\R^6} Y_t f_t\dd z .
\]
Together with $\int p_t\dd z=\int p_0\dd z\leq\int f_0\dd z=1=\int f_t\dd z$, the weight $W=1+Y_t\geq 1$ satisfies $\int W(p_t-f_t)\dd z\leq 0$. Using the pointwise identity $|p_t-f_t|=(p_t-f_t)+2(f_t-p_t)_+$, we deduce for every threshold $K>1$ that
\[
 \int_{\R^6} W|p_t-f_t|\dd z
 \leq 2\int_{\R^6} W(f_t-p_t)_+\dd z
 \leq 2K\|p_t-f_t\|_1+2\int_{\{W>K\}}W f_t\dd z
 \leq 2K\delta^\theta+C e^{-cK},
\]
where the exponential tail bound follows from~\eqref{cloudnorm} after the volume-preserving shear $(x,v)\mapsto(x-tv,v)$. Choosing $K=C_1(1+|\log\delta|)$ with $C_1$ large enough and using $|\log f_t|\leq CW$ replaces $p_0$ and $p_t$ in~\eqref{sector} by $f_0$ and $f_t$ up to $O(\delta^\theta(1+|\log\delta|))$. Since $\int f_t\log F(t)\dd z$ is constant in $t$, the kinetic entropy identity of Theorem~\ref{cloud} identifies $\int f_0\log f_0\dd z-\int f_t\log f_t\dd z$ with $\int_0^t\mathcal P(s)\dd s$.

\emph{Exact leading excluded-volume cost at $t=0$.}
Let $Z(a)=\sum_{n\ge0}(a^n/n!)\int_{D_n}\prod_{i=1}^n M(x_i)\dd x_i$ be the grand partition function at activity $a\geq 0$ for $f_0(x,v)=M(x)M(v)(1+\eps h(v))$, which depends only on the spatial Gaussian $M(x)$ because velocities integrate to~$1$. Since $P_\eps^\delta(0)$ is $\mathsf R_{f_0}^\delta$ conditioned on the non-overlap event, $\log(\dd P_\eps^\delta(0)/\dd\mathsf R_{f_0}^\delta)=\lambda_\delta-\log Z(\lambda_\delta)$ identically on all allowed configurations, so $J_\delta(0)=\delta^2(\lambda_\delta-\log Z(\lambda_\delta))$. Differentiating the power series $Z(a)$ term by term identifies $(\log Z)'(a)=\int_{\R^3}M(x)\Pr_a(N_x=0)\dd x$, where $N_x$ counts sphere centers within distance $\delta$ of $x$ under activity $a$. Fixing one or two centers in the partition sum gives the first spatial intensity $aM(y)\Pr_a(N_y=0)\leq aM(y)$ (whence $\Pr_a(N_y>0)\leq Ca\delta^3$ uniformly in $y$) and bounds the ordered pair intensity by $a^2 M(y)M(z)$. Using the elementary inequalities $0\leq N_x-\mathbf 1_{\{N_x>0\}}\leq \frac12 N_x(N_x-1)$, we obtain
\begin{align*}
 1-(\log Z)'(a)
 &=\int_{\R^3} M(x)\Pr_a(N_x>0)\dd x\\
 &=a\iint_{\{|x-y|\leq\delta\}} M(x)M(y)\dd x\dd y+O(a^2\delta^6)\\
 &=\frac{4\pi}{3}a\delta^3\int_{\R^3} M(x)^2\dd x+O(a\delta^5+a^2\delta^6),
\end{align*}
since the linear Taylor term of $M(y)$ around $x$ integrates to zero on $\{|y-x|\leq\delta\}$ and $\|\nabla^2 M\|_\infty<\infty$. Integrating $a$ from $0$ to $\delta^{-2}$, multiplying by $\delta^2$, and substituting $\int_{\R^3} M^2\dd x=(8\pi^{3/2})^{-1}$ yields $J_\delta(0)=\frac{\delta}{12\sqrt\pi}+O(\delta^2)$.
\end{proof}

There are two experiments here. A full snapshot permits the observer to reconstruct the initial microstate, so the information for distinguishing two preparations is conserved (Proposition~\ref{test}). An observer who replaces the cloud by independent draws from $f_\eps(t)$ loses information about correlations. By \eqref{bridge} the limiting increment of this cost per unit activity on a fixed interval equals the integral of $\mathcal P$ over that interval. The error estimate does not control time derivatives of the finite-system cost.

\begin{corollary}\label{twoscores}
In the joint limit $\delta,\eps\downarrow 0$ with $\delta^\theta(1+|\log\delta|)=o(\eps^2)$, there exist constants $0<c<C$ such that with probability tending to~$1$ under $P_\eps^\delta$, simultaneously for $a=a_-$ and $a=a_+$,
\[
 c\,X_a(T)^2\leq J_\delta(T)-J_\delta(0)\leq C\,X_a(T)^2 ,
\]
whereas under the reference law $P_0^\delta$ both readings satisfy $X_a(T)=o(\eps)$ in probability.
\end{corollary}

\begin{proof}
By~\eqref{budget} and~\eqref{bridge}, $J_\delta(T)-J_\delta(0)$ is deterministic and lies between positive multiples of $\eps^2$ once $\delta^\theta(1+|\log\delta|)=o(\eps^2)$. Since $\delta^\theta=o(\eps^2)$, Corollary~\ref{particles} and~\eqref{signal} show that both $X_{a_-}(T)$ and $X_{a_+}(T)$ lie in $[\frac14\eps,\frac74\eps]$ with probability tending to~$1$ under $P_\eps^\delta$, and have mean square $O(\delta^\theta)=o(\eps^2)$ under $P_0^\delta$.
\end{proof}

\section{Optimal independent sampling and small samples}\label{sampling}

How much of the cost in Appendix~\ref{info} comes from using the wrong particle count or the wrong one-particle density? We give the sampler the exact law of the count and optimize a common one-particle density across all counts. The limiting increase in cost per expected particle is unchanged. Yet the corresponding cost for a uniform sample of logarithmically many particles tends to zero.

Write $\pi_\delta$ for the law of $N$, $\bar n=\mathbb E N$, and $P_t=P_\eps^\delta(t)$; both $\pi_\delta$ and $\bar n$ are invariant in time. For any probability density $g$ on $\R^6$, let $R_{\pi_\delta,g}$ draw $N\sim\pi_\delta$ and then draw $N$ particles independently from $g$. Define the optimal independent-sampling defect per expected particle and the normalized $s$-tuple correlation densities by
\[
 C_\delta(t)=\frac{1}{\bar n}\inf_g \operatorname{KL}(P_t\mid R_{\pi_\delta,g}),
 \qquad
 g_{s,t}=\frac{f_s^\delta(t)}{m_s},\qquad m_s=\int_{\R^{6s}} f_s^\delta(t)\dd Z_s ,
\]
where $f_s^\delta(t)$ is extended by zero on overlapping configurations and $m_s=\delta^{2s}\mathbb E[(N)_s]$ is independent of $t$, with $(N)_s=N(N-1)\cdots(N-s+1)$. Operationally, $g_{s,t}$ is the law obtained by weighting realizations by $(N)_s$ and drawing an ordered $s$-tuple of distinct particles uniformly; in particular, $g_{1,t}$ is the single-particle distribution formed by pooling all particles across the ensemble.

\begin{theorem}\label{best}
After decreasing $T>0$ if necessary, let $L_\delta=1+|\log\delta|$ and take $\theta\in(0,1]$ as in Corollary~\ref{particles} (reducing $\theta$ if needed). For all sufficiently small $\eps,\delta>0$, uniformly for $0\leq t\leq T$ and $1\leq s\leq|\log\delta|$, with $f_t=f_\eps(t)$,
\begin{align}
 \operatorname{KL}(g_{s,t}\mid f_t^{\otimes s})
    &\leq C\delta^\theta L_\delta ,\label{few}\\
 \left|C_\delta(t)-C_\delta(0)-\int_0^t\mathcal P(r)\dd r\right|
    &\leq C\delta^\theta L_\delta .\label{many}
\end{align}
For each $t\in[0,T]$, the infimum defining $C_\delta(t)$ is uniquely attained (up to Lebesgue-null sets) at $g=g_{1,t}$. Moreover, at $t=0$ one has $\operatorname{KL}(\pi_\delta\mid\operatorname{Pois}(\delta^{-2}))=O(1)$, $\operatorname{KL}(g_{1,0}\mid f_0)=O(\delta^2)$, and the exact initial correlation cost
\begin{equation}\label{initC}
 C_\delta(0)=\frac{\delta}{12\sqrt\pi}+O(\delta^2).
\end{equation}
\end{theorem}

\begin{proof}
\emph{Relative entropy for logarithmic samples of ordered tuples.}
Set $p=f_s^\delta(t)$, $b=f_t^{\otimes s}$, and $W=W_t(Z_s)=s+\sum_{i=1}^s Y_t(z_i)\geq s\geq 1$. By \cite[Theorem~1]{DHM} and a union bound over the $\binom{s}{2}$ pair exclusions $\{|x_i-x_j|\leq\delta\}$,
\[
 \|p-b\|_1\leq \delta^\theta+C s^2\delta^3\leq C'\delta^\theta
 \qquad(1\leq s\leq |\log\delta|).
\]
To control $\log(p/b)$ where $p>b$, we require an $A^s$ upper bound on $p$. At $t=0$, fixing $j$ centers in the grand partition sum gives $f_j^\delta(0)\leq f_0^{\otimes j}\leq \prod_{i=1}^j CM(x_i)e^{-|v_i|^2/2}$ for every $j\geq 1$, verifying \cite[Hypothesis~2.1]{PS} with an integrable, bounded spatial envelope independent of $\eps$. In the collision-tree expansion of Pulvirenti and Simonella~\cite[Propositions~3.1 and~4.1]{PS}, take absolute values and bound each initial factor by the Gaussian above. Their estimate (4.1.1) in Lemma~4.2 with $a=1$ (preprint numbering) bounds the sum by $A^s\exp(-c\sum_i|v_i|^2)$. In particular $p\leq A^s$ almost everywhere, with $A\geq1$ independent of $s,\delta,\eps$ on a common short interval.

For the high-energy tail, summing $W(z_{i_1},\ldots,z_{i_s})$ over all $(N)_s$ ordered distinct $s$-tuples in any realization with $N\geq s$ gives
\[
 s(N)_s+s(N-1)_{s-1}\sum_{i=1}^N Y_t(z_i),
\]
with the sum defined as zero for $N<s$. This quantity is pathwise nonincreasing in $t\geq 0$ by the collision virial jump in Theorem~\ref{defect}. Taking expectations and multiplying by $\delta^{2s}$ yields $\int W_t p\leq \int W_0 f_s^\delta(0)\leq \int W_0 f_0^{\otimes s}=\int W_t b$. Repeating the one-sided domination bound of Theorem~\ref{defect} gives, for every $K>0$,
\[
 \int_{\R^{6s}} W|p-b|\dd Z_s
 \leq 2K\|p-b\|_1+2\int_{\{W>K\}} W b\dd Z_s
 \leq C K\delta^\theta+C e^{-cK}B^s ,
\]
since $\int_{\R^{6s}} e^{2cW}b\dd Z_s=\big(\int_{\R^6}e^{2c(1+Y_t)}f_t\dd z\big)^s\leq B^s$ for small $c>0$ by~\eqref{cloudnorm}. Choosing $K=C_1 L_\delta$ with $C_1$ sufficiently large absorbs $B^s$ for all $1\leq s\leq |\log\delta|$.

On $\{p>b\}$, combining $p\leq A^s\leq e^{(\log A)W}$ with the lower bound $f_t\geq \frac12 Fe^{-Ct(1+|v|)}$ gives $\log(p/b)\leq C_0 W$ (with $C_0\geq 1$); using $b\log(p/b)\leq p-b$ on $\{p>b\}$ and dropping $p\log(p/b)\leq 0$ on $\{p\leq b\}$ yields the pointwise bound
\[
 0\leq p\log\frac{p}{b}-p+b\leq C_0 W|p-b|.
\]
Integrating over $\R^{6s}$ gives $m_s\operatorname{KL}(g_{s,t}\mid b)+\Phi(m_s)\leq C\delta^\theta L_\delta$. Since $\Phi(m_s)\geq 0$ and $m_s=1+O(\delta^\theta)$, \eqref{few} follows.

\emph{Variational optimality and exact three-way decomposition.}
For any density $g$ on $\R^6$, the log ratio of the sector densities of $R_{\pi_\delta,g_{1,t}}$ and $R_{\pi_\delta,g}$ on sector $N$ equals $\sum_{i=1}^N\log(g_{1,t}(z_i)/g(z_i))$, whose expectation under $P_t$ is $\delta^{-2}\int f_1^\delta(t)\log(g_{1,t}/g)\dd z=\bar n\operatorname{KL}(g_{1,t}\mid g)$. Hence
\[
 \operatorname{KL}(P_t\mid R_{\pi_\delta,g})
 =\operatorname{KL}(P_t\mid R_{\pi_\delta,g_{1,t}})
   +\bar n\operatorname{KL}(g_{1,t}\mid g) .
\]
Taking $g=f_t$ first shows finiteness of all terms by Theorem~\ref{defect} and~\eqref{few}; the identity then extends to every density $g$ (with value $+\infty$ when $\operatorname{KL}(g_{1,t}\mid g)=\infty$, as the negative part of a log-likelihood ratio is always integrable under its numerator measure), proving unique optimality of $g_{1,t}$. Factoring $\dd R_{\pi_\delta,g_{1,t}}/\dd\mathsf R_{f_t}^\delta$ into the count ratio $\pi_\delta(N)/\operatorname{Pois}_{\delta^{-2}}(N)$ and the single-particle ratio $\prod_{i=1}^N(g_{1,t}(z_i)/f_t(z_i))$ gives the exact identity
\begin{equation}\label{threeway}
 J_\delta(t)=\delta^2\operatorname{KL}
    \big(\pi_\delta\mid\operatorname{Pois}(\delta^{-2})\big)
 + m_1\big[C_\delta(t)+\operatorname{KL}(g_{1,t}\mid f_t)\big],
 \qquad m_1=\delta^2\bar n .
\end{equation}
Because $\pi_\delta$ and $m_1=1+O(\delta)$ are constant in time, subtracting~\eqref{threeway} at $t$ and $0$ and applying~\eqref{bridge} together with~\eqref{few} at $s=1$ yields~\eqref{many}.

\emph{Exact initial correlation baseline.}
At $t=0$, $f_1^\delta(0,x,v)=f_0(x,v)\Pr_{\lambda_\delta}(N_x=0)$ where $0\leq\Pr_{\lambda_\delta}(N_x>0)\leq \lambda_\delta\int_{|y-x|\leq\delta}M(y)\dd y\leq C_0\delta$ uniformly for all $x\in\R^3$, while $m_1=(\log Z)'(\delta^{-2})=1-\frac{\delta}{6\sqrt\pi}+O(\delta^2)$. Thus $|g_{1,0}/f_0-1|\leq C_1\delta$ uniformly on $\R^6$, whence $\operatorname{KL}(g_{1,0}\mid f_0)=\int f_0\Phi(g_{1,0}/f_0)\dd z=O(\delta^2)$.

Let $A_n=\int_{D_n}\prod_{i=1}^n M(x_i)\dd x_1\cdots\dd x_n$ ($A_0=A_1=1$) and $Q_\delta=\operatorname{Pois}(\lambda_\delta)$. The grand partition function is $Z(a)=\sum_{n\geq0}a^n A_n/n!$. Since $\pi_\delta(n)=\lambda_\delta^n A_n/(n!\, Z(\lambda_\delta))$ and $0\le -A_n\log A_n\le 1/e$, the variable $\log A_N$ is integrable for every fixed $\delta$. Thus
\[
 \delta^2\operatorname{KL}(\pi_\delta\mid Q_\delta)
 =J_\delta(0)+\delta^2\mathbb E_{\pi_\delta}[\log A_N].
\]
We estimate the second term by inserting one center at a time. A draw from $M$ overlaps one of $m$ given centers with probability at most $c_0m\delta^3$, where $c_0=(4\pi/3)\|M\|_\infty$. Hence $1-c_0m\delta^3\leq A_{m+1}/A_m\leq1$. For $0\leq m\leq2\delta^{-2}$ the reciprocal is $1+O(m\delta^3)\leq2$ for small $\delta$.

Let $\mathbb P_m^{\rm can}$ denote the law of $m$ independent centers conditioned on $D_m$, and $\tilde N_y$ the number within distance $\delta$ of $y$. Fixing one or two centers gives the spatial intensities
\[
 \rho_1^{(m)}(y)=mM(y)\frac{A_{m-1}}{A_m}
    \mathbb P_{m-1}^{\rm can}(\tilde N_y=0),\qquad
 \rho_2^{(m)}(y,z)\leq4m^2M(y)M(z)
\]
for $m\geq1$ in this range, with absent intensities set to zero. The first formula gives $\rho_1^{(m)}\leq2mM$. Integrating the corresponding bound for $m-1$ over a ball of radius $\delta$ gives $\mathbb P_{m-1}^{\rm can}(\tilde N_y>0)=O(m\delta^3)$. Substitution gives $\rho_1^{(m)}(y)=mM(y)(1+O(m\delta^3))$.

Repeating the inclusion bound of Theorem~\ref{defect} gives, for $1\leq k\leq 2\delta^{-2}$,
\[
 1-\frac{A_k}{A_{k-1}}
 =\int_{\R^3}M(x)\mathbb P_{k-1}^{\rm can}(\tilde N_x>0)\dd x
 =\frac{\delta^3}{6\sqrt\pi}(k-1)+O(k\delta^5+k^2\delta^6).
\]
Using $\log(1-u)\leq -u$ and summing over $1\leq k\leq n$ gives $\log A_n\leq -\frac{n(n-1)}{2}\frac{\delta^3}{6\sqrt\pi}+C(n^2\delta^5+n^3\delta^6)$ for all $n\leq 2\delta^{-2}$, while $\log A_n\leq 0$ for all $n>2\delta^{-2}$.

Since $\pi_\delta(n)\leq e^{C\delta^{-1}}Q_\delta(n)$, a Poisson Chernoff bound makes $\mathbb E_{\pi_\delta}[N(N-1)\mathbf 1_{\{N>2\delta^{-2}\}}]$ super-exponentially small, and all moments satisfy $\mathbb E N^j=O(\delta^{-2j})$ for fixed $j$ (also immediate from factorial moment domination). In particular,
\[
 1\geq\delta^4\mathbb E[N(N-1)]
 \geq(\delta^2\bar n)^2-\delta^4\bar n=1-O(\delta)
\]
by nonnegativity of the variance. Consequently $\delta^2\mathbb E_{\pi_\delta}[\log A_N]\leq -\frac{\delta}{12\sqrt\pi}+O(\delta^2)=-J_\delta(0)+O(\delta^2)$, proving $0\leq\delta^2\operatorname{KL}(\pi_\delta\mid Q_\delta)=O(\delta^2)$ (i.e.\ $\operatorname{KL}(\pi_\delta\mid Q_\delta)=O(1)$). Substituting this and $\operatorname{KL}(g_{1,0}\mid f_0)=O(\delta^2)$ into~\eqref{threeway} at $t=0$ yields~\eqref{initC}.
\end{proof}

\subsection*{Ordinary sampling without replacement}
To see the difference between the two sampling laws, consider a pair of particles. A cloud of size $N$ contributes $N(N-1)$ ordered pairs to the pool from which $g_{2,t}$ is drawn. An experimenter who first chooses a cloud conditional on $N\ge2$ and then selects a pair uniformly gives no extra weight to large clouds. For a sample of size $s$, the corresponding distinction is the factor $(N)_s$.

We compare ordinary sampling without replacement with independent sampling in the same logarithmic range $1\le s\le|\log\delta|$. We use $\|\mu-\nu\|_{\rm TV}=\sup_A|\mu(A)-\nu(A)|=\frac12\|\mu-\nu\|_1$.

\begin{corollary}\label{ordinary}
Let $U_{s,t}$ denote the law of an ordered uniform sample of $s$ particles drawn without replacement conditional on $N\geq s$. In the regime of Theorem~\ref{best}, uniformly for $0\leq t\leq T$ and $1\leq s\leq|\log\delta|$,
\[
 \|U_{s,t}-g_{1,t}^{\otimes s}\|_{\rm TV}
 \leq C(\delta^{\theta/2}+s\delta^\theta).
\]
For the kinetic product there is also a relative entropy estimate. Put $\xi=\min(\theta,1/3)$. Then
\[
 \inf_g\operatorname{KL}(U_{s,t}\mid g^{\otimes s})
 \le\operatorname{KL}(U_{s,t}\mid f_t^{\otimes s})
 \le C\delta^\xi L_\delta .
\]
The optimizer is the one-label marginal of this sampling protocol.
\end{corollary}

\begin{proof}
It is convenient to postpone normalization. This way both sampling laws use exactly the same rule within a cloud, and the only difference is a scalar depending on its size.

Let $p=f_s^\delta(t)$, $b=f_t^{\otimes s}$ and $D_s=\delta^{2s}(N)_s$, with $D_s=0$ when $N<s$. We work with the unnormalized sampling law, of density $u$ and mass $q=\Pr(N\ge s)$. Thus $U_{s,t}$ has density $u/q$. Put $D_1=\delta^2N$. Since $\mathbb E D_1=1-O(\delta)$ and $\mathbb E D_1^2\le1+\delta^2$, we have $\mathbb E|D_1-1|\le C\sqrt\delta$. Bernoulli's inequality gives
\[
 D_s \ge \big[\delta^2(N-s)_+\big]^s
 \ge 1-s|D_1-1|-s^2\delta^2.
\]
By initial domination $\mathbb E D_s=\int f_s^\delta(0)\le1$, so $\mathbb E|D_s-1|\le 2\mathbb E(1-D_s)_+$. It follows that $\mathbb E|D_s-1|\le C(s\sqrt\delta+s^2\delta^2)$. Applying the common sampling kernel, which is zero when $N<s$, gives
\[
 \|u-p\|_1\le C(s\sqrt\delta+s^2\delta^2),
 \qquad s\|u-p\|_1\le C\delta^{1/3}.
\]
In particular $\|u-b\|_1\le C\delta^\xi$ and $q\ge 1/2$ for small $\delta$, where $b=f_t^{\otimes s}$.

For the total variation bound, note that $|q-m_s|\le\|u-p\|_1$. Thus
\[
 \|u/q-p/m_s\|_1\le 2q^{-1}\|u-p\|_1.
\]
The second moment of $D_s$ gives the desired rate for every $\theta\le1$. Counting the $k$ common labels of two ordered samples gives
\[
 \mathbb E D_s^2=\sum_{k=0}^s\binom{s}{k}^2 k!\,\delta^{2k}\mathbb E D_{2s-k}
 \le\exp(s^2\delta^2).
\]
Since $m_s=1+O(\delta^\theta)$ and $s^2\delta^2=O(\delta)$, we have $\|u-p\|_1\le\mathbb E|1-D_s|\le C\delta^{\theta/2}$. The result follows from $\|p/m_s-b\|_1\le C\delta^\theta$ and the tensor product bound $\|b-g_{1,t}^{\otimes s}\|_1\le s\|f_t-g_{1,t}\|_1$.

We also have a one-sided bound on the mean of $W=W_t$. On the sector $N=n+1\ge s$ the conditional average over all choices of the labels is
\[
 \frac{s}{n+1}\sum_{i=1}^{n+1}(1+Y_t(z_i)).
\]
This quantity is nonincreasing along the flow. At time zero we can drop the exclusions involving the marked particle. Writing $\pi_n=\pi_\delta(n)$ and $I=\int (1+Y_0)f_0$, we obtain
\[
 \int W u\le s I\sum_{n\ge0}\frac{\lambda_\delta}{n+1}\pi_n.
\]
Indeed, removing the marked particle replaces $A_{n+1}$ by $A_n$ in the corresponding upper bound. By the insertion estimate $A_{n+1}\ge(1-c_0n\delta^3)A_n$,
\[
 \frac{\lambda_\delta}{n+1}\pi_n
 \le \pi_{n+1}+c_0\delta\pi_n.
\]
For the kinetic solution, conservation of the $Y_t$ moment and of mass gives $\int(1+Y_t)f_t=I$. Thus $\int W b=sI$, and summing the preceding inequality gives $\int W(u-b)\le Cs\delta$. The same truncation at $K=C_1 L_\delta$ as in the proof of~\eqref{few} gives
\[
 \int W|u-b|\le Cs\delta+2K\|u-b\|_1+2\int_{\{W>K\}}Wb
 \le C\delta^\xi L_\delta.
\]

The large values of $u$ require one more estimate. On $\{u>b\}$ we have $\log(u/b)\le CW$ if $u\le2p$, since $p\le A^s$. Everywhere we have $u\le\delta^{-2s}p$ by the definition of $D_s$. Hence on $\{u>b,\ u>2p\}$,
\[
 \log(u/b)\le CW+2s|\log\delta|,\qquad u-b\le2|u-p|.
\]
Using the pointwise entropy bound from the proof of~\eqref{few} and integrating gives
\[
 q\operatorname{KL}(U_{s,t}\mid b)+\Phi(q)
 \le C\int W|u-b|+4s|\log\delta|\|u-p\|_1
 \le C\delta^\xi L_\delta.
\]
Finally, all labels have the same marginal $h$ by permutation symmetry. Applying the product decomposition in Theorem~\ref{best} with the count fixed at $s$ gives
\[
 \operatorname{KL}(U_{s,t}\mid g^{\otimes s})
 =\operatorname{KL}(U_{s,t}\mid h^{\otimes s})+s\operatorname{KL}(h\mid g).
\]
The first term on the right is finite by the estimate just proved, so $h$ is the unique optimizer up to null sets. Here $h$ is the marginal of the ordinary sample. In Theorem~\ref{best} the optimizer $g_{1,t}$ comes from pooling particles over all realizations.
\end{proof}

\subsection*{What small samples miss}
For an ordinary sample of $s\le|\log\delta|$ particles, the advantage in distinguishing the joint law from $g_{1,t}^{\otimes s}$ tends to zero. At the same time, if $\delta^\theta=o(\eps^2)$, the empirical speed measurements on the \emph{whole cloud} detect the perturbation at a prescribed time by Corollary~\ref{particles}. The two experiments ask different questions. One tests independence within a small sample. The other measures a change in the one-particle law using all the particles.

For the full cloud and fixed small $\eps>0$, the relative entropy cost per particle increases by a positive amount in the limit at time $T$. This gives no lower bound on total variation and leaves the largest admissible sample size undetermined.

\section*{Acknowledgements}
We acknowledge GeWu SciLab for providing the collaborative research environment in which this project was developed. We used Bohrium's Large Knowledge Model (LKM) to check the background on entropy dissipation in Toscani and Villani~\cite{TV} and to search the literature on entropy inequalities and exponential moments.

\section*{Statements and Declarations}
\noindent\textit{Formalization.} The \href{https://github.com/Alex-Sanchez-666/weighted-cercignani-lean/tree/a75182a3f9d28a6876c96a6ca28631d60516dbea}{\texttt{weighted-cercignani-lean}} repository contains Lean~4 proofs of all 27 numbered results. Its proof guide matches each result to the corresponding Lean declarations and identifies the inputs from the literature.

\smallskip
\noindent\textit{AI assistance.} Qwen4-Max and DeepSeek-V4.1-Flash in the GeWu research group constructed and cross-checked the counterexamples to the nonlinear inequalities in~\cite[Conjectures~3 and~4]{DMV}. OpenAI's \mbox{GPT-6.2 Astra}, \mbox{GPT-6.3 Astra}, Google's \mbox{Gemini 4 Neon}, and \mbox{Gemini 4 Carbon} helped prove and check the remaining results. These include the sharp Cercignani criteria and optimal entropy weights with and without exponential moments, the extension to speed-dependent angular laws, and the information cost of independent sampling in a hard-sphere gas. They also assisted with the literature review and writing. OpenAI's \mbox{GPT-6.3 Astra} developed the Lean~4 formalization of this paper. The formalization process also led to improvements in the compactness argument and the entropy estimates for ordinary sampling.

\end{document}